\documentclass[11pt]{amsart}%{article}
\usepackage{graphicx}
\usepackage{amsmath,comment}
\usepackage{amssymb}
\usepackage{enumerate}
\usepackage{amsthm}
\usepackage{tikz-cd}
\usepackage{tikz}
\usepackage{pifont}
\usetikzlibrary{arrows.meta,arrows}
\usepackage[colorlinks]{hyperref}
\usepackage{multicol}

\newcommand{\eps}{\varepsilon}
\newcommand{\wtheta}{\tilde{\theta}}
\newcommand{\arccosh}{\mathop{\mathrm{arccosh}}}
\newcommand{\ctg}{\mathfrak{ct}}

\newcommand{\Ts}{T}

\newcommand{\grad}{\nabla}

\newcommand\Gauss{\mathcal{G}}

\usepackage{todonotes}

\DeclareMathOperator\PGL{PGL}
\DeclareMathOperator\SL{SL}

\newcommand\C{\mathbb{C}}
\newcommand\Z{\mathbb{Z}}
\newcommand\R{\mathbb{R}}
\newcommand\Q{\mathbb{Q}}
\newcommand\N{\mathbb{N}}
\newcommand\Sc{\mathbb{S}^1}

\newcommand{\tr}{\mathop{\mathrm{tr}}}

\newcommand\KB{\mathrm{KB}}

\newcommand{\ind}{\mathbf{I}}

\newcommand\mG{\mathcal{G}}
\newcommand\mR{\mathcal{R}}
\newcommand\mO{\mathcal{O}}

\renewcommand{\P}{\mathbb{P}}

\newcommand{\Fx}{F_x}
\newcommand{\Fy}{F_y}

\newcommand{\Rx}{\mR^x}
\newcommand{\Ry}{\mR^y}

\newcommand{\VIx}{I_x}
\newcommand{\VIy}{I_y}
\newcommand{\VIz}{I_z}

\newcommand{\FFy}{\Fy'}

\newcommand\region[1]{\Delta_{#1}}

\newcommand\scgroup{\mathfrak{T}}

\newcommand\smol{-ellipticity}

\newcommand\restr[1]{|_{#1}}

\newcommand{\ii}{\mathrm{i}}
\newcommand{\trace}{\operatorname{tr}}
\newcommand{\Rep}{\operatorname{Rep}}
\newcommand{\Out}{\operatorname{Out}}
\newcommand{\sign}{\mathsf{sgn}}

\numberwithin{equation}{section}

\newif\ifColoredFigure
\ColoredFigurefalse
\newif\ifVerboseComputation
\VerboseComputationtrue
\newif\ifPieceDiagram
\PieceDiagramfalse

\newtheorem{lemma}{Lemma}[section]
\newtheorem{corollary}[lemma]{Corollary}
\newtheorem{theorem}[lemma]{Theorem}
\newtheorem{proposition}[lemma]{Proposition}

\theoremstyle{definition}
\newtheorem{definition}[lemma]{Definition}

\newtheorem{remark}[lemma]{Remark}

\title[Invariant Cone Field for Sturmian Trace Maps]{Invariant Cone Field \\ for Sturmian Trace Maps}
\date{First draft November 30, 2026. Last revised \today}

\author{Anton Gorodetski}

\address{Anton Gorodetski, Department of Mathematics, University of California, Irvine, CA~92697, USA}

\email{asgor@uci.edu}

\thanks{A.\ G.\ was supported in part by NSF grant DMS--2247966.}

\author{Seung uk Jang}

\address{Seung uk Jang, Univ Rennes, CNRS, IRMAR - UMR 6625, F-35000 Rennes, France}

\email{seung-uk.jang@univ-rennes.fr}

\thanks{S.\ J.\ was supported in part by European Research Council (ERC GOAT 101053021)}

\author{Victor Kleptsyn}

\address{Victor Kleptsyn, Univ Rennes, CNRS, IRMAR - UMR 6625, F-35000 Rennes, France}

\email{victor.kleptsyn@univ-rennes.fr}

\thanks{V.\ K.\ was supported in part by ANR Gromeov (ANR-19-CE40-0007) and by Centre Henri Lebesgue (ANR-11-LABX-0020-01)}

\begin{document}

\begin{abstract}
    We construct an explicit stable cone field for the Sturmian Trace Maps. The result is motivated by the study of the spectral properties of discrete Schr\"odinger operators with potentials given by Sturmian sequences, and the questions on self-similarity of the Kohmoto butterfly.
\end{abstract}

\maketitle

%\setcounter{tocdepth}{1}

%\newpage

\tableofcontents

%\newpage

\section{Introduction}

The goal of this paper is to make a step toward understanding the dynamical properties of the Trace Maps, the polynomial maps in $\R^3$ that preserve the so called Fricke--Vogt invariant, and appear naturally in many seemingly very distant parts of mathematics such as representations of free groups in $\SL(2, \C)$, spectral theory of ergodic Schr\"odinger operators, the monodromy of the Painlev\'e VI differential equation, holomorphic dynamics, quasi-Fuchsian groups, and mapping class groups on two-dimensional character varieties. More specifically, we construct an explicit cone field that is invariant under the application of all the Sturmian Trace Maps.

\subsection{Main result}

Consider a sequence of polynomial maps $\{\Ts_a\}_{a\in \mathbb{N}}$, $\Ts_a:\R^3\to \R^3$, defined by
\begin{equation}\label{e.tracemap}
\Ts_a=G^a\circ H,
\end{equation}
%where $G(x, y, z)=(xz-y, x, z)$ and $H(x, y, z)=(x, z, y)$.
where $G(x, y, z)=(x, z, xz-y)$ and $H(x, y, z)=(y, x, z)$.

%For example, $$\Ts_1(x, y, z)=(xy-z, x, y), \ \Ts_2(x,y,z)=(xy^2-zy-x, xy-z, y).$$
For example, $$\Ts_1(x,y,z)=(y,z,yz-x),\ \Ts_2(x,y,z)=(y,yz-x,y(yz-x)-z).$$

The map $\Ts_1$ is often called the Fibonacci Trace Map, and the map $\Ts_2$ is associated with the silver mean sequence \cite{DeSM, GA}. Different aspects of the dynamics of these maps were studied in \cite{BGJ, BR, BR94, Can, Cas, DG09, HM, HM15, Ko, Ro}. Since our initial motivation is coming from questions related to the spectral theory of discrete Schr\"odinger operators with potentials given by Sturmian sequences, we will call these maps {\it Sturmian Trace Maps}.

\begin{figure}
    \centering    \includegraphics[width=.4\textwidth]{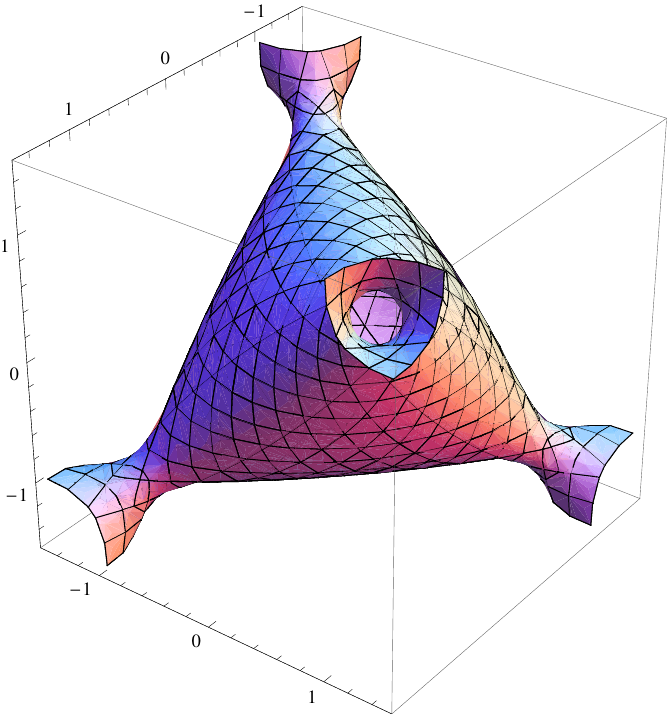}
    \quad \includegraphics[width=.4\textwidth]{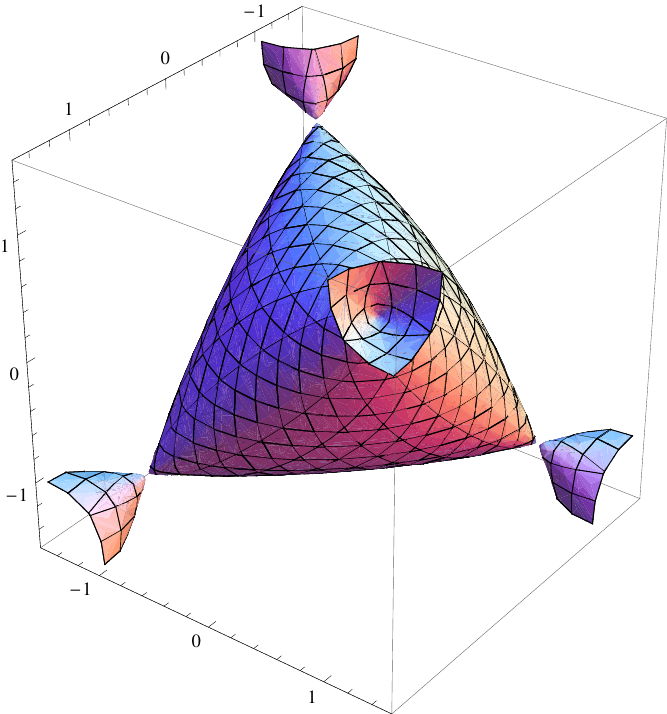}
    \caption{The surface $S_\lambda$ for $\lambda= 1/2$ and the Cayley cubic ($\lambda=0$).}
    \label{fig.Cayley}
\end{figure}

It is easy to check that the maps $\{\Ts_a\}$ preserve the cubic polynomial usually called the Fricke--Vogt invariant
\begin{equation}\label{eq:P-FV}
P_{FV}(x, y, z)=x^2+y^2+z^2-xyz-4,    
\end{equation}
and hence leave its level surfaces invariant, see Fig. \ref{fig.Cayley}. The cubic $P_{FV}=0$ is called the {\it Cayley cubic}. We will be interested in level surfaces of the form $P_{FV}=\lambda^2$ that we will denote by $S_\lambda$.

Define the \emph{recurrence region} $\mR_\lambda\subset S_\lambda$ by
\[
    \mR_\lambda:=\{(x,y,z)\in S_{\lambda} : |x|\le 2 \, \text{ or } \, |y|\le 2 \}.
\]
The definition is motivated by the following claim:
\begin{proposition}[\cite{BIST, S87}]\label{p.relation}
    For any sequence $\{a_n\}_{n\in \N}$, $a_n\in \N$, and any point $p_0=(x_0, y_0, z_0)\in S_\lambda$, $\lambda>0$, the following holds. Either the sequence of images
    $$
    \Ts_{a_n}\circ \ldots \circ \Ts_{a_1}(p_0)
    $$
    tends to infinity as $n\to \infty$, or it eventually reaches $\mR_\lambda$ and stays there forever. In particular, if for a point $p_0\in \mR_\lambda$ the sequence of its images leaves $\mR_\lambda$, it will diverge to infinity.
\end{proposition}

The appearance of Sturmian Trace Maps here is naturally related to the renormalization procedure for the discrete Schr\"odinger operator with Sturmian potentials. % We discuss this relation in Appendix~\ref{sec:appendix:renormalization}. 
The Trace Map formalism for Fibonacci Hamiltonian, where spectral properties of the operator are related to dynamics of the map $T_1$, was initially introduced in \cite{K, KKT,OPRSS}, and heavily used in other works, e.g. see \cite{Cas, DEGT, DG09, DG11, DGY14, S87, Yes1, Yes2}. In the case of Sturmian potentials it was used in \cite{BIST}, and by many authors after that, e.g. see \cite{Dam, Gi, Luna, Mei, Q16, Q18}. 
Also, our main result can be seen from the point of view of hyperbolicity of the associated skew product that allows to consider the dynamics of all sequences of Trace Maps or, in the language of spectral theory, all Sturmian potentials within one dynamical system; see Appendix~\ref{sec:appendix:renormalization} for the discussion.

We say a cone $C_1$ is \emph{strictly included} in $C_0$ if $C_1\subset C_0$ and the boundary of $C_1$ is included in the interior of $C_0$; we denote it by $C_1\Subset C_0$. Here is the main result of the paper:
\begin{theorem}[Main result]\label{t.main}
    For any $\lambda>0$, there exists a continuous cone field $C$, associating to any point $p\in \mR_\lambda$ a cone $C_p\subset \Ts_p S_{\lambda}$, such that for any $a,b\in \N$ and any $p\in \mR_\lambda\cap \Ts_a^{-1}(\mR_\lambda)$  we have
    \[
        D(\Ts_a^{-1})C_{\Ts_a(p)} \subset C_p,
    \]
   and the inclusion is strict if we iterate twice: for any $p\in \mR_\lambda\cap \Ts_a^{-1}\Ts_b^{-1}(\mR_\lambda)$  
   \[D(\Ts_a^{-1}\Ts_b^{-1})C_{\Ts_b\Ts_a(p)}\Subset C_p.\] % at every such point~$p$.
\end{theorem}
%\todo[inline]{To name the cone: \emph{Sturmian stable cone} for any cone field satisfying the stability conditions, and we view our Theorems claiming its existence?---SJ Not sure - "Sturmian stable cone" is not much shorter than "Stable cone for Sturmian Trace Maps"...  -- AG}
The claimed cone field is constructed by explicit equations. We will discuss this construction in later sections; for a quick summary, we advise readers to see Appendix~\ref{sec:recipe}. 
Moreover, the invariant cone field can be extended slightly beyond the recurrence region $\mR_\lambda$:

\begin{theorem}\label{t.extension}
   There exists $\eps>0$ such that the cone field constructed in Theorem \ref{t.main} can be extended to the neighborhood 
   \[\{|x|<2+\eps\}\cup\{|y|<2+\eps\}\]
   of $\mR_{\lambda}$ preserving the same inclusion properties.
\end{theorem}

Notice that hyperbolicity of each individual Trace Map $\Ts_a$ or any given finite composition $\Ts_{a_N}\circ\ldots\circ \Ts_{a_1}$ (on the corresponding maximal invariant set formed by bounded orbits) is known. For the Fibonacci Trace Map~$\Ts_1$ and sufficiently large values of $\lambda$ it was established in \cite{Cas}, and for small values of $\lambda$ it was shown in \cite{DG09}. In both cases an explicit invariant cone field was constructed for which a condition was verified. For other cases the hyperbolicity of the Trace Maps $\Ts_a$ was proven in \cite{Can} using the methods of holomorphic dynamics. 

At the same time, in a series of applications (e.g. related to the spectral properties of Sturmian Hamiltonians), one would like to study not the iterates of one specific map $\Ts_a$, and not even iterates of some finite composition of these Trace Maps, but rather a {\it sequential dynamics} defined by some given sequence of maps from $\{\Ts_a\}$. In order to study such a sequential dynamical system, it would be helpful to construct a cone field that would be invariant for all the maps from $\{\Ts_a\}$ at the same time. This is exactly what Theorem~\ref{t.main} does.

\subsection{Motivation and background}\label{ss.motivation}

Historically, the first time the Trace Maps were considered dates back to the 19th century, in the works by Vogt \cite{Vogt}, Fricke \cite{Fri}, and Fricke and Klein \cite{FK}. Since then, these maps turned out to be related to numerous models in many distant areas of mathematics.

One way to explain why the Trace Maps appear in such a universal manner is the following. Consider a representation of the free group with two generators $F_2=\langle a, b\rangle$ in $\SL(2, \C)$, $\rho:F_2\to \SL(2, \C)$. It is completely determined by the images $\rho(a), \rho(b)\in \SL(2, \C)$, and therefore the space $\Rep(F_2)$ of all representations of $F_2$ in $\SL(2, \C)$ can be identified with $\SL(2, \C)\times \SL(2, \C)$. The group $\SL(2, \C)$ acts on this set by conjugation, preserving the three traces $x=\trace \rho(a)$, $y=\trace \rho(b)$, $z=\trace \rho(ab)$. That defines a map $\Rep(F_2)\to \C^3$, $\rho\mapsto (x, y, z)$, that induces an isomorphism between the algebraic quotient (more precisely, Geometric Invariant Theory quotient) of $\Rep(F_2)$ by the $\SL(2,\C)$-conjugation and a complex affine space $\C^3$. The automorphism group $\text{\rm Aut}(F_2)$ acts by composition on $\Rep(F_2)$, and it induces an action of the outer automorphism group $\Out(F_2)$ on $\C^3$ by polynomial diffeomorphisms. The Trace Maps defined above are some of those polynomial maps.
Since the set of elements conjugate to the commutator~$[a,b]$ or its inverse is invariant under $\Out(F_2)$~\cite{Nie}, this action preserves the
level sets of the polynomial function $\trace(\rho[a, b])-2 = x^2 + y^2 + z^2 - xyz - 4$, which is exactly the Fricke--Vogt invariant defined above.

Let us list some of the settings where the Trace Maps naturally appear:

\begin{itemize}
\item[\ding{97}] Character varieties and dynamics of mapping classes, see \cite{Can, Gold1, GoldSt}.

\item[\ding{97}] Quasi-Fuchsian groups, see \cite{Bow}, \cite{Gold2}, \cite[Section 1.3]{Can}. 

\item[\ding{97}] { Painlev\'e VI} equation, see \cite{IwU1, IwU2}, \cite[Section 6.2]{Can}, \cite{RR}.

\item[\ding{97}] The Fibonacci quantum walk, i.e. the discrete-time quantum walk on integers, in which the unitary operator applied at time $k$ equals the product of the unitary operators applied at times $k-1$ and $k-2$, see \cite{DFO, Roma}. 

\item[\ding{97}] Discrete and continuum Schr\"odinger operators with Fibonacci and Sturmian potentials, see \cite{BIST, Cas, Can, DEGT, DEG,  DFG14, DG09, DG11, DGY14, Luna, Mei, Ra, S87}.

\item[\ding{97}] Other models that describe properties of one-dimensional quasicrystals, e.g. Ising Model, and numerous models in mathematical physics related to aperiodic structures, e.g. see \cite{DEF, DFLY, KKT, LPW07,  OPRSS,  Yes1, Yes2}.

\end{itemize}

The item in this list on the spectral properties of the Schr\"odinger operators with Fibonacci and Sturmian potentials served as  our primary  initial motivation for this paper, so we will discuss it in detail below.

\subsection{Sturmian Hamiltonians and Kohmoto butterfly}
\label{ss.Sturmian}

Given a bound\-ed function $V:\Z\to\R$, one can consider a \emph{discrete Schr\"odinger operator} $H_V:\ell^2(\Z)\to \ell^2(\Z)$, defined by
\begin{equation}\label{eq.discreteSchrodinger}
(H_V \psi)_n = (\psi_{n-1}+\psi_{n+1}) + V(n)\psi_n.
\end{equation}
This is a bounded self-adjoint operator. Specific classes of the potentials~$V$ have been heavily studied. In particular,
 the case when the potential~$V$ is \emph{quasi-periodic} has attracted a lot of attention. More specifically, one can define
\begin{equation}\label{eq.DynDef}
    V(n) = \varphi(x_0 + n \alpha\ (\text{\rm mod}\, 1))
\end{equation}
 with some function\footnote{Often the term ``quasi-periodic'' is reserved for the case when this function is continuous. We do not make this assumption in order to include Sturmian potentials. } $\varphi:\Sc \to \R$, some (irrational) frequency $\alpha\in\R$ and some initial ``phase'' point $x_0\in \Sc$.

Two most studied operators of this form are the \emph{almost Mathieu operator} and the \emph{Sturmian Hamiltonian}. The almost Mathieu operator is defined by $\varphi(x)=2\lambda\cos(2\pi x)$, where $\lambda>0$ is a \emph{coupling constant}. The Sturmian Hamiltonian, associated to a Sturmian sequence determined by the frequency $0<\alpha<1$, is the subject of the present work and is defined by
\[
    \varphi(x) = \lambda \cdot \ind_{[0,\alpha)} \ \ \text{or}\ \ \varphi(x) = \lambda \cdot \ind_{(0,\alpha]}.
\]
%generating by~\eqref{eq.DynDef} the potential $V$ that is a Sturmian sequence of $0$'s and $1$'s, scaled by the coupling constant $\lambda$.
We will denote the corresponding operator by $H_{\alpha, \lambda, x_0}$.

Both these operators and their spectra have been studied for decades and currently remain a subject of active research, e.g. see \cite{J21, JKK22, GK26} for some recent results on Almost Mathieu operator, and \cite{BBL, BBBRT, CQ, DEFGM, Luna} for Sturmian Hamiltonian. We refer the reader to \cite[Chapters~9 and~10]{DF24} for a detailed discussion of known results in both cases.

\begin{figure}[htbp]
    \centering    \includegraphics[width=.42\textwidth]{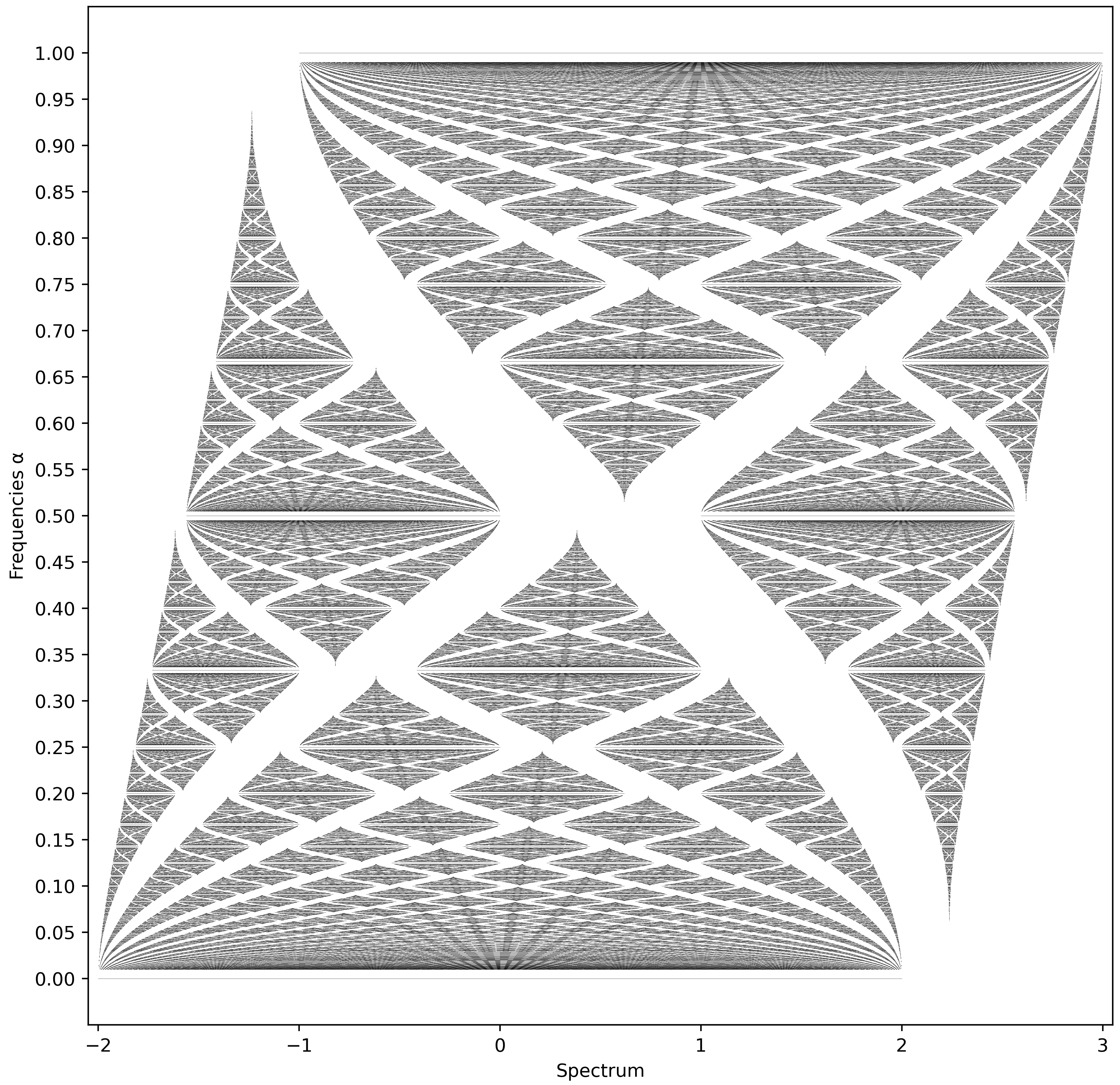} % replaced to a rather "copyright-free" image
    \quad \includegraphics[width=.51\textwidth]{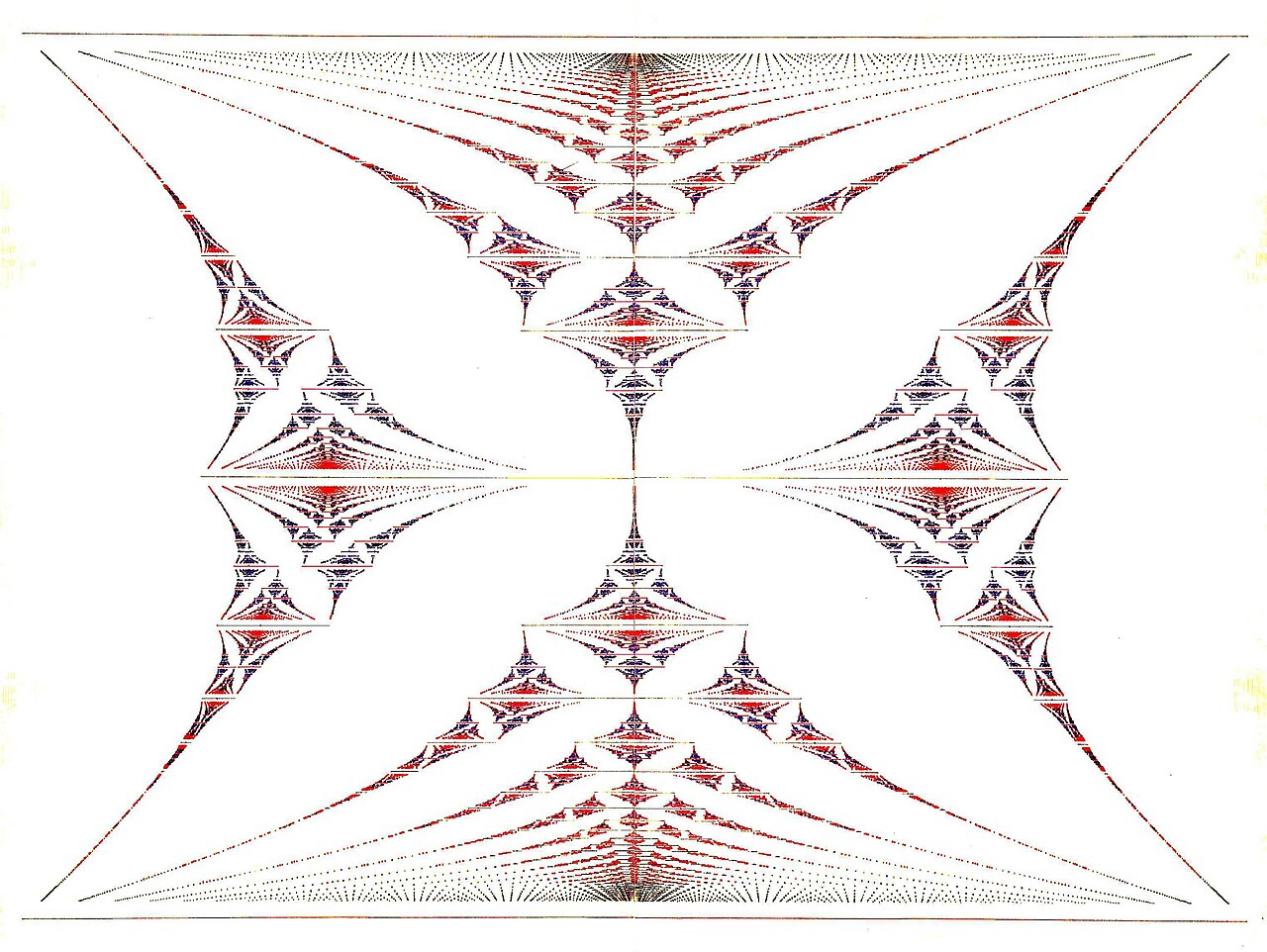}
    \caption{Kohmoto (left) and Hofstadter's (right) butterflies, $\lambda=1$ in both cases.}
    \label{fig:HB-KB}
\end{figure}

It is known that the spectrum of the Sturmian Hamiltonian $H_{\alpha,\lambda,x_0}$ does not depend on the choice of the initial phase $x_0$:
\[
\sigma(H_{\alpha,\lambda,x_0})=\Sigma_{\alpha,\lambda}.
\]
% (note that for rational values of $\alpha$, the corresponding Sturmian sequence is unique up to a shift.)
Now, given any coupling constant $\lambda>0$, the spectrum of the Sturmian Hamiltonian can be plotted as a function of the frequency $\alpha$, leading to the two-dimensional set
\[
\KB=\{(E,\alpha) : E\in \Sigma_{\alpha,\lambda} \},
\]
the \emph{Kohmoto butterfly}, a twin to the famous \emph{Hofstadter's butterfly} analogously defined for the almost Mathieu operator (see Fig.~\ref{fig:HB-KB}).

While many known features of the Kohmoto butterfly suggest strong self-similarity properties, the picture is still not complete. For example, many of the known self-similarity properties were only established for sufficiently large values of the coupling, e.g. see \cite{BBT} and references therein. %, see Section \ref{s.openquest} for details.
We hope that Theorem~\ref{t.main} will eventually allow us to apply the Trace Map formalism to provide some formal statements on self-similarity of the Kohmoto butterfly in all cases.

\subsection{Trace Map formalism}

There are two main approaches to study the properties of the sets $\Sigma_{\alpha, \lambda}$. The first one is via periodic approximations. It was successfully used in the past \cite{Ra}, but, with one notable recent exception \cite{BBL}, only allowed to obtain results for sufficiently large values of the coupling $\lambda$, see \cite{DG15, LW04, LQW14, LPW07, Mun, Q16, Q18}.  An alternative approach is the trace map formalism; it allows us to describe the spectrum in terms of dynamics of the trace maps. It turned out to be extremely effective in the case of the Fibonacci Hamiltonian (a specific case of the Sturmian Hamiltonian with  $\alpha=\frac{\sqrt{5}-1}{2}$), see \cite{DG09, DG11, DG12, DG13, DG14, DGY14}, and was used to provide a very detailed description of its spectrum. Also, the case of a frequency with eventually periodic continued fraction expansion can be treated in a similar way, see \cite{Gi, Mei}.

The essence of the trace map formalism is the following statement. Given a sequence $\overline a=(a_n)$, $a_n\in\mathbb{N}$, define
$$\Lambda_{\lambda}^{\mathrm{bnd}}\left(\overline a \right):= \left\{ p\in S_{\lambda} : \left(\Ts_{a_n}\circ\cdots{}\circ \Ts_{a_1}(p)\right)_{n\in\mathbb{N}} \ \text{is bounded} \right\}.$$
Given irrational $\alpha\in(0, 1)$, we denote its continued fraction expansion by
\begin{equation}\label{e.cfexp}
\alpha = \cfrac{1}{a_1 + \cfrac{1}{a_2 + \cfrac{1}{a_3 + \cdots}}} =: [a_1,a_2,a_3,\ldots]
\end{equation}
where each $a_k\in \mathbb{N}$ is uniquely determined. The main link between the trace maps and the spectrum $\Sigma_{\alpha,\lambda}$ is the following (see also \cite[Theorem 10.5.2]{DF24} for the modern exposition):
\begin{theorem}[\cite{BIST, Dam}]\label{t.tracemapform}
For any $\lambda>0$ and irrational $\alpha=[a_1,a_2,a_3,\ldots]$, consider the sequence $\overline a=(a_n)_{n\in\mathbb{N}}$.
Then, an energy $E$ belongs to the spectrum $\Sigma_{\alpha,\lambda}$ if and only if
$$\left({2}, {E}, {E-\lambda}\right)\in \Lambda_{\lambda}^{\mathrm{bnd}}\left( \overline a \right).$$
\end{theorem}
%This Theorem is due to a combination of results from \cite{BIST} and  \cite{Dam}. 

In the case when the frequency $\alpha$ has a continued fraction expansion that is periodic, Theorem~\ref{t.tracemapform} allows us to look at the spectrum as an intersection of the line of initial conditions $\{\left(2, {E}, {E-\lambda}\right) : E\in \R\}$ with the stable lamination of the composition of the trace maps over the period. The same applies to eventually periodic frequencies $\alpha$, with the stable lamination pulled back by the map associated to the pre-period part. Indeed, due to \cite{Cas, DG09, Can} or, alternatively, due to Theorem~\ref{t.main}  above we know that the corresponding composition is uniformly hyperbolic on the set of bounded orbits, and that the set of points with bounded positive semi-orbits is the stable lamination of the hyperbolic set. Moreover, due to \cite{DGY14} we know that the intersection of the stable lamination with the line of initial conditions is transversal, and hence the spectrum must be a dynamically defined Cantor set. This picture has numerous consequences. For example, one can show that the density of states of the Sturmian Hamiltonian with such frequency (one can think, for example, of Fibonacci Hamiltonian, where $\alpha=\frac{\sqrt{5}-1}{2}=[1, 1, \ldots]$) is closely related to the measure of maximal entropy of the corresponding Trace Map. Moreover, many of the spectral quantities can be expressed via Bowen function of the corresponding Trace Map \cite{DGY14}.

At the same time, one should expect that numerous results available for arbitrary frequency $\alpha$ and large enough coupling, see \cite{DG15, LW04, LQW14, LPW07, Mun, Q18}, should actually hold for all positive couplings. Nevertheless, currently there are only a few works that support this expectation \cite{BBL, Luna}. We hope that Theorem \ref{t.main} will open a way to apply the trace map formalism to arbitrary Sturmian Hamiltonians for all couplings.

 \subsection{Structure of the Paper}

Section~\ref{ss:preliminaries} lists some basic properties of Markov surfaces, together with some notations that we will use throughout the text. 

Section~\ref{ss:cone-field-construction} starts with the notion of cone fields (Sec.~\ref{ss:reformulation}), and an equivalent formulation of Theorem~\ref{t.main} (see Theorem~\ref{t.Fxy}, Sec.~\ref{ss:thm3.1}). In Section~\ref{ss:motivation} we explain the geometric ideas motivating our construction. The construction is explicit, and we declare in Sec.~\ref{ss:stable-cone-conditions} the inequalities to be checked to establish its correctness (Lemmas~\ref{lem:stable-cone-crit-Fy} and~\ref{lem:stable-cone-crit-Fx}); Theorems~\ref{t.Fxy} and~\ref{t.main} are deduced from these lemmas, as discussed in Sec.~\ref{s:real-pf-of-t.Fxy}. For the reader's convenience, we assemble a full formal description of the cone field in a ``dictionary'' section, Appendix~\ref{sec:recipe}. 

Lemmas~\ref{lem:stable-cone-crit-Fy} and~\ref{lem:stable-cone-crit-Fx} require checking of some explicit polynomial inequalities. Prior to giving a formal proof, we provide numerical simulations (non-rigorous, yet allowing us to visualize) in Sec.~\ref{s:numerical-sim}. Finally, the formal proofs of these lemmas are based on elementary arguments (``a polynomial with positive coefficients takes positive values when all the variables are positive''), but are a bit technical in their realization. They are provided in Appendix~\ref{sec:appendix:algebra}. 

In Section~\ref{ss:proof-of-extension} we prove Theorem~\ref{t.extension}, providing a description of an extension procedure for the cone field. Finally,  Appendix~\ref{sec:appendix:renormalization} is devoted to a renormalization skew product (and its hyperbolicity) point of view on our results, as well as to a discussion of the relation between it and the trace maps~$\Ts_a$.

\subsection{Tool and computational resource disclosure} The key algebraic inequalities discussed in Appendix~\ref{sec:appendix:algebra}, in part, are proven with assistance of a Computer Algebra System, \texttt{SageMath}. The simulation figures, notably those listed in Section~\ref{s:numerical-sim}, are generated by \texttt{Python}. Figure~\ref{fig.Cayley} is generated by \texttt{Maple}. The authors did not use LLM-based AI tools for the development of the contents, except the use of ChatGPT~6 by OpenAI for some grammatical and/or literature aids.

\subsection*{Acknowledgements} The authors would like to thank 
Siegfried Beckus, 
Aaron Brown, 
Serge Cantat, 
Nguyen-Bac Dang, 
Jake Fillman, 
Svetlana Jitomirskaya,
Alexandro Luna, 
Florestan Martin-Baillon, and
Roland Roeder, 
for helpful discussions and comments regarding this work.

\section{Preliminaries}
\label{ss:preliminaries}

In this section we provide some basic properties of the trace maps and the Markov surfaces that we will use to construct the invariant cone field. First, we will present a convenient way to represent compositions of any trace maps from a countable sequence $\{\Ts_a\}$ as compositions of just two maps, $F_x$ and $F_y$, that leave one of the coordinates invariant (perhaps, post-composed with a transposition of coordinates). Then we will describe and introduce the notations for some of the symmetries of the Markov surfaces. Next, we will describe the ``recurrence region'' $\mR_\lambda$ and provide the proof of Proposition \ref{p.relation}. Finally, we will describe the dynamics of each of the maps $F_x, F_y$ on a Markov surface $S_\lambda$. 

\subsection{Maps \texorpdfstring{$\Fx$ and $\Fy$}{Fx and Fy}} 
 %Let us reformulate our main result, Theorem~\ref{t.main}. To do so, 
 Given a Markov surface $S_{\lambda}$, consider maps $\Fx,\Fy:S_\lambda\to S_\lambda$, defined as
 \begin{equation}
     \Fx = G, \quad \Fy = H \circ G \circ H,
 \end{equation}
 where $G$ and $H$ were defined in (\ref{e.tracemap}), so that 
\[
\Fx(x,y,z)=(x,z,xz-y), \quad \Fy(x,y,z)=(z,y,yz-x).
\]
Then one has 
\begin{align}
\label{eqn:trace-map-single}
&\Ts_a = H\Fy^a = \Fx^aH, \\
\label{eqn:trace-maps-Fx-Fy}
&\Ts_{a_2} \Ts_{a_1} = \Fx^{a_2} \Fy^{a_1}.
\end{align}
In the light of the discussion in Section \ref{ss.motivation}, if we let $(x,y,z)$ be the image of a pair $(A,B)\in \SL(2,\R)^2$ of matrices under the map 
\[
(A,B)\mapsto (\tr A, \tr B, \tr AB),
\]
the maps $\Fx$ and $\Fy$ can be seen as the projections of transformations 
\[
(A,B)\mapsto (A,AB), \quad (A,B)\mapsto (BA,B).
\]
As we have seen in general discussions of $\Out(F_2)$-actions, the trace of the commutator of the matrices $A$ and $B$, and hence the polynomial 
\[\tr ABA^{-1}B^{-1}=P_{FV}(\trace A,\trace B,\trace AB)+2=x^2+y^2+z^2-xyz-2\]
is invariant under the maps $\Fx$ and $\Fy$. Hence, these maps preserve the Markov surfaces $S_\lambda$. 

%As we will see 
In Theorem~\ref{t.Fxy} below we will be constructing the cone field  invariant under the maps~$\Fx,\Fy$. The advantage of this reformulation is that one has to check the invariance only under two maps instead of each map from a countable family~$\{\Ts_a\}_{a\in\N}$.

\subsection{Symmetries of the Markov surface}
Throughout the proof, we will be using some symmetries of the Markov surface. Namely: 
\begin{itemize}
    \item For any two of three coordinates $x,y,z$, interchanging them leaves the Markov surface $S_{\lambda}$ invariant. We denote these maps by $\sigma_{xy}, \sigma_{xz}$ and $\sigma_{yz}$ and call them \emph{transpositions}:
     \begin{align*}
        &\sigma_{xy}:(x,y,z)\mapsto (y, x,z),\\
        &\sigma_{xz}:(x, y, z)\mapsto (z, y, x), \\ 
        &\sigma_{yz}:(x,y,z)\mapsto (x, z, y). %, \quad \text{etc.};
\end{align*}    
    These maps are orientation-reversing.
    %each such symmetry is orientation-reversing map of the Markov surface $S_{\lambda}$
    \item For any two of three coordinates $x,y,z$, the map simultaneously changing their signs, leaves the Markov surface $S_{\lambda}$ invariant, which appears as rotations by angle $\pi$ along the coordinate axes. We denote these maps by $\tau_{xy}, \tau_{xz}$ and $\tau_{yz}$ and call them \emph{sign change maps}:
 \begin{align*}
        &\tau_{xy}:(x,y,z)\mapsto (-x,-y,z),\\ &\tau_{xz}:(x, y, z)\mapsto (-x, y, -z), \\ &\tau_{yz}:(x,y,z)\mapsto (x, -y, -z). %, \quad \text{etc.};
\end{align*}
    These maps are orientation-preserving. Let
    \[\scgroup=\{1,\tau_{xy},\tau_{xz},\tau_{yz}\}\]
    be the group generated by these sign change maps.
    \item Finally, for any of the three coordinates there is a \emph{Vieta involution} associated to it; we denote these maps $\VIx$, $\VIy$, $\VIz$:
 \begin{align*}
        &\VIx:(x,y,z)\mapsto (yz-x,y,z),\\
        &\VIy:(x,y,z)\mapsto (x,xz-y,z),\\
        &\VIz:(x,y,z)\mapsto (x,y, xy-z).
        %\quad \text{etc.};
\end{align*}
    These maps are orientation-reversing.
\end{itemize}
All maps above preserve the ``area'' 2-form
\begin{equation}
    \label{eqn:symplectic-form}
    \Omega = \frac{dx\wedge dy}{2z-xy}=\frac{dy\wedge dz}{2x-yz}=\frac{dz\wedge dx}{2y-xz},
\end{equation}
up to a factor $\pm 1$ depending on their orientations. For instance, we have $\tau_{xy}^\ast\Omega=\Omega$ while $\sigma_{xy}^\ast\Omega=\VIz^\ast\Omega=-\Omega$.

The following statement can be verified by  straightforward calculations:
\begin{lemma}
 The following relations hold:
\begin{enumerate}
    \item  The maps $\Fx,\Fy$ can be written in terms of these involutions:
\[
    \Fx= \sigma_{yz} \VIy = \VIz \sigma_{yz}, 
\]
\[
    \Fy= \sigma_{xz} \VIx = \VIz \sigma_{xz}.
\]
\item Sign change maps $\tau_{\bullet}$ commute with the Vieta involutions, and satisfy conjugacy relations under the transpositions of the coordinates:
\[
    \sigma_{xy}\tau_{xz}\sigma_{xy} = \tau_{yz}, \quad \text{etc.}
\]
\item Similar relations apply to  compositions of $\tau_{\bullet}$  with $\Fx,\Fy$:
\[
    \Fx \tau_{xz} = \tau_{xy} \Fx, \quad \text{etc.}
\]
\end{enumerate}
\end{lemma}

\begin{remark}
One can show that the group of invertible polynomial maps preserving the Fricke--Vogt invariant $P_{FV}$ and having a fixed point at $(2, 2, 2)$ is isomorphic to $\PGL(2, \mathbb{Z})$. For each of these maps the group of its symmetries and reversal symmetries can be explicitly described, see \cite{BR97}. 
\end{remark}

\subsection{The recurrence region and the outer space}
\label{sec:outer-space}

Here we provide the proof of Proposition~\ref{p.relation}, even if it is certainly known, both for completeness and convenience of a reader, and also to be able to formulate and use it in a form convenient for us. For similar statements regarding recurrence regions of the Sturmian trace maps see~\cite{BIST, S87}, and also~\cite[Theorem 10.5.4]{DF24}.

Recall that we have defined the \emph{recurrence region} $\mR_\lambda$ as
\[\mR_\lambda := \{(x,y,z)\in S_\lambda : |x|\le 2\text{ or }|y|\le 2\}.\]
Define the \emph{outer space} $\mO_\lambda$ as
\[\mO_\lambda:=\{(x,y,z)\in S_\lambda : |z|>\max(|x|,|y|),\min(|x|,|y|)\geq2\}.\]
Let $\mathfrak{m}(x,y,z)=\min(|x|,|y|)$ be the \emph{weight} of $p=(x,y,z)$: then $\mR_\lambda=\{\mathfrak{m}\le 2\}$ and $\mO_\lambda\subset\{\mathfrak{m}\ge 2\}$. By the design of $\mO_\lambda$, for $p\in\mO_\lambda$, its weight increases under $\Fx$ or $\Fy$: $\mathfrak{m}(p)\le\mathfrak{m}(\Fx(p))$, etc. 
It will be convenient to use the 1-norm  $\|p\|=|x|+|y|+|z|$ for a point $p=(x,y,z)\in\R^3$.
\begin{proposition}
    \label{lem:recurrence-region-outer-space}
    \begin{enumerate}[(a)]
        \item\label{i:p2.3-a} For any $p\in\mO_\lambda$, one has 
        $$\Fx(p)\in \mO_\lambda, \ \Fy(p)\in \mO_\lambda,$$ and 
        $$\|\Fx(p)\|>\|p\|, \  \|\Fy(p)\|>\|p\|.$$
        \
        %applying $\Fx$ or $\Fy$ to $p$ we have its image landing on $\mO_\lambda$ and strictly increasing the 1-norm.
        \item\label{i:p2.3-b} For any $p\in\mR_\lambda$, one has
        $$
        \Fx(p)\in \mR_\lambda\cup\mO_\lambda,\ \ \Fy(p)\in \mR_\lambda\cup\mO_\lambda.
        $$ 
        %then $\Fx(p)$ and $\Fy(p)$ are in $\mR_\lambda\cup\mO_\lambda$.
        \item\label{i:p2.3-c} For any $p\in S_\lambda\setminus(\mR_\lambda\cup\mO_\lambda)$, either $\Fx(p)\in \mR_\lambda\cup\mO_\lambda$, or $\|\Fx(p)\|< \|p\|-\lambda$. An analogous statement holds for $\Fy(p)$.  %applying $\Fx$ or $\Fy$ to $p$ we have its image to be either (i) landing on the union $\mR_\lambda\cup\mO_\lambda$, or (ii) strictly decreasing the 1-norm.
    \end{enumerate}
\end{proposition}

In other words, the conclusion~(\ref{i:p2.3-a}) of Proposition~\ref{lem:recurrence-region-outer-space} implies that the orbit of any point in $\mO_\lambda$ stays there forever, tending towards infinity. Meanwhile, conclusion~(\ref{i:p2.3-c}) implies that any orbit eventually reaches $\mR_\lambda \cup \mO_\lambda$. Thus, from Proposition~\ref{lem:recurrence-region-outer-space} one gets Corollary~\ref{lem:recurrence-region-dynamics} below; in turn, this corollary immediately implies Proposition~\ref{p.relation}, as any bounded orbit actually can reach only $\mR_{\lambda}$, and by conclusion~(\ref{i:p2.3-b}) of Proposition~\ref{lem:recurrence-region-outer-space} should stay in~$\mR_\lambda$ all the time after having reached it.

\begin{corollary}
\label{lem:recurrence-region-dynamics}
    Let $\overline{a}=(a_1,a_2,\ldots)$ be a sequence of natural numbers. Given a point  $p\in S_\lambda$, $\lambda>0$,  define $p_n=\Ts_{a_n}\cdots \Ts_{a_1}(p)$.
    \begin{enumerate}[(a)]
        \item For any $p\in\mO_\lambda$, the sequence $\{p_n\}$ diverges to infinity.
        \item For any $p\in S_\lambda\setminus(\mR_\lambda\cup\mO_\lambda)$, there is $n_0>0$ such that for any $n\geq n_0$, we have $p_n\in\mR_\lambda\cup\mO_\lambda$.
    \end{enumerate}
\end{corollary}

\begin{proof}[Proof of Proposition~\ref{lem:recurrence-region-outer-space}]
We will provide the proof %of Proposition~\ref{lem:recurrence-region-outer-space} 
for the map $\Fx$; due to the $\sigma_{xy}$-symmetry, analogous statements for $\Fy$ will follow. 

If $p=(x, y, z)$, denote by $(x', y', z')$ the coordinates of $\Fx(p)$, i.e. $x'=x, y'=z, z'=xz-y.$
   % Write the coordinates of $p$ as $p=(x,y,z)$. Denote its 1-norm by $\|p\|$. Define $\tilde{y}=xz-y$.
    Observe that, if $|x|\ge 2$ and $|z|\ge 2$, then we have
    \begin{equation}\label{eq:xz-bound}
        |xz|\ge 2\cdot\max(|x|,|z|),
    \end{equation}
    since we can bound $|xz|$ below by both $2|x|$ and $2|z|$. If, in addition, $\max(|x|,|z|)>|y|$, we furthermore have
    \begin{align*}
        |z'|=|xz-y|&\ge |xz|-|y| \\
        &\ge 2\max(|x|,|z|)-|y| \\
        &>\max(|x|,|z|)=\max(|x'|,|y'|);
    \end{align*}
    thus, $|x|\ge 2$, $|z|\ge 2$, and $\max(|x|,|z|)>|y|$ implies
    \begin{equation}\label{eqn:261204-1}
        |z'|>\max(|x'|,|y'|).
    \end{equation}
    
    (a) %By the $\sigma_{xy}$-symmetry, it suffices to     
    Let us verify that $\|\Fx(p)\|>\|p\|$ and $\Fx(p)\in\mO_\lambda$ if $p\in\mO_\lambda$. 

    First, we have $\mathfrak{m}(\Fx(p))\ge\mathfrak{m}(p)\ge 2$. Next, as $|x|\ge 2$, $|z|>|x|\ge 2$, and $\max(|x|,|z|)=|z|>|y|$ yields $|z'|>\max(|x'|,|y'|)$ by \eqref{eqn:261204-1}. Hence $\Fx(p)\in\mO_\lambda$. Furthermore,
%     and 
%     We have
%     \begin{align*}
%         |z'| = |xz-y| 
%         &\geq |xz|-|y| \\
%         &\geq 2|z|-|y| =|z|+(|z|-|y|) \\
%         &>|z|>|y|.
%     \end{align*}
% This implies that 
\begin{align*}
    \|\Fx(p)\|=|x'|+|y'|+|z'|&=|x|+|z|+|z'| \\
    &>|x|+|z|+|z|>|x|+|z|+|y|=\|p\|.
\end{align*}
% $$
% \|\Fx(p)\|=|x'|+|y'|+|z'|=|x|+|z|+|z'|>|x|+|z|+|y|=\|p\|.
% $$
% Moreover, since $|z'|>|z|=|y'|>|x|=|x'|\ge 2$, we get $\Fx(p)\in \mO_\lambda.$
    % This suffices to verify the norm estimate, as $\Fx(p)=(x,z,\tilde{y})$. Moreover, as $|\tilde{y}|>|z|>|x|\geq 2$, this suffices to verify $\Fx(p)\in\mO_\lambda$.

    (b) Let us  show that if $p\in\mR_\lambda$ and $\Fx(p)\notin\mR_\lambda$, then $\Fx(p)\in\mO_\lambda$. Under these assumptions, $|x|\le 2$ or $|y|\le 2$, and $|x'|>2$, $|y'|>2$. Since $x'=x$ and $y'=z$, we must have $|x|> 2$, $|y|\le2$, and $|z|> 2$.

    As we have $|x|>2$, $|z|>2$, and $\max(|x|,|z|)>2\ge |y|$, we conclude that $|z'|>\max(|x'|,|y'|)$ by \eqref{eqn:261204-1}. Moreover, we can estimate the weight $\mathfrak{m}(\Fx(p))=\min(|x|,|z|)\ge 2$, concluding that $\Fx(p)\in\mO_\lambda$.
    % As this holds for our situation, 
    %     %If we unwrap the hypotheses, we have $|x|\geq 2$, $|y|<2$, and $|z|\geq 2$.
    % Hence we have
    % %Under these hypotheses, we have
    % \begin{align*}
    %     |z'| &= |xz-y| \\
    %     &\geq |xz|-|y| \ge |xz|-2 \\
    %     &> 2|x|-2=|x|+(|x|-2)> |x|.
    % \end{align*}
    % This implies $|z'|>|x|=|x'|$. Similarly one can show that $|z'|>|z|=|y'|$. 
    % Also, we have $|y'|=|z|>2$ and $|x|=|x'|>2$. Therefore, $\Fx(p)=(x', y', z')\in\mO_\lambda$.
    
   % Next, as $|x|\geq 2$ and $|z|\geq 2$, these suffices to verify that $\Fx(p)=(x,z,\tilde{y})\in\mO_\lambda$.

    (c) %By the $\sigma_{xy}$-symmetry, it suffices to show the claim for $\Fx(p)$. 
    If $p\in S_\lambda\setminus(\mR_\lambda\cup\mO_\lambda)$, then we have 
   $$
   |x|> 2, \  |y|> 2, \ \text{and}\ |z|\leq\max(|x|,|y|).
   $$ 
     If $\Fx(p)\notin\mR_\lambda\cup\mO_\lambda$, we additionally have 
     $$
     |z|> 2 \ \text{and}\ |z'|\leq\max(|x|,|z|).
     $$
     Let us deduce from here that $|z'|< |y|-\lambda$. This will imply that 
     \begin{align*}
        \|\Fx(p)\|=|x'|+|y'|+|z'|&=|x|+|z|+|z'| \\
        &<|x|+|z|+(|y|-\lambda)= \|p\|-\lambda.
     \end{align*}
     %$$\|\Fx(p)\|=|x'|+|y'|+|z'|=|x|+|z|+|z'|<|x|+|z|+|y|-\lambda= \|p\|-\lambda.$$
    
        %that We claim a stronger claim here: $|\tilde{z}|\leq|y|-\lambda$ under these hypotheses.

    Since $p=(x, y, z)\in S_\lambda$, we have $x^2+y^2+z^2-xyz=4+\lambda^2,$ which is equivalent to 
    \[
    (2y-xz)^2=4\lambda^2+(x^2-4)(z^2-4).
    \]
    Therefore, we have
    \[
    %\left|y-\frac{\tilde z+y}{2}\right|=
    \frac{1}{2}\left|y-z'\right|=\frac{1}{2}\sqrt{(2y-xz)^2}>\lambda. 
    \]
    At the same time, we have, by \eqref{eq:xz-bound},
    \[
    \frac12\left|{y+z'}\right|=\frac{1}{2}|xz|\ge \max(|x|,|z|)\geq |z'|.
    \]
    Thanks to the identity
    \begin{equation}
    \label{eqn:tropical-cosh-angle-sum-formula}
        |y+z'|+|y-z'|=2\max(|y|,|z'|),
    \end{equation}
    we have
    \[\max(|y|,|z'|)=\frac12\left|y-z'\right|+\frac12\left|{y+z'}\right|>\lambda+|z'|.
    \]
    If $|z'|=\max(|y|,|z'|)$, then we derive a contradiction. So we conclude that $|y|=\max(|y|,|z'|)$, hence $|y|>\lambda+|z'|$ follows, proving the claim.
    
    This completes the proof of  Proposition \ref{lem:recurrence-region-outer-space}.
    % Observe that
    % \begin{enumerate}[(i)]
    %     \item $|y+z'|=|xz|> 2\max(|x|,|z|)\geq 2|\tilde{z}|$, and
    %     \item from $(y-z')^2=(2y-xz)^2=4\lambda^2+(x^2-4)(z^2-4)\geq 4\lambda^2$, that $|y-z'|\geq 2\lambda$.
    % \end{enumerate}
    % The points $(y,z')$ on the plane that satisfy the inequalities $|y+z'|\geq 2|z'|$ and $|y-z'|\geq 2\lambda$ must verify $|z'|\leq|y|-\lambda$. This shows the claim.
\end{proof}

\begin{proof}[Proof of Corollary~\ref{lem:recurrence-region-dynamics}]
    Observe that
    \[\Ts_{a_n}\cdots \Ts_{a_1}=\begin{cases} \Fx^{a_n}\Fy^{a_{n-1}}\cdots \Fx^{a_2}\Fy^{a_1} & (\text{if} \ n\text{ is even}), \\ \sigma_{xy}\Fy^{a_n}\Fx^{a_{n-1}}\cdots \Fy^{a_1} & (\text{if}\ n\text{ is odd}). \end{cases}\]

    (a) From the proof of part (a) of Proposition~\ref{lem:recurrence-region-outer-space} 
    one can see that if $p=(x, y, z)\in \mO_\lambda$, then $z$-coordinate of an image $\Fx(p)$ (or $\Fy(p)$) increases by at least $(|z|-\max(|x|,|y|))>0$, and, moreover, the difference $(|z|-\max(|x|,|y|))$ does not decrease after application of each of the maps $\Fx$ and $\Fy$. This implies that the sequence $\{p_n\}$ diverges to infinity. 
    
    % Because $\Fx$ and $\Fy$ strictly increase the 1-norm on $\mO_\lambda$, the sequence $(\|p_n\|)_{n\in\N}$ is strictly increasing. If its supremum is finite, then $p_n$'s stay in a compact set, and hence one can find $\epsilon>0$ such that $\|p_{n+1}\|\geq\|p_n\|+\epsilon$ for all $n$. Hence $(\|p_n\|)_{n\in\N}$ cannot be bounded. Contradiction.

    (b) If for some $n_0\in \mathbb{N}$ one has $p_{n_0}\in\mR_\lambda\cup\mO_\lambda$, then $p_n\in\mR_\lambda\cup\mO_\lambda$ for all $n\geq n_0$. Assume now that 
     $p_n\notin\mR_\lambda\cup\mO_\lambda$ for all $n\geq 1$. Then $\{\|p_n\|\}_{n\in\N}$ is a strictly decreasing sequence and, moreover, due to part $(c)$ of  Proposition~\ref{lem:recurrence-region-outer-space}, we have that $\|p_{n}\|<\|p_{n-1}\|-\lambda a_n$ for all $n>1$. This leads to a contradiction, as for $n$ sufficiently large we would have $\|p_n\|<0$.
\end{proof}

\subsection{Ellipticity regions \texorpdfstring{$\Rx,\Ry$}{Rx,Ry} and the sets \texorpdfstring{$\Delta$}{Δ}}\label{ss:bands}

\subsubsection{Behaviors of $\Fx$}
\begin{figure}[htbp]
    \centering
    \includegraphics[width=0.95\linewidth]{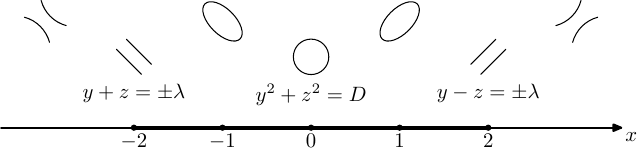}
    \\[8mm]
    \includegraphics[width=0.75\linewidth]{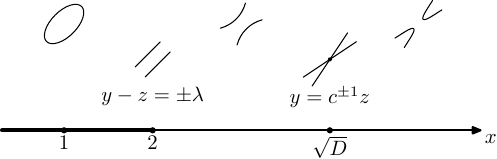}
    \caption{The sections $x=\textsf{const}$ of the Markov surface; bold interval $(-2,2)$ in the $x$ axis corresponds to the sections whose union forms the open cylinder that is the interior of the~$\Rx$ region. Top: region $x\in (-2-\epsilon,2+\epsilon)$; bottom: $x>0$. Here  $D=4+\lambda^2$ and $c>1$ is defined by $c+c^{-1}=\sqrt{D}$.}
    \label{fig:M-sections-Rx}
\end{figure}

In order to understand the dynamics of the map $\Fx$, it is useful to notice that for every~$x_0$ the section of $S_{\lambda}$ by the plane $\{x=x_0\}$ is invariant under the map~$\Fx$. This section is (see Figure~\ref{fig:M-sections-Rx}): 
\begin{itemize}
\item 
an ellipse for $|x_0|<2$, 
\item a pair of parallel lines $|y\mp z|=\lambda$ for $x_0=\pm 2$, 
\item a hyperbola for $2<|x_0|<\sqrt{D}$, where $D={4+\lambda^2}$,
\item a pair of intersecting lines for $|x_0|=\sqrt{D}$,
\item again a hyperbola for $|x_0|>\sqrt{D}$. 
\end{itemize}

The map $\Fx$ restricted to the plane $\{x=x_0\}$ is a linear map, given by
\begin{equation}\label{eq:Fx-matrix}
\left(
\begin{matrix}
    y \\ z
\end{matrix} 
\right)
\mapsto
\left(
\begin{matrix}
    z \\ x_0 z-y
\end{matrix} 
\right) = \left(
\begin{matrix}
    0  & 1 \\ -1 & x_0
\end{matrix} 
\right)
\left(
\begin{matrix}
    y \\ z
\end{matrix} 
\right).
\end{equation}
This action is elliptic for $|x_0|<2$ %(thence the name for the region $\Rx$) 
and hyperbolic for $|x_0|>2$. This is mirrored by the fact that $\Fx$ corresponds to the map $(A,B)\mapsto (A,AB)$, where the trace of the matrix $A$ is equal to~$x_0$. Finally, we note that for $|x_0|<2$ the action of $\Fx$ on the ellipse $\{x=x_0\}\cap S_{\lambda}$ is conjugate (by a linear transformation) to a rotation by~$\arccos \frac{x_0}{2}$.

\subsubsection{Ellipticity regions}
\begin{figure}[htbp]
    \centering
    \includegraphics[width=0.7\linewidth]{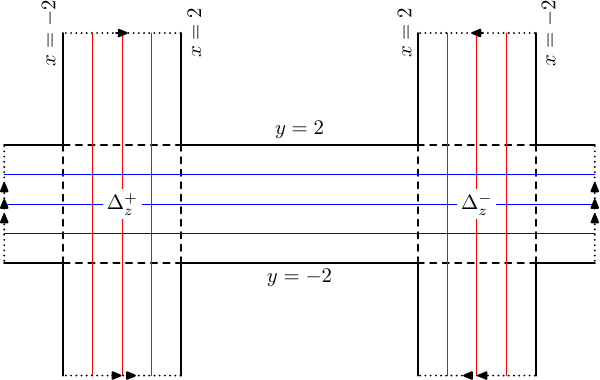}
    \caption{Topology of the set $\mR_{\lambda}$, being glued from the cylinders $\Rx$ and $\Ry$. The blue and red lines are level curves of $x$ and $y$ respectively, the arrows indicate glued segments.
    %First step: $dx=0$ and $dy=0$ boundary lines that bound the cone field on $\Rx$ and $\Ry$ respectively.
    }
    \label{fig:M-dx-dy-topology}
\end{figure}

The difference in the behavior (and the study of the orbits that do not tend to infinity) motivates the consideration of the \emph{ellipticity regions}
\[
\Rx:=\{(x,y,z)\in S_{\lambda} : |x|\le 2\}, \quad 
\Ry:=\{(x,y,z)\in S_{\lambda} : |y|\le 2\},
\]
so that $\mR_{\lambda}=\Rx\cup \Ry$. In particular, this provides a topological description for the recurrence region $\mR_{\lambda}$: it is formed by two topological cylinders $\Rx$ and $\Ry$ (each with four punctured boundary points, as they are bounded by two pairs of lines and not by two circles), glued along the two ``square'' regions $|x|\le 2, |y|\le 2$; see Figure~\ref{fig:M-dx-dy-topology}.

\subsubsection{The $\Delta$-domains} 
The above discussion also motivates us to consider the partition of $S_{\lambda}$ into domains depending on whether each of the coordinates is smaller or larger than~$2$ in absolute value. Namely, we denote by~$\region{Y}$, where $Y\subset \{x,y,z\}$, the part of $S_{\lambda}$ where exactly the coordinates from $Y$ are greater than~$2$ in absolute value, and we write the subsets without brackets or commas. For example, we are writing $\region{xy}$ instead of a heavier notation~$\region{\{x,y\}}$ for the set
\[
\region{xy}:=\{(x,y,z)\in S_{\lambda} : \, |x|>2, \, |y|>2, \, |z|\le2\}.
\]
When only one coordinate is larger than~$2$ in the absolute value, we split the corresponding set $\region{\bullet}$ into two parts $\region{\bullet}^{\pm}$ depending on the sign of this coordinate: 
\begin{align*}
\region{x}^+ &:=\{(x,y,z)\in S_{\lambda} : \, x>2, \, |y|\le2, \, |z|\le2\},
\\
\region{x}^- &:=\{(x,y,z)\in S_{\lambda} : \, x<-2, \, |y|\le2, \, |z|\le2\}.
\end{align*}
If there are more variables in the subscript, we put multiple signs to indicate signs of each:
\begin{align*}
    \region{xz}^{++} &:=\{(x,y,z)\in S_\lambda : x> 2,|y|\le 2, z>2\}, \\
    \region{yz}^{+-} &:=\{(x,y,z)\in S_\lambda : |x|\leq 2,y>2,z<-2\},\quad\text{ etc.}
\end{align*}

Finally, we introduce the domain $\region{0}$ as the union of $\region{\emptyset}$ and $\region{z}$, which is also the intersection of the $x$\smol{} region and the $y$\smol{} region:
\begin{align*}
    \region{0}&:=\region{\emptyset}\cup\region{z}=\Rx\cap\Ry \\
    &=\{(x,y,z)\in S_\lambda : \max(|x|,|y|)\leq 2\}.
\end{align*}
This domain has two components $\region{0}^\pm$, whose sign is determined by whether it contains $\region{z}^+$ or $\region{z}^-$. Equivalently, one can characterize $\region{0}^+$ by
\[\region{0}^+=\{(x,y,z)\in\region{0} : 2z-xy>0\},\]
and $\region{0}^-$ characterized by $2z-xy<0$ (cf. Lemma~\ref{lem:basic-inclusion} in the Appendix).

\ifPieceDiagram
On Figures~\ref{fig:M-scheme-large} and~\ref{fig:M-scheme-small}, we show how the recurrence region $\mR_{\lambda}\subset S_{\lambda}$ is decomposed into these domains for $\lambda>4$ and $0<\lambda<4$ respectively. 
\fi
%\todo[inline]{Add more comments on these pictures? Elaborate captions?}

%\newpage

\section{Construction of the cone field}
\label{ss:cone-field-construction}

\subsection{Cone fields}\label{ss:reformulation}
\subsubsection{Notion of a cone} 
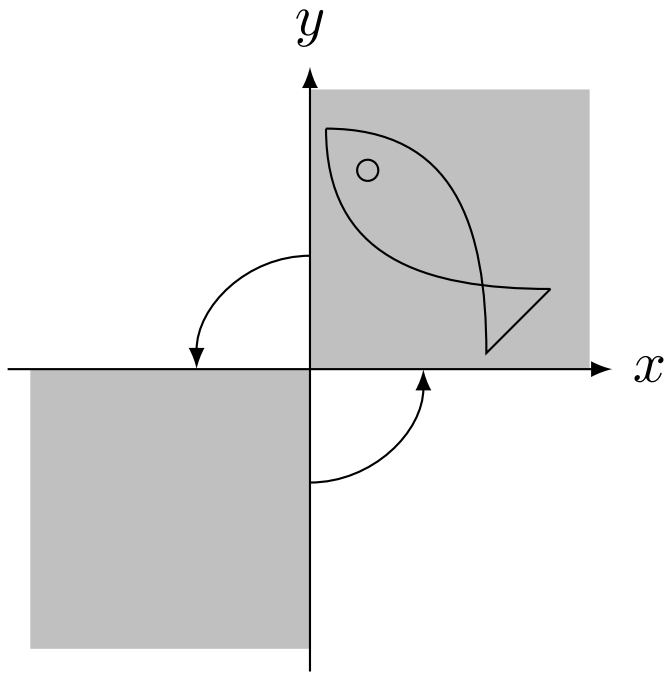
\begin{figure}[htbp]
    \centering
    \begin{tikzpicture}
        \foreach \i in {.15}{
        \fill[opacity=.25] (0,{2-\i}) -- ({2-\i},{2-\i}) -- ({2-\i},0) -- (0,0);
        \fill[opacity=.25] (0,{\i-2}) -- ({\i-2},{\i-2}) -- ({\i-2},0) -- (0,0);
        }
        \draw[-latex] (-2,0) -- (2,0) node[right] {$x$};
        \draw[-latex] (0,-2) -- (0,2) node[above] {$y$};
        \begin{scope}[rotate=-45,scale=.3,xshift=-.5cm,yshift=1cm]
        \draw (3,4) -- (3,2) .. controls (1,4) and (-1,5) .. (-3,3);
        \draw (3,4) .. controls (1,2) and (-1,1) .. (-3,3);
        \draw (-1.7,3) circle ({.07/.3});
        \end{scope}
        \draw[-latex] (90:.75) arc (90:180:.75);
        \draw[-latex] (-90:.75) arc (-90:0:.75);
    \end{tikzpicture}
    \caption{Etymology of `head' and `tail' of a cone. The orientation form $\Omega=dx\wedge dy$ determines a `positive direction' of rotations, and we align a fish along that direction. If the fish enters into the cone ($dx\cdot dy>0$, in the figure), its head heads to the head line ($dx=0$) and tail heads to the tail line ($dy=0$).} \label{fig:head-tail-etymology}
\end{figure}

There are several equivalent definitions of a cone at a point $p\in S_{\lambda}$; we list them here, and in different moments of the proof will be referring to the one that will be most convenient at the moment. Namely, a \emph{cone} at a point $p\in S_{\lambda}$ is: 
\begin{itemize}
    \item A set of vectors $v\in T_p S_{\lambda}$, defined by the condition $\alpha(v)\cdot \beta(v)>0$ for some non-proportional 1-forms $\alpha,\beta \in (T^*_p)S_{\lambda}$. The lines in $T_p S_\lambda$, given by the equations $\alpha=0$ and $\beta=0$, are called the \emph{boundary lines} of the cone. Note that we deliberately exclude zero vector, and define the cone as an open subset (so the boundary lines are excluded). A cone $C_p$ defined in this way will be written as
    \[C_p=(\alpha\cdot\beta>0).\]
    \item An open interval (nonempty, proper, and not a point complement) in the projectivization of the tangent space $\P (T_p S_{\lambda})$ (that is the image of the cone under the projectivization map). 
    \item An ordered pair of distinct lines $\alpha=0$ and $\beta=0$ (that are boundary lines of the cone) in $T_p S_\lambda$, where $\alpha\wedge \beta$ is proportional to the area form $\Omega$ with a positive coefficient; we call these lines \emph{head} and \emph{tail} respectively (see Figure~\ref{fig:head-tail-etymology}). We write
    \[C=(\alpha,\beta)=(\alpha=0,\beta=0)\]
    for the cone $C$ defined in this way.\footnote{For practical uses, we can relax the requirement that $\alpha\wedge\beta$ is positively proportional to $\Omega$ to that the wedge is a nonzero multiple of $\Omega$. However, if we want to interpret $v\in C_p$ by the inequality $\alpha(v)\cdot\beta(v)>0$, the requirement is strict.}
    
    \item An ordered pair of distinct points in $\P(T_p S_\lambda)$, such that with the induced orientation, the corresponding interval in $\P(T_p S_\lambda)$ is oriented from the second to the first of them. 
\end{itemize}
In particular, the cones are automatically assumed to be non-degenerate. We say that a \emph{cone field}~$C$ is defined in a domain $\mathcal{D}\subset S_{\lambda}$, if at every point $p\in\mathcal{D}$ a cone $C_p$ at a point $p$ is defined, and the dependence of $C_p$ on the point $p\in\mathcal{D}$ is continuous.

\subsubsection{Inclusion of cones} 
As cones are subsets of the tangent space $T_pS_\lambda$, the \emph{inclusion} of two cones $C_1\subset C_2$ is a clear notion. This inclusion is
\begin{itemize}
    \item \emph{strict in heads} (\emph{tails}, resp.) if the head lines (tail lines, resp.) of $C_1$ and $C_2$ are distinct; and
    %\emph{strict in heads} (\emph{tails}, resp.) if the head (tail, resp.) endpoints of $I_1$ and $I_2$ are distinct; and
    \item \emph{strict}, denoted by $C_1\Subset C_2$, if it is strict in both heads and tails.
\end{itemize}

\subsubsection{Image cone fields}
Finally, given a symmetry $\varphi:S_{\lambda}\to S_{\lambda}$ of a Markov surface, once a cone field $C$ is defined on a subset $U$, we define the \emph{image cone field} $\varphi_\ast C$ on $\varphi(U)$ by
\begin{equation}
\label{eqn:image-cone-field-Markov}
    (\varphi_\ast C)_q=D\varphi(C_{\varphi^{-1}(q)})\subset T_qS_\lambda,
\end{equation}
for any $q\in\varphi(U)$. 
Given the pair notation $C=(\alpha,\beta)$, we calculate $\varphi_\ast C$ by
\begin{equation}
\label{eqn:image-cone-field-formula}
\varphi_\ast C=\begin{cases} (\varphi_\ast\alpha,\varphi_\ast\beta) & (\text{if $\varphi$ is orientation-preserving}), \\ (\varphi_\ast\beta,\varphi_\ast\alpha) & (\text{if $\varphi$ is orientation-reversing}).\end{cases}
\end{equation}
Note that the head/tail switch for the orientation-reversing case. %We refer to Appendix~\ref{sec:appendix:image-cone-field} for proofs that $\varphi_\ast C$ defines a cone field and the formula~\eqref{eqn:image-cone-field-formula} works.

The image cone field features covariant functorial relations: if we take a further image cone field by another symmetry $\psi$, then we have
\[\psi_\ast(\varphi_\ast C)=(\psi\varphi)_\ast C.\]

\subsection{Reformulation of the result}\label{ss:thm3.1} The terms developed above permit us to reformulate Theorem~\ref{t.main} as follows:

\begin{theorem}\label{t.Fxy}
    There exists a continuous cone field $C$ on the recurrence region $\mR_\lambda$ that is preserved by $H=\sigma_{xy}$ and the group $\scgroup$, that satisfies the following inclusion properties:
    \begin{enumerate}[\rm(a)]
        \item\label{enum:t.Fxy-x} $C\subset (\Fx)_\ast C$ on $\mR_\lambda\cap\Fx(\mR_\lambda)$, strict in tails, and
        \item\label{enum:t.Fxy-y} $C\subset (\Fy)_\ast C$ on $\mR_\lambda\cap\Fy(\mR_\lambda)$, strict in heads.
    \end{enumerate}
    In particular, under the composition $\Fx^a\Fy^b$, the inclusion becomes strict on both sides.
\end{theorem}

It is not difficult to see that Theorem~\ref{t.Fxy} implies Theorem~\ref{t.main}, by \eqref{eqn:trace-map-single} and~\eqref{eqn:trace-maps-Fx-Fy}. 
In fact, the requirement that the cone field is symmetric in $H=\sigma_{xy}$ is powerful enough so that we reduce our goal to the following
\begin{proposition}
\label{lem:t.Fxy-y}
    Let $C$ be a continuous cone field on $\Ry$ that satisfies the following.
    \begin{enumerate}
        \item\label{enum:t.Fxy-1} ($\langle\sigma_{xy},\scgroup\rangle$-symmetry) The restriction of $C$ on $\Rx\cap\Ry$ is $\sigma_{xy}$-invariant; the $C$ itself is $\scgroup$-invariant.
        \item\label{enum:t.Fxy-2y} (Stability (b) in Theorem~\ref{t.Fxy}) We have $(\Fy)_\ast C\supset C$ on $\Ry\cap\Fy(\Ry)$, strict in heads.
        \item\label{enum:t.Fxy-2x} (Stability (a) in Theorem~\ref{t.Fxy}) We have $(\Fx)_\ast C\Supset C$ on $(\Ry\setminus\Rx)\cap\Fx(\Ry\setminus\Rx)$.
    \end{enumerate}
    Then the cone field $\tilde{C}=C\cup(\sigma_{xy})_\ast C$ on $\Ry\cup\sigma_{xy}(\Ry)=\mR_\lambda$ satisfies Theorem~\ref{t.Fxy}.
\end{proposition}
\begin{proof}    
% Indeed, if $C$ is a cone field on $\Ry$ such that
% \begin{enumerate}
%     \item\label{enum:t.Fxy-1} it is $\sigma_{xy}$-symmetric on the intersection $\Rx\cap\Ry$ (see Section~\ref{sec:motivation-0}), and
%     \item\label{enum:t.Fxy-2} it verifies the stable cone conditions as in Theorem~\ref{t.Fxy}(a)(b) (see Lemmas~\ref{lem:stable-cone-crit-Fy} and~\ref{lem:stable-cone-crit-Fx}),
% \end{enumerate}
% then the extension of the cone field on $\Rx$ by $(\sigma_{xy})_\ast C$ yields a continuous cone field and the stable cone conditions on $\Ry$ imply those on $\Rx$, proving the theorem readily. 
The extension of the cone field on $\Rx=\sigma_{xy}(\Ry)$ by $C':=(\sigma_{xy})_\ast C$ is also a continuous cone field on $\Rx$, which coincides with $C$ on $\Ry\cap\Rx$ by (\ref{enum:t.Fxy-1}). So the union $\tilde{C}$ of cone fields is well-defined. Moreover, the stable cone conditions (\ref{enum:t.Fxy-2y}) and (\ref{enum:t.Fxy-2x}) yield
\begin{align}
    (\Fx)_\ast C'\supset C' &\quad\text{ on }\Rx\cap\Fx(\Rx), \label{eqn:t.Fxy-y-1} \\
    (\Fy)_\ast C'\Supset C' &\quad\text{ on }(\Rx\setminus\Ry)\cap\Fy(\Rx\setminus\Ry), \label{eqn:t.Fxy-y-2}
\end{align}
where the former is strict in \emph{tails} (as $\sigma_{xy}$ switches head/tail to tail/head, resp.).

We can combine~(\ref{enum:t.Fxy-2x}) in the statement and~\eqref{eqn:t.Fxy-y-1} to show part (a) of Theorem~\ref{t.Fxy}, because we have
\[\mR_\lambda\cap\Fx(\mR_\lambda)=\left(\Ry\cap\Fx(\Ry)\right)\cup\left(\Rx\cap\Fx(\Rx)\right).\]
A similar reason allows us to combine~(\ref{enum:t.Fxy-2y}) and~\eqref{eqn:t.Fxy-y-2} to have part (b) of Theorem~\ref{t.Fxy}.
\end{proof}

%Our construction thus focuses on defining the cone field~$C$ on~$\Ry$. We can further reduce the domain where the cone field is to be defined due to the following remark.
Although the Proposition above lets us focus on defining the cone field $C$ on $\Ry$, the following remark also allows us to further reduce the domain where the cone field is to be defined. 
\begin{remark}\label{l:sym-small}
    Let $C$ be a cone field defined in some closed domain $\mathfrak{D}\subset S_{\lambda}$, such that for the action of the group $\mG:=\langle H, \scgroup \rangle$ one has 
    \begin{itemize}
        \item $\bigcup_{g\in \mG} g(\mathfrak{D}) = \mR_{\lambda}$,
        \item for any $g\in \mG$ the cone fields $g_\ast C$ and $C$ coincide on the intersection of their domains of definition.
    \end{itemize}
    Then $C$ extends to the unique $\mG$-invariant (continuous) cone field on $\mR_{\lambda}$.
\end{remark}

\subsection{Establishing the choice}\label{ss:motivation}

In this section we informally motivate our construction of the continuous cone field, yet establish working formulas~\eqref{eqn:motivation-0}, \eqref{eqn:motivation-x} and \eqref{eqn:motivation-xz} of the field. The fact that these fields satisfy the stable cone conditions, is not at all obvious and will be a subject of later discussions. 

\subsubsection{Limiting the choice on ellipticity regions; the cone on $\region{0}=\Rx\cap\Ry$}
\label{sec:motivation-0}

\begin{figure}[htbp]
    \centering
    \includegraphics[width=0.7\linewidth]{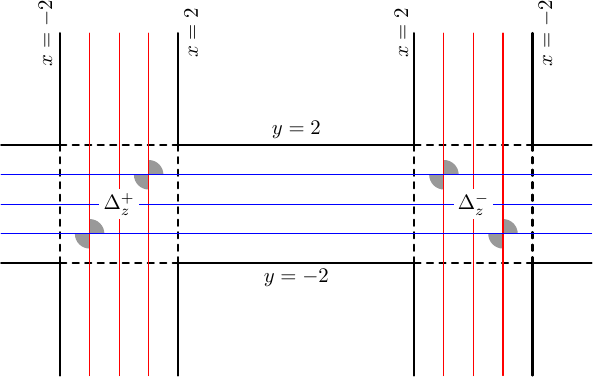}
    \caption{First step: $dx=0$ and $dy=0$ boundary lines that bound the cone field on $\Rx$ and $\Ry$ respectively.}
    \label{fig:M-dx-dy}
\end{figure}

We start by noticing that some part of the choice of the cone field $C$ for Theorem~\ref{t.Fxy} is forced. Namely, 
we have the following statement.
\begin{proposition}
\label{lem:special-boundary-requirement}
Any cone field $C$ defined on the $y$\smol{} region $\Ry$ that verifies property {\rm(b)} of Theorem~\ref{t.Fxy} has the tail $dy=0$. Symmetrically, any cone field $C$ defined on the $x$\smol{} region $\Rx$ that verifies property {\rm(a)} of Theorem~\ref{t.Fxy} has the head $dx=0$.
\end{proposition}
This proposition forces our choice of the cone field on the domain $\region{0}=\region{\emptyset}\cup \region{z}=\Rx\cap \Ry$ to be
\begin{equation}
\label{eqn:motivation-0}
    C_0=(dx,dy),
\end{equation}
as both head and tail boundaries are determined in this domain; see Figure~\ref{fig:M-dx-dy}. Note also that the cone field $C_0$ clearly verifies $(\sigma_{xy})_\ast C_0=C_0$.

%%%%%%%%% SANITY CHECK END

\begin{proof}
    Consider any compact cylinder 
    \[
    \mathrm{Cyl}_{\varepsilon}=\{(x,y,z)\in S_{\lambda} : |y|\le 2-\varepsilon\}\subset \Ry. 
    \]
    As we have already seen, the restriction of $\Fy$ on the ellipse $\{y=y_0\}$ is conjugate to a rotation of the circle by $\arccos \frac{y_0}{2}$, hence there exists a smooth orientation-preserving coordinate change $(\varphi,\theta)$, where $\varphi=-\arccos \frac{y_0}{2}$ (the minus sign is for the orientation purposes), in which the map $\Fy$ takes the form 
    \[
        \FFy: (\varphi,\theta)\mapsto (\varphi,\theta+\varphi).
    \]
    Now, assume that a cone field $C$ satisfies the conclusions of Theorem~\ref{t.Fxy}; let~$C'$ be its image after the $(\varphi,\theta)$ coordinate change. Then, for any point $p'=(\varphi,\theta)$ of the cylinder the $\FFy$-pullback of the cone $C'\restr{p'}$ is contained in $C'\restr{(\FFy)^{-1}(p')}$. At the same time, for any tangent line at any point~$p'$, its images under the iterations of~$(\FFy)^{-1}$ converge to the line given by~$d\varphi=0$; indeed, one has 
    \[
        (\FFy)^\ast (d\theta+t\,d\varphi) = (d\theta+(t+1)\,d\varphi).
    \]
    By continuity, this implies that the line $d\varphi=0$ is contained in the closure of the cone $C\restr{p}$ for every point $p$ in the cylinder, and hence (again by continuity and as $\varepsilon>0$ was arbitrary) for every point $p\in \Ry$.
    % ker( f^*\alpha ) = f^*(ker( \alpha ))

    On the other hand, the $\FFy$-preimages of arbitrarily small clockwise neighborhood of the line $d\varphi=0$ (that is, of the cone with the head $d\varphi=0$ and the tail $d\theta-t^{-1} d\varphi=0$ for arbitrarily small $t>0$) converge to the full plane. However, the set $\mathrm{Cyl}_{\varepsilon}$ is compact, and continuity and non-degeneracy of the cone field make this impossible. This implies that $d\varphi=0$ is a tail of the cone field in the $(\varphi,\theta)$ coordinates, and hence $dy=0$ is the tail of $C\restr{p}$ at any point $p\in \Ry$. The second claim can be either obtained by a repetition of the arguments, or by recalling that the cone field is required to be $\sigma_{xy}$-invariant.
\end{proof}

\subsubsection{Splitting the region $\Ry\setminus \Rx$}

As~$\Fx$ preserves the $x$\smol{} region~$\Rx$, we see that it leaves the partition $\Ry=(\Rx\cap\Ry)\sqcup(\Ry\setminus\Rx)$ invariant. %checking of the invariance of the cone field under~$\Fx$ would be split into two separate parts: checking the invariance on~$\Rx$ and on~$\Ry\setminus \Rx$.
As we already have our choice on the intersection $\Rx\cap\Ry$, we work on the other piece, $\Ry\setminus\Rx$.

This complement is naturally split into two parts: the points of~$\Ry\setminus \Rx$ that under $\Fx$ do not leave the recurrence region $\mR_\lambda$, and the ones that are sent by $\Fx$ to the outer space~$\mO_{\lambda}$. For a point $p=(x,y,z)$ with $|x|>2$, recalling that 
\[
\Fx(p)=\Fx(x,y,z)=(x,z,xz-y),
\]
one gets $\Fx(p)\in \Ry$ if and only if $|z|\le 2$, and hence such points $p$ form exactly the set $\region{x}$. The points of the other type thus belong to $\region{xz}$.

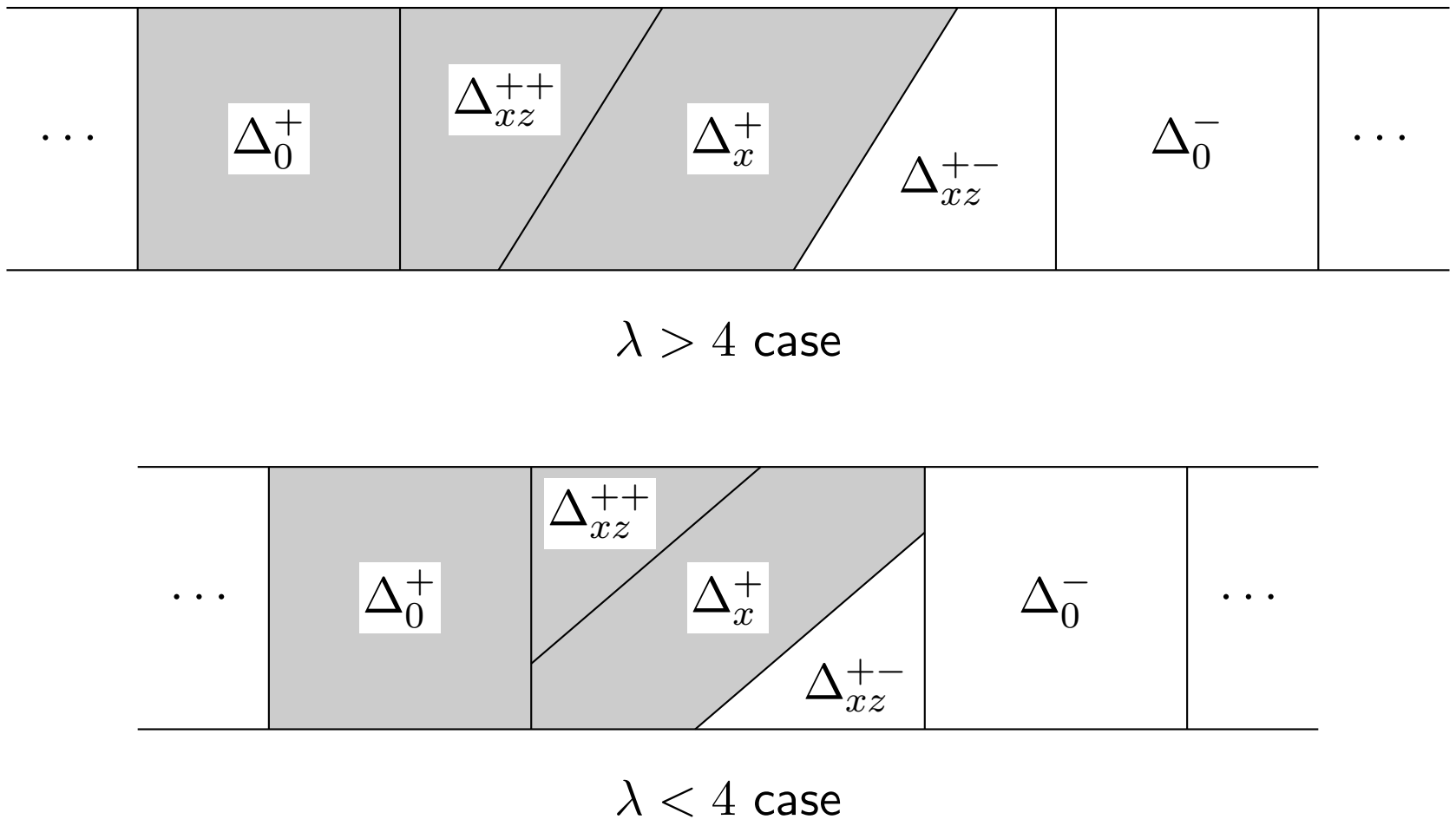
\begin{figure}[htbp]
    \centering
    \begin{tikzpicture}
        \begin{scope}
        \foreach \i/\j in {.75/1.25}{
            % frame
            \draw (-5.5,-1) -- (5.5,-1);
            \draw (-5.5,1) -- (5.5,1);
            
            \node at (-5,0) {$\cdots$};
            \node at (5,0) {$\cdots$};
            
            % boundaries of Del_0
            \draw (-4.5,-1) -- ++(0,2);
            \draw (-2.5,-1) -- ++(0,2);
            
            \draw (4.5,-1) -- ++(0,2);
            \draw (2.5,-1) -- ++(0,2);

            % boundaries of Del_x
            \draw ({2.5-\i},1) -- ++({-\j},-2);
            \draw ({-2.5+\i},-1) -- ++(\j,2);

            % G-fundamental domain
            \fill[opacity=.2] (-4.5,-1) -- ({2.5-\i-\j},-1) -- ({2.5-\i},1) -- (-4.5,1) -- cycle;

            % labels
            %% Del_0+
            \fill[white] (-3.5,0) ++(-.8em,-.7em) -- ++(1.6em,0) -- ++(0,1.4em) -- ++(-1.6em,0) -- cycle;
            \node at (-3.5,0) {$\region{0}^+$};
            %% Del_xz++
            \fill[white] ({-2.5+.4*\i+.4*\j},.3) ++(-1.1em,-.7em) -- ++(2.2em,0) -- ++(0,1.4em) -- ++(-2.2em,0) -- cycle;
            \node at ({-2.5+.4*\i+.4*\j},.3) {$\region{xz}^{++}$};
            %% Del_x+
            \fill[white] (-.8em,-.7em) -- ++(1.6em,0) -- ++(0,1.4em) -- ++(-1.6em,0) -- cycle;
            \node at (0,0) {$\region{x}^+$};
            %% Del_xz+-
            \node at ({2.5-.4*\i-.4*\j},-.3) {$\region{xz}^{+-}$};
            %% Del_0-
            \node at (3.5,0) {$\region{0}^-$};
            }
            
            % range of coupling const
            \node[below] at (0,-1.25) {$\lambda>4$\textsf{ case}};
        \end{scope}
        \begin{scope}[yshift=-3.5cm]
        \foreach \i/\j in {.5/1.75}{
            % frame
            \draw (-4.5,-1) -- (4.5,-1);
            \draw (-4.5,1) -- (4.5,1);

            \node at (-4,0) {$\cdots$};
            \node at (4,0) {$\cdots$};
            
            % boundaries of Del_0
            \draw (-3.5,-1) -- ++(0,2) ++(2,0) -- ++(0,-2);
            \draw (3.5,-1) -- ++(0,2) ++(-2,0) -- ++(0,-2);

            % boundaries of Del_x
            \draw (-1.5,-1) ++(0,\i) -- ++(\j,{2-\i});
            \draw (1.5,1) ++(0,-\i) -- ++(-\j,{\i-2});

            % G-fundamental domain
            \fill[opacity=.2] (-3.5,-1) -- ({1.5-\j},-1) -- (1.5,{1-\i}) -- (1.5,1) -- (-3.5,1) -- cycle;

            % labels
            %% Del_0+
            \fill[white] (-2.5,0) ++(-.8em,-.7em) -- ++(1.6em,0) -- ++(0,1.4em) -- ++(-1.6em,0) -- cycle;
            \node at (-2.5,0) {$\region{0}^+$};
            %% Del_xz++
            \fill[white] ({-1.5+.3*\j},1) ++(0,-.92em) ++(-1.1em,-.7em) -- ++(2.2em,0) -- ++(0,1.4em) -- ++(-2.2em,0) -- cycle;
            \node[below] at ({-1.5+.3*\j},1) {$\region{xz}^{++}$};
            %% Del_x+
            \fill[white] (-.8em,-.7em) -- ++(1.6em,0) -- ++(0,1.4em) -- ++(-1.6em,0) -- cycle;
            \node at (0,0) {$\region{x}^+$};
            %% Del_xz+-
            \node[above] at ({1.5-.3*\j},-1) {$\region{xz}^{+-}$};
            %% Del_0-
            \node at (2.5,0) {$\region{0}^-$};
        }
        
            % range of coupling const
            \node[below] at (0,-1.25) {$\lambda<4$\textsf{ case}};
        \end{scope}
    \end{tikzpicture}
    \caption{Splitting of $\Ry$ into $\region{\bullet}$-domains. Top: $\lambda>4$, bottom: $\lambda<4$. Highlighted is the union $\overline{\Delta}_0\cup \overline{\Delta}_x^+\cup \overline{\Delta}_{xz}^{++}$; the union of its $\scgroup$-images covers~$\Ry$.}
    \label{fig:domains-in-Ry}
\end{figure}

We will define the head line fields on $\region{x}$ and $\region{xz}$ separately (in Sections~\ref{s:Delta-x} and~\ref{s:Delta-xz} below respectively), ensuring, that these definitions provide the same line field on the common boundary of these domains (including $\region{0}$), and that they satisfy the invariance under~$\scgroup$. Due to Remark~\ref{l:sym-small}, it suffices to define these lines on $\region{x}^+$ and on $\region{xz}^{++}$, then extending by the action of~$\scgroup$. On Figure~\ref{fig:domains-in-Ry}, a part of $\Ry$ is shown, together with its splitting into $\region{\bullet}$-domains.

\subsubsection{Cone field on $\region{x}$.} \label{s:Delta-x}

\begin{figure}[htbp]
    \centering
    \includegraphics[width=0.25\linewidth]{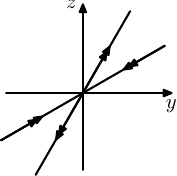} \quad
    \includegraphics[width=0.25\linewidth]{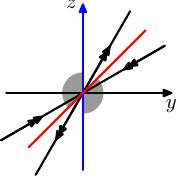}
    \caption{%
    The dynamics of $\Fx$ restricted on the plane $x=x_0$ with $x_0>2$ (left) and the choice of the cone field on~$\region{x}^+$. %
    }
    \label{fig:Delta-x}
\end{figure}

Note that the transformation~$\Fx$ is defined globally as a transformation of~$\R^3$, and for every fixed $x_0$ it preserves the plane $x=x_0$, and, once $|x_0|>2$, this transformation is hyperbolic. For $x_0>2$, its stable and unstable directions are shown on Figure~\ref{fig:Delta-x}, left. 

For a point $p\in \region{x}^+$, the tail direction $dy=0$ is tilted by $\Fx$ in the negative (clockwise) direction. It is natural to expect the head direction to be tilted in the positive  (counterclockwise) direction (in particular, it should be the case at the point $(\sqrt{4+\lambda^2},0,0)$ that is a fixed point of $\Fx$). 

Note that the line $dz=dy$ has such a property for any $x_0>2$. So this is natural to attempt to take it as the head boundary line on the $\region{x}^+$. That is, we define the cone field on $\region{x}^+$ by 
\[
C_x = (dz-dy,dy),
\]
extending it to $\region{x}$ by the $\scgroup$-invariance (that is, by a simultaneous sign change $\tau_{xz}$):
\begin{equation}
\label{eqn:motivation-x}
    C_x=(\sign(x)\,dy-dz,dy)
\end{equation}

This choice is probably \emph{not} unique, but this is quite a natural one, so we proceed our construction with it. Note also that it agrees with the cone field already defined on $\region{0}$ (for $\lambda\le 4$, when the intersection of their boundaries is nonempty). Indeed, the intersection of the boundaries of $\region{0}^+$ and of $\region{x}^+$ belongs to the line 
\begin{equation}\label{eq:L0-full}
\{x=2, \, z=y+\lambda\},     
\end{equation}
and both head forms $dx$ and $dz-dy$ vanish in restriction to this line.

\subsubsection{Cone field on $\region{xz}$.}\label{s:Delta-xz}

Let us now consider the second piece of $\Ry\setminus\Rx$, $\region{xz}$. As before, it suffices to consider $\region{xz}^{++}$, then extending the cone field by the action of the group~$\scgroup$ of symmetries. 
As for the case of $\region{x}^+$, the tail line field is already fixed to be $dy=0$, so it suffices to define the head boundary line field, that should extend continuously from the neighboring domains, $\region{0}$ and $\region{x}$. On these respective domains, recall that we already have cone fields $(dx,dy)$ and $(dy\pm dz,dy)$.

To fix the choice of the form, let us introduce some notation: let 
\[
P=P_{FV}=x^2+y^2+z^2-xyz-4
\]
be the Fricke--Vogt invariant, given by~\eqref{eq:P-FV} and let $P_1$, $P_2$, $P_3$ respectively be partial derivatives of $P$ by $x$, $y$, $z$. Then we have $dP=P_1\,dx+P_2\,dy+P_3\,dz=0$ on~$S_\lambda$. Our choice for the head form of $\region{xz}^{++}$ is then 
\begin{equation}
\alpha= P_2\, dx - (P_2 + P_3)\, dz.
\end{equation}
Note that this form satisfies the continuity conditions. Indeed, the common boundary between $\region{0}^+$ and $\region{xz}^{++}$ is a segment of the line~\eqref{eqn:L0-full}:
\begin{equation}\label{eqn:L0-full}
    \{x=2,z=y+\lambda\}.
\end{equation}
On this line, we have $P_2=-2\lambda\neq 0$ and $P_2+P_3=(-2\lambda)+2\lambda=0$, so that $\alpha$ is proportional to $dx$.

At the same time, the common boundary between $\region{xz}^{++}$ and $\region{x}^{+}$ is a segment of the line 
\begin{equation}\label{eq:Lx-full}
\{z=2, \, x=y+\lambda\}.     
\end{equation}
On this line, we have $P_2=-2\lambda=-P_1$, so the form $\alpha$ rewrites as
\begin{align*}
    \alpha&=-P_1\,dx-(P_2+P_3)\,dz=-(P_1\,dx+P_3\,dz)-P_2\,dz\\
    &=P_2\,dy-P_2\,dz=P_2\,(dy-dz),
\end{align*}
thus $\alpha$ is proportional to $dy-dz$.

Finally, we need to assure that the cone field $(\alpha,dy)$ is nondegenerate on the domain $\region{xz}^{++}$ of interest. But this follows from Lemma~\ref{lem:base-nondegeneracy} below, which addresses a stronger fact---the cone field $(\alpha,dy)$ on the \emph{closure} $\overline{\region{xz}^{++}}$ is nondegenerate.

Given all the requirements satisfied, we take
\[
C_{xz}\restr{\region{xz}^{++}}=(P_2\,dx-(P_2+P_3)\,dz,dy).
\]
Extending $C_{xz}$ to all of $\region{xz}$ by the action of the sign-changing symmetries group~$\scgroup$, we define the field on $\region{xz}$ by
\begin{equation}
\label{eqn:motivation-xz}
    C_{xz}=(\sign(z)P_2\,dx-(\sign(x)P_2+P_3)\,dz,dy).
\end{equation}

\subsubsection{Completing the definition}

The cone fields $C_0$ on $\region{0}$~\eqref{eqn:motivation-0}, $C_x$ on $\region{x}$~\eqref{eqn:motivation-x}, and $C_{xz}$ on $\region{xz}$~\eqref{eqn:motivation-xz} union to yield the cone field
\begin{equation}
\label{eqn:cone-field-Cy}
    C^y := C_0\sqcup C_x\sqcup C_{xz}
\end{equation}
on $\region{0}\sqcup\region{x}\sqcup\region{xz}=\Ry$. As we have already checked that these cone fields agree on common boundaries of their domains of definition,~\eqref{eqn:cone-field-Cy} defines a continuous cone field on~$\Ry$. 

The cone field~\eqref{eqn:cone-field-Cy} has a sound definition only if, for each point in~$\Ry$, it does not degenerate. We establish this in the following

\begin{lemma}
\label{lem:base-nondegeneracy}
    The cone field $C^y$ does not degenerate along $\Ry$. That is, for each point $p\in\Ry$, $C^y_p=(\alpha^y,dy)$ where $\alpha^y$ is a 1-form \emph{not} proportional to~$dy$.
\end{lemma}

Namely, the lemma requires the following. Consider the head forms $\alpha$ of cone fields $C_0$~\eqref{eqn:motivation-0}, $C_x$~\eqref{eqn:motivation-x}, and $C_{xz}$~\eqref{eqn:motivation-xz}. We then evaluate the wedge $\alpha\wedge dy$, to show that it is nonvanishing, by showing it to be a nonzero multiple of the form $\Omega$~\eqref{eqn:symplectic-form}. See Section~\ref{sec:appendix:algebra:nondegeneracy} in the Appendix.

Finally, defining $C^x := (\sigma_{xy})_\ast C^y$ and taking
\[
C^{full}:=C^x \cup C^y,
\]
we get a cone field everywhere on $\mR_{\lambda}$. In light of Proposition~\ref{lem:t.Fxy-y}, checking that this field satisfies the conclusions of Theorem~\ref{t.Fxy} is equivalent to checking the conditions of this proposition on~$\Ry$.

\subsection{Stable cone conditions}
\label{ss:stable-cone-conditions}

The cone field $C^y$ in \eqref{eqn:cone-field-Cy} is 
$\sigma_{xy}$-symmetric on the intersection $\Rx\cap\Ry=\region{0}$. We thus have to check the hypotheses~(\ref{enum:t.Fxy-2y}) and (\ref{enum:t.Fxy-2x}) of Proposition~\ref{lem:t.Fxy-y}. The former states that in $\Ry$ one has 
\begin{equation}\label{eqn:t.Fxy-Ry-a}
    C^y\subset(\Fy)_\ast C^y,
\end{equation}
strict in heads. The latter states that on $(\Ry\setminus\Rx) \cap \Fx(\Ry\setminus\Rx)$ one has 
\begin{equation}    C^y\restr{\Ry\setminus\Rx}\Subset(\Fx)_\ast(C^y\restr{\Ry\setminus\Rx}). \label{eqn:t.Fxy-Ry-b}
\end{equation}
We will reformulate these conclusions and address them in Sections~\ref{s:Fy-stability} and \ref{s:Fx-stability} below respectively.

\subsubsection{The $\Fy$-stability}\label{s:Fy-stability}
We first discuss how \eqref{eqn:t.Fxy-Ry-a} is proven. Note that the tail boundary of the cone, given by $dy=0$, is $F_y$-invariant. Hence, checking the inclusion~\eqref{eqn:t.Fxy-Ry-a} can be reduced to studying the behaviour of the head line field under the application of~$F_y$. 

To address it, let us introduce the \emph{normalized head vector field} $v^y$ of $C^y$: writing $C^y$ (locally) as $(\alpha^y,dy)$ by a 1-form $\alpha^y$, we let $v^y$ be the vector field on $\Ry$ such that
\begin{enumerate}[(i)]
    \item\label{enum:normalized-head-vf-1} $v^y$ is in the kernel $\alpha^y=0$, and
    \item\label{enum:normalized-head-vf-2} $dy(v^y)=1$.
\end{enumerate}

Such a choice of vector is always possible as long as $C^y$ is nondegenerate (see Lemma~\ref{lem:base-nondegeneracy});  Lemma~\ref{lem:head-vector-field} below allows us to write its components explicitly: %$v^y$ can be found formula-wise.

\begin{lemma}[Formula of a head vector field]
\label{lem:head-vector-field}
    Let $\alpha=A\,dx+B\,dy+C\,dz$ be a nonzero 1-form at a point $p\in S_\lambda$. Then a vector $\tilde{v}\in T_p S_{\lambda}$ on the line $\alpha=0$ can be found as a vector product
    \[
    \tilde{v}=\nabla P|_{p}\times\left(A,B,C\right).
    \]
\end{lemma}
\begin{proof}
    This $\tilde{v}$ is clearly orthogonal to $\nabla P|_{p}$, and its orthogonality to $(A,B,C)$ implies $\alpha(\tilde{v})=0$.
\end{proof}
Applying the conclusion of Lemma~\ref{lem:head-vector-field} to the explicit expressions for the head form $\alpha$ on $\region{0},\region{x},\region{xz}$ and dividing by the $y$ coordinate, one obtains an explicit expression for the vector field~$v^y$. 
(See Appendix~\ref{sec:appendix:algebra}, Section~\ref{sec:appendix:algebra:head-vector-field} for this.)

Now, since (\ref{enum:normalized-head-vf-2}) yields
\[dy((\Fy)_\ast v^y)=(\Fy^\ast dy)(v^y)=dy(v^y)=1,\]
we see that $(\Fy)_\ast v^y$ is the normalized head vector field of $(\Fy)_\ast C^y$. 

\begin{figure}[htbp]
    \centering
    \begin{tikzpicture}
        % frame
        \draw (-5,-1.5) -- (5,-1.5);
        \draw (-5,1.5) -- (5,1.5);
        % dy=0 foliation
        \foreach \i in {-4,-3,...,4}{
        \draw[opacity=.15] (-5,{.3*\i}) -- ++(10,0);
        }
        % y-smol region
        \node[fill=white] at (5,0) {\scalebox{1.8}{$\Ry$}};
        % normal direction
        \draw[fill] (4.5,.9) circle (.05); \draw (4.5,.9) circle (.2) ++(.2,0) node[right] {$\grad P$};

    \begin{scope}[yshift=-.3cm]
        % point labels
        \node[below right] at (-3,0) {$p$};
        \node[below right] at (1,0) {$\Fy(p)$};
        
        % initial cones
        \foreach \i/\j in {.7/45}{
        %% at p
        \fill[opacity=.3] (-3,0) -- ++(\i,0) arc (0:\j:\i) -- ++(\j:{-2*\i}) arc ({180+\j}:180:\i);
        
        \draw[-latex] (-3,0) -- ++(\j:{.9/sin(\j)}) node[above] {$v^y_p$};
        \draw[dashed] (-3,0) -- ++(\j:-1);
        \draw (-3,0) ++(-1,0) -- ++(2,0);

        %% at Fy(p)
        \fill[opacity=.3] (1,0) -- ++(\i,0) arc (0:\j:\i) -- ++(\j:{-2*\i}) arc ({180+\j}:180:\i);
        
        \draw[-latex] (1,0) -- ++(\j:{.9/sin(\j)}) node[right] {$v^y_{\Fy(p)}$};
        \draw[dashed] (1,0) -- ++(\j:-1);
        \draw (1,0) ++(-1,0) -- ++(2,0);
        }

        % image cone
        \foreach \i/\j in {.5/105}{
        \fill[opacity=.4] (1,0) -- ++(\i,0) arc (0:\j:\i) -- ++(\j:{-2*\i}) arc ({180+\j}:180:\i);

        \draw[-latex] (1,0) -- ++(\j:{.9/sin(\j)}) node[above] {$D\Fy\restr{p}(v^y_p)$};
        \draw[dashed] (1,0) -- ++(\j:-1);
        }
    \end{scope}
    \end{tikzpicture}
    \caption{Condition for the $F_y$-stability in $\Ry$}
    \label{fig:Ry-Fy}
\end{figure}
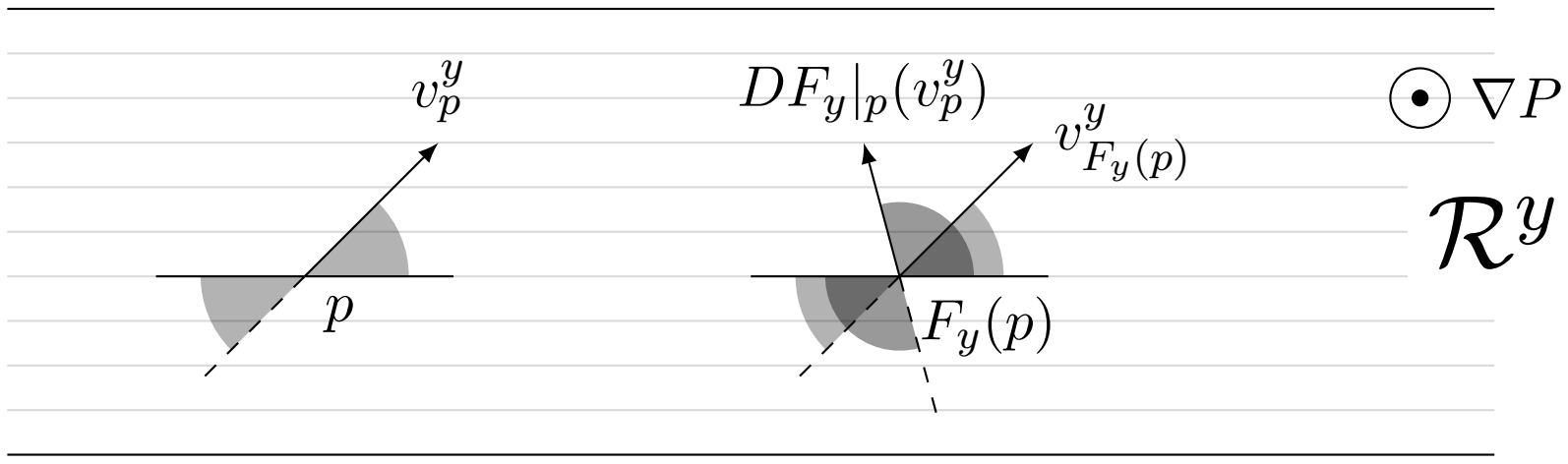

The hypothesis~(\ref{enum:t.Fxy-2y}) of Proposition~\ref{lem:t.Fxy-y} is satisfied, if the application of $\Fy$ to this vector field ``tilts it in the positive direction'' (see Figure~\ref{fig:Ry-Fy}). As the surface~$S_{\lambda}$ is oriented by the external normal field $\grad P = (P_1,P_2,P_3)$, the inclusion property~(\ref{enum:t.Fxy-2y}) is equivalent to the conclusion~\eqref{eqn:numerical-stable-cone-condition} of the following
\begin{lemma}
    \label{lem:stable-cone-crit-Fy}
    Let $v^y$ be the normalized head vector field of~$C^y$ as described above. On $\Ry$, we have
    \begin{equation}
\label{eqn:numerical-stable-cone-condition}
    \nabla P\cdot(v^y\times(\Fy)_\ast v^y)>0;
\end{equation}
equivalently, the cross-product $v^y_{\Fy(p)}\times(\Fy)_\ast v^y_p$ is proportional to $\grad P$ with a strictly positive coefficient for every $p\in \Ry$.
\end{lemma}

We will present numerical simulations, supporting Lemma~\ref{lem:stable-cone-crit-Fy}, as well as Lemma~\ref{lem:stable-cone-crit-Fx} appearing below, later in Section~\ref{s:numerical-sim}, and prove it formally in Appendix~\ref{sec:appendix:algebra} (see Proposition~\ref{lem:appendix:wrapper-for-stable-cone-crit}).

\subsubsection{The $\Fx$-stability}\label{s:Fx-stability}
Next, let us discuss how~\eqref{eqn:t.Fxy-Ry-b} is proven. Observe first that the domain where the inclusion is verified is
\[(\Ry\setminus\Rx)\cap\Fx(\Ry\setminus\Rx)=\Fx(\region{x}),\]
and the $\Fx$-image of $C^y\restr{\region{x}}=C_x$ can be interpreted as a $\Fy$-image of some cone field. Indeed, one has 
\[
\Fx(x,y,z)=(x,z,xz-y) = \Fy(y,z,x).
\]
Hence, $\Fx=\Fy \circ \pi$, where $\pi(x,y,z)=(y,z,x)$ is a cyclic permutation of the coordinates. The image of the cone $C_x$ under $F_x$ thus coincides with the image under $F_y$ of $\pi_{\ast} C_x$, the latter being defined on $\pi(\region{x})=\region{z}$.

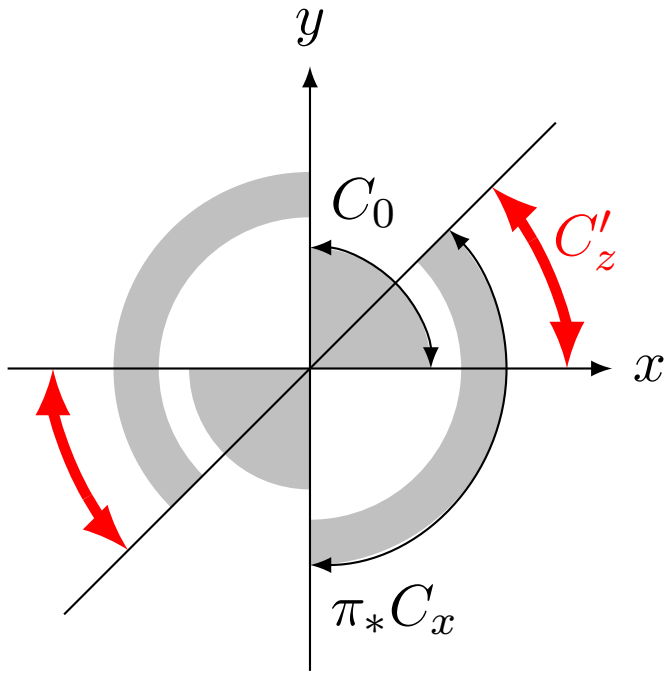
\begin{figure}[htbp]
    \centering
    \begin{tikzpicture}
        \draw[-latex] (-2,0) -- (2,0) node[right] {$x$};
        \draw[-latex] (0,-2) -- (0,2) node[above] {$y$};
        \draw (45:-2.3) -- (45:2.3);
        \foreach \i/\j/\k in {.8/1.3/1}{
        % cone C0
        \fill[opacity=.25] (0:\i) arc (0:90:\i) -- ++(90:{-2*\i}) arc (270:180:\i) -- cycle;
        % cone pi-Cx
        \fill[opacity=.25] (45:\k) -- (45:\j) arc (45:-90:\j) -- ++(90:{\j-\k}) arc (-90:45:\k);
        \fill[opacity=.25] (45:-\k) -- (45:-\j) arc (45:-90:-\j) -- ++(90:{-\j+\k}) arc (-90:45:-\k);
        % label C0
        \draw[-latex] (45:\i) arc (45:90:\i) node[above right] {$C_0$};
        \draw[-latex] (45:\i) arc (45:0:\i);
        % label pi-Cx
        \draw[-latex] (0:\j) arc (0:45:\j);
        \draw[-latex] (0:\j) arc (0:-90:\j) node[below right] {$\pi_\ast C_x$};

        }
        %% INTERSECTION CONE
        \foreach \i/\j in {1.7/red}{
        % positive arc
        \draw[\j,-latex, line width=2pt] (30:\i) arc (30:45:\i);
        \draw[\j,-latex, line width=2pt] (30:\i) arc (30:0:\i);
        % node
        \node[\j,right] at (30:\i) {$C_z'$};
        % negative arc
        \draw[\j,-latex, line width=2pt] (30:-\i) arc (30:45:-\i);
        \draw[\j,-latex, line width=2pt] (30:-\i) arc (30:0:-\i);
        }
    \end{tikzpicture}
    \caption{Intersection $C_z'$ of two cone fields, $C_0$ and $\pi_\ast C_x$, on $\region{z}^+$, drawn with respect to the orientation-preserving coordinates $(x,y,z)\in\region{z}^+\mapsto(x,y)$.}
    \label{fig:intermediate-conefield}
\end{figure}

We have an explicit formulation
\[
\pi_\ast C_x=(\sign(z)\,dx-dy,dx),
\]
defined on $\pi(\region{x})=\region{z}$. Observe that the tail of $\pi_\ast C_x$ is the same as the head of $C_0=(dx,dy)$. Moreover, we have the following intersection (see Figure~\ref{fig:intermediate-conefield} for an illustration on $\region{z}^+\subset\region{z}$).
\begin{lemma}
\label{lem:intersection-C0-piCx}
    On $\region{z}$, we have
    \[
    C_0\cap\pi_\ast C_x=(\sign(z)\,dx-dy,dy).
    \]
\end{lemma}
Let $C_z'=C_0\cap\pi_\ast C_x$ and let $v_z'$ be the head vector field of $C_z'$, normalized so that $dy(v_z')=1$. 

The inclusion~\eqref{eqn:t.Fxy-Ry-b} is then equivalent to the inclusion $(\Fy)_\ast C_z'\supset C^y$, strict in heads (as the inclusion $\pi_\ast C_x \supset C_z'$ is already strict in tails). We claim that such an inclusion is indeed true; translating this to the language of tilting by $\Fy$ of the head vector fields (that is, comparing the directions of $(\Fy)_* v_z'$ and $v^y$), in the same way as before, we see that this is equivalent to the following statement.
\begin{lemma}
    \label{lem:stable-cone-crit-Fx}
    Let $v^y$ and $v_z'$ be normalized head vector fields of cone fields $C^y$ and $C_z'$, respectively. Then we have, on $\Fx(\region{x})$,
    \begin{equation}
\label{eqn:numerical-stable-cone-condition-Fx}
    \nabla P\cdot(v^y\times(\Fy)_\ast v_z')>0.
\end{equation}
\end{lemma}

\subsubsection{How to prove them}

The Lemmas~\ref{lem:stable-cone-crit-Fy} and~\ref{lem:stable-cone-crit-Fx} can be explicitly reduced to a statement on polynomial inequalities in $x$, $y$, and $z$. Thanks to Tarski's quantifier elimination~\cite{Tar}, the announced inequalities theoretically could be proven algorithmically -- although the algorithm often yields unreadable, complicated proofs. So in Appendix~\ref{sec:appendix:algebra} we provide direct algebraic proofs of these inequalities, reducing them to the positivity of polynomials with positive coefficients on positive real numbers.

\subsection{Completing the proofs}
\label{s:real-pf-of-t.Fxy}
Let us deduce our results from Lemmas~\ref{lem:stable-cone-crit-Fy} and~\ref{lem:stable-cone-crit-Fx} above.
\begin{proof}[Proof of Theorems~\ref{t.Fxy} and~\ref{t.main}]
Our construction of the cone field $C^y$ on $\Ry$ satisfies the three hypotheses of Proposition~\ref{lem:t.Fxy-y}: the symmetry by the construction, the stability conditions by Lemmas~\ref{lem:stable-cone-crit-Fy} and~\ref{lem:stable-cone-crit-Fx}. An application of Proposition~\ref{lem:t.Fxy-y} then immediately implies  Theorem~\ref{t.Fxy}, and hence Theorem~\ref{t.main}.
\end{proof}

\subsection{Numerical simulations}\label{s:numerical-sim}

\begin{figure}[htbp]%htbp
    \centering
    \includegraphics[width=0.9\linewidth]{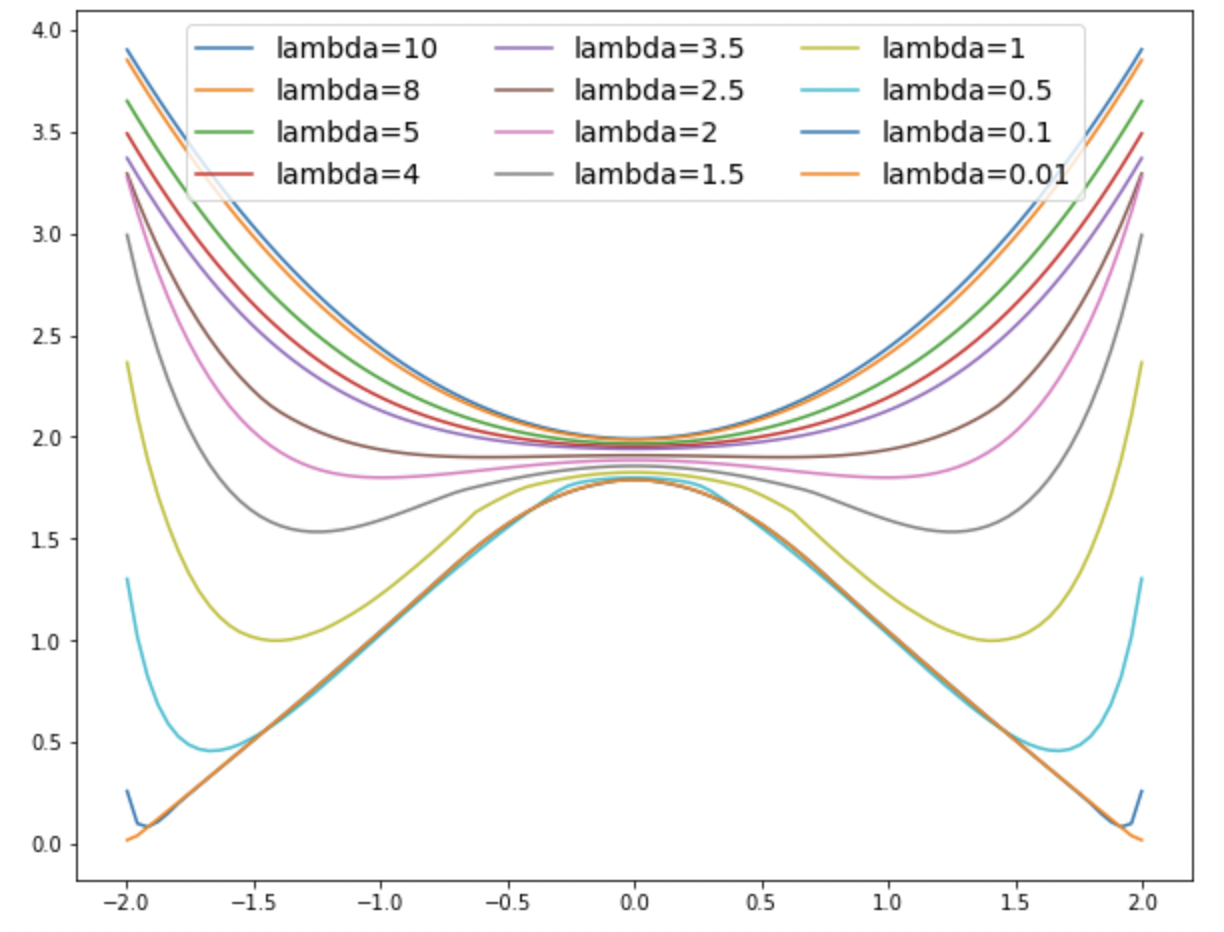} \\
    \includegraphics[width=0.6\linewidth]{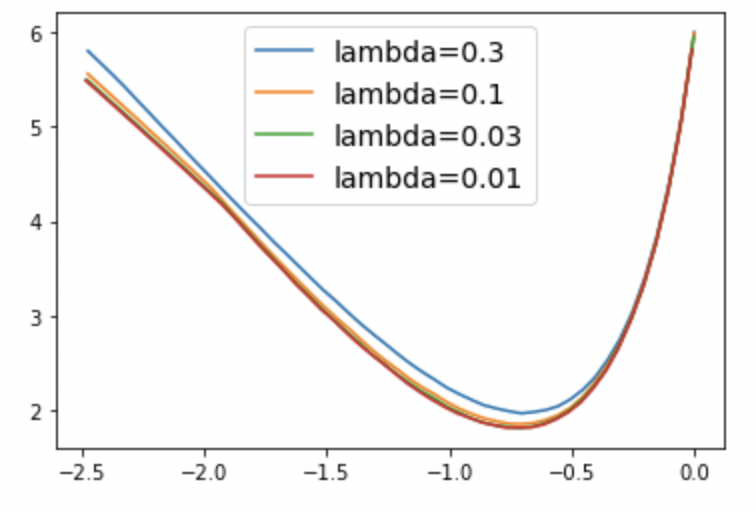} 

    \caption{The graph of the minimum of the scalar product~\eqref{eqn:numerical-stable-cone-condition} over the ellipse $y=y_0$ as a function of $y_0\in [-2,2]$. Top: the graph is rescaled by $\sqrt{5+\lambda^2}$ for comparison, among different values of $\lambda$. Bottom: the graph rescaled near $y_0=2$ for small values of $\lambda$: the graph is drawn as a function of $t\in [-2.5,0]$, where $y_0=2+\lambda t$, and is divided by~$\lambda$.
    %As $\lambda$ approaches~$0$, this function becomes close to $0$ near the endpoints of the interval, so we present its graphs close to the point~$2$ (the function is even, so near $-2$ we get the same result).
    }
    \label{fig:numerical-positivity-head-directions}
\end{figure}

In addition to the rigorous algebraic proofs, one can consider (non-rigorous, but in our opinion, convincing) numerical simulations for the quantities~\eqref{eqn:numerical-stable-cone-condition} and~\eqref{eqn:numerical-stable-cone-condition-Fx}. Namely, for~\eqref{eqn:numerical-stable-cone-condition}, for different values of $\lambda$ (varying from extremely small to quite large ones), we (numerically) evaluate the minimum of this expression over the ellipses $y=y_0$ with a sufficiently dense set of test points on each ellipse, and a sufficiently dense set of levels $y_0\in [-2,2]$. The graphs of these minima are then plotted in Figure~\ref{fig:numerical-positivity-head-directions}; one can see that their behaviour clearly indicates the positivity for large values of~$\lambda$. For smaller values of $\lambda$, the argmins of the minima approach to the endpoints of the interval $[-2,2]$, with the minimum values seemingly approaching to zero; magnifying around these endpoints, we see that these minima still stay positive as $\lambda\to 0$ (with a value close to $2\lambda$ and taken at the points close to $\pm (2-c\lambda)$, $c\approx \frac{2}{3}$, judging from these graphs).

\begin{figure}[htbp]
    \centering
    \includegraphics[width=0.75\linewidth]{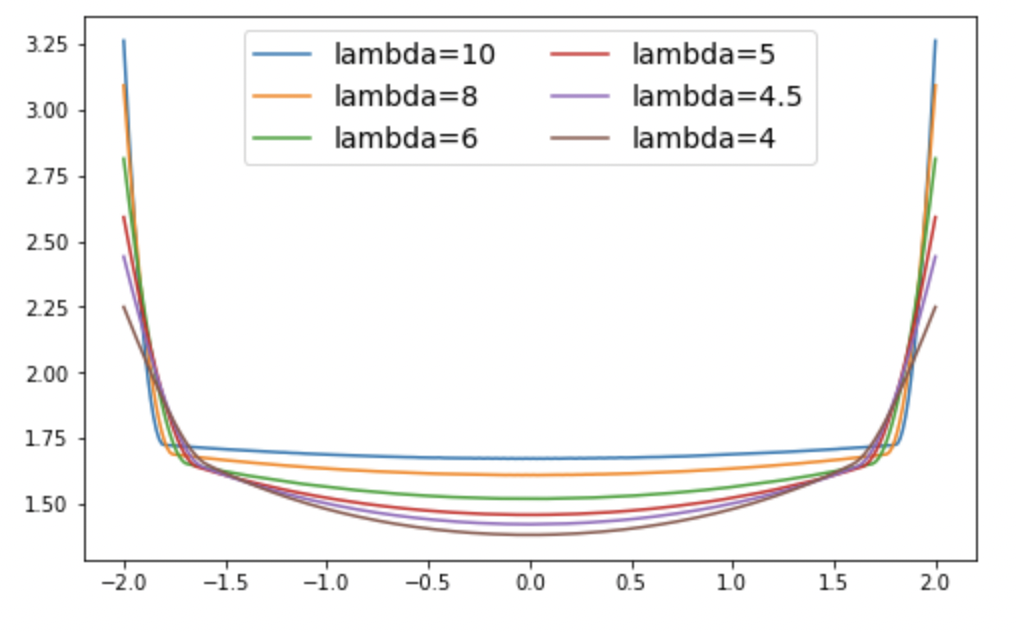} \\ 
    \includegraphics[width=0.75\linewidth]{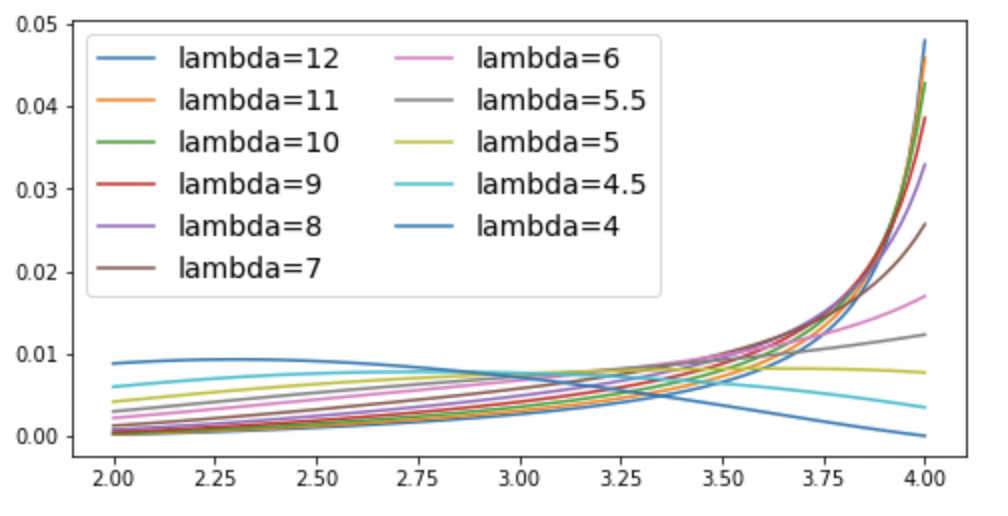}
    \caption{The graph of the minimum of the scalar product~\eqref{eqn:numerical-stable-cone-condition-Fx} over the set $\{(x,y) : |x|\leq 2,\,|y|\leq 2, \, x-y=d\}$ as a function of $d$ (horizontal axes), $|d|\leq\min(\lambda,4)$, for different values of~$\lambda$. The graphs are rescaled in $y$ axis by $\lambda^2$ on $[-2,2]$, and by $\lambda^6$ on $[2,4]$.
    }
    \label{fig:numerical-positivity-tail-directions-new}
\end{figure}

In the same way, we plot the minimum of the \eqref{eqn:numerical-stable-cone-condition-Fx}, but along the lines $x-y=d$ in ${\region{z}^+}$, where $d$ with $|d|\leq\min(\lambda,4)$ is the horizontal axis. Figure~\ref{fig:numerical-positivity-tail-directions-new} corresponds to the values of $\lambda>4$, where the expression is everywhere positive (we plot the results for $\lambda=6,10$ in two different vertical scales, because values taken around $\pm 4$ are too large compared to the values on the interval $[-2,2]$).

\begin{figure}[htbp]
    \centering
    \includegraphics[width=0.99\textwidth]{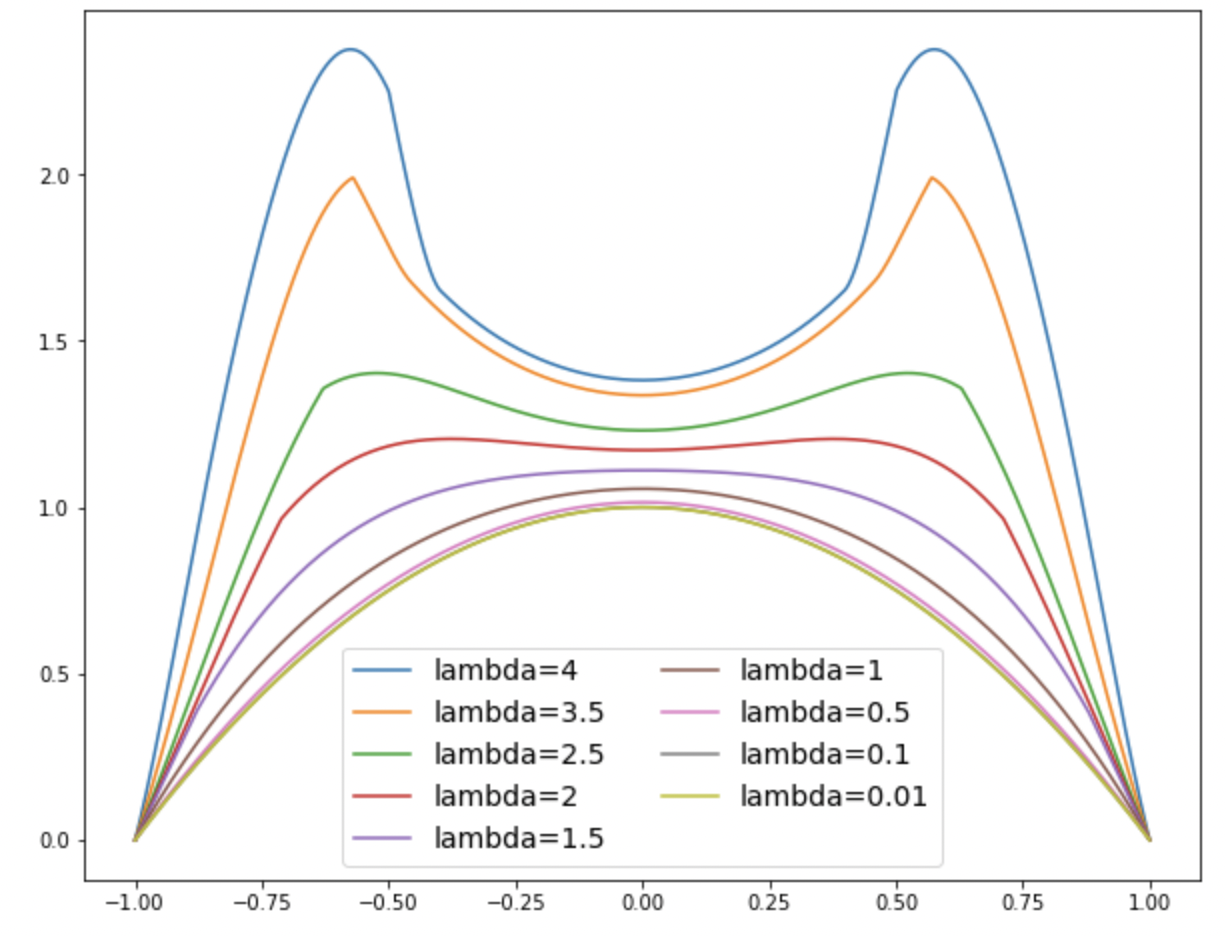} 
    \caption{The graph of the minimum of the scalar product~\eqref{eqn:numerical-stable-cone-condition-Fx} over the set $\{(x,y) : |x|\leq 2,\,|y|\leq 2, \, x-y=d\}$ as a function of $d$ (horizontal axis), $|d|\leq\min(\lambda,4)$, for different values of~$\lambda$ (see the legends).  The graphs are rescaled in $x$ axis by $\lambda$ and in $y$ axis by $\lambda^2$.
    }
    \label{fig:numerical-positivity-tail-directions-2}
\end{figure}

For $\lambda\le 4$, the interval of the argument changes (now it is $[-\lambda,\lambda]$), and the minimum vanishes exactly at its endpoints. This happens due to the points $(2,s,s\pm\lambda)$ %\todo{(SJ) Every point of this type causes the problem.} 
on the boundary of $\region{x}^+$ (which corresponds to $(s,s\pm\lambda,2)$ on $\region{z}^+$), where the inclusion is no longer strict in heads. We can observe this vanishing by the plots in Figure~\ref{fig:numerical-positivity-tail-directions-2}. However, we see that the minimum as a function of $d$ stays positive for $|d|<\lambda$. It is interesting to see that the plotted function seems to have a quadratic limit shape after rescaling as $\lambda\to 0$.

\section{Extension of the cone}
\label{ss:proof-of-extension}

In this section, we prove Theorem~\ref{t.extension}. Note that for the cone field, constructed in the proof of Theorem~\ref{t.main}, the head line field exactly coincides with its $F_x$-image on $\Rx$ (and thus on its boundary). Due to this equality, we cannot conclude immediately by an argument that a strict inequality for continuous functions extends to some neighborhood, and we are forced to construct the extension in a more elaborate way.

Namely, for $\varepsilon>0$ denote 
\[
\Rx_{\varepsilon}:=\{|x|<2+\varepsilon\}, \quad \Ry_{\varepsilon}:=\{|y|<2+\varepsilon\},
\]
and consider the union of these domains (see Figure~\ref{fig:P3>0-chart}) 
\[
\mR_{\varepsilon}:=\Rx_{\varepsilon}\cup \Ry_{\varepsilon}.
\]
For some sufficiently small $\varepsilon>0$, we will extend our initial cone field to $\mR_{\varepsilon}$
in a way that the conclusions of Theorem~\ref{t.extension} will be fulfilled;
this extension will be performed in several steps. 

Note first that to extend a cone field in $\mG=\langle \sigma_{xy},\scgroup\rangle$-invariant way, it suffices to extend the \emph{tail} line field in a way that is invariant under $\scgroup$ (its action preserves the orientation), and then to take its $\sigma_{xy}$-image as the \emph{head} line field.

Very roughly speaking, the arguments below go along the following plan: 
\begin{itemize}
    \item {First, we introduce a ``reference'' $\Fy$-invariant line field $\ell$, that can be used to formalize that an iteration of $\Fy$ tilts the candidate tail field in the desired direction.  With help of it, using the iterations of~$\Fy$, we extend the tail line field to} a connected component $\Pi_{y,\eps_0}^+$ of the domain $\Pi_{y,\eps_0}:=\{2\le |y|<2+\eps_0\}$. An action of $\scgroup$ then allows to extend the field to the full domain $\Ry_{\eps_0}=\{|y|< 2+\eps_0\}$. 
    \item Then, by an application of $\sigma_{xy}$, this allows us to define a head line field in $\Rx_{\eps_0}$. Reducing $\eps_0$ to a sufficiently small $\eps_1<\eps_0$ and restricting the head vector field on $\Ry_{\eps_1}\cap\Rx_{\eps_0}$ allows to ensure the transversality of this head line field with the chosen tail one. 
    \item Third, we extend further the head line field by iterations of $\Fy$ to a connected component of the domain $\Pi_{y,\eps_2}:=\{2\le y<2+\eps_2\}$ (with $\eps_2\le\eps_1$). Again, the action of $\scgroup$ allows to extend the field to $\Ry_{\eps_2}=\{|y|<2+\eps_2\}$ and thus to full $\mR_{\eps}$.
%    \item Third, we extend the head line field to full $\mR_{\eps_3}$ by $\scgroup$-invariance.
    \item Finally, we ``clip'' the domain by replacing $\eps_2$ by a smaller $\eps_3>0$, in order to ensure the inclusion property under the application of $\Fy$ on $\Rx_{\eps_3}\setminus \Ry_{\eps_2}$. As the desired inequality in this case is strict and is fulfilled on a compact set for the non-extended line field, it will also hold for a neighbourhood of it, thus ensuring the existence of $\eps_3>0$.
\end{itemize}

The end $\mR_{\eps_3}$ will be the $\mR_\eps$ of use for the proof of Theorem~\ref{t.extension}. 
To proceed with this plan, we will need additional preliminaries on the geometry of the Markov surface.

\subsection{Preliminaries}

\subsubsection{Vertical tangencies curve and the charts on $S_{\lambda}$}

Recall that 
\[
    P(x,y,z)=x^2+y^2+z^2-xyz-4,
\]
so that the Markov surface is defined by the equation $P(x,y,z)=\lambda^2$, and that we denote by $P_j$ the components of its gradient: $\grad P = (P_1,P_2,P_3)$. 

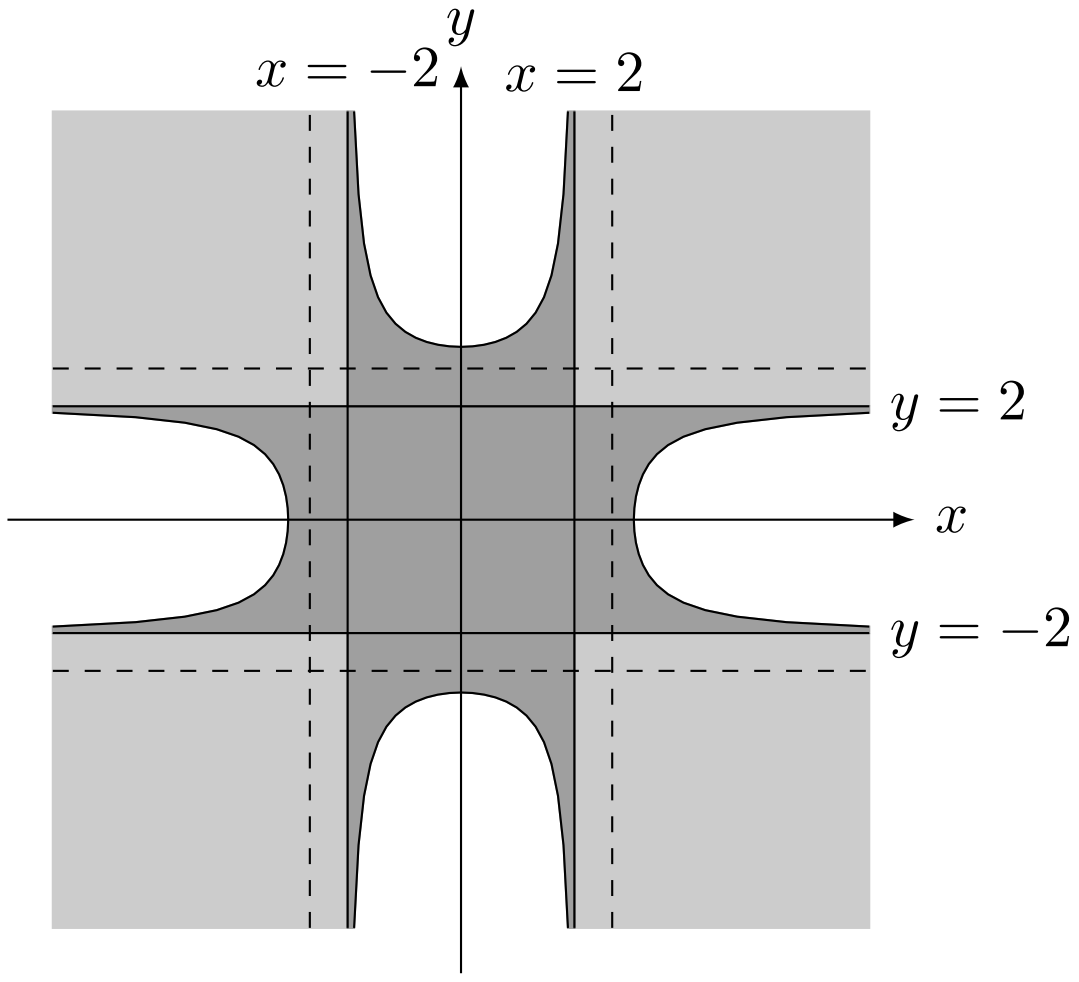
\begin{figure}[htbp]
    \centering
    \begin{tikzpicture}
        \draw[-latex] (-3,0) -- (3,0) node[right] {$x$};
        \draw[-latex] (0,-3) -- (0,3) node[above] {$y$};
        \foreach \i/\j/\jj/\k/\l/\z in {2.7/.75/1/2.3/.38/.2}{
        % \i = the limit of visual field
        % \j = the position of |x|=2 lines
        % \jj = the position of |x|=2+ep lines
        % \k = coupling constant
        % \l = opacity of the recc region
        % \z = opacity of the non-recc region

        %% The actual plane coord. (u,v)
        %% is u=(\j/2)*x, v=(\j/2)*y.
        %% e.g. To add z=2 lines, add
        %%      u-v=+-(\j/2)*\k instead
        
        %% z=2 lines
        % \draw (-\i+\j*\k/2,-\i)--(\i,\i-\j*\k/2);
        % \draw (\i-\j*\k/2,\i) -- (-\i,-\i+\j*\k/2);
        
            % non-recc region
            \foreach \x/\y in {1/1,-1/1,1/-1,-1/-1}{
            \draw[fill,xscale=\x,yscale=\y,opacity=\z]
                (\j,\j) -- (\j,\i) -- (\i,\i) -- (\i,\j)
            ;
            }
            % P3>0, y>2, |x|<2
            \draw[domain={
                    asin((\k/2)/sqrt((\i/\j)^2-1))
                }:{
                    180-asin((\k/2)/sqrt((\i/\j)^2-1))
                }] plot ({\j*cos(\x)},{
                    \j*sqrt(1+(\k/(2*sin(\x)))^2)
                });
            \draw[fill,opacity=\l,domain={
                    asin((\k/2)/sqrt((\i/\j)^2-1))
                }:{
                    180-asin((\k/2)/sqrt((\i/\j)^2-1))
                }] plot ({\j*cos(\x)},{
                    \j*sqrt(1+(\k/(2*sin(\x)))^2)
                }) -- (-\j,\i) -- (-\j,\j) -- (\j,\j) -- (\j,\i) -- cycle;
            % P3>0, y<-2, |x|<2
            \draw[domain={
                    asin((\k/2)/sqrt((\i/\j)^2-1))
                }:{
                    180-asin((\k/2)/sqrt((\i/\j)^2-1))
                }] plot ({\j*cos(\x)},{
                    -\j*sqrt(1+(\k/(2*sin(\x)))^2)
                });
            \draw[fill,opacity=\l,domain={
                    asin((\k/2)/sqrt((\i/\j)^2-1))
                }:{
                    180-asin((\k/2)/sqrt((\i/\j)^2-1))
                }] plot ({\j*cos(\x)},{
                    -\j*sqrt(1+(\k/(2*sin(\x)))^2)
                }) -- (-\j,-\i) -- (-\j,-\j) -- (\j,-\j) -- (\j,-\i) -- cycle;
            % P3 > 0, x < 0, |y|<2
            \draw[domain={
                    asin((\k/2)/sqrt((\i/\j)^2-1))
                }:{
                    180-asin((\k/2)/sqrt((\i/\j)^2-1))
                }] plot ({
                    -\j*sqrt(1+(\k/(2*sin(\x)))^2)
                },{\j*cos(\x)});
            \draw[fill,opacity=\l,domain={
                    asin((\k/2)/sqrt((\i/\j)^2-1))
                }:{
                    180-asin((\k/2)/sqrt((\i/\j)^2-1))
                }] plot ({
                    -\j*sqrt(1+(\k/(2*sin(\x)))^2)
                },{\j*cos(\x)})
                -- (-\i,-\j) -- (0,-\j)
                -- (0,\j) -- (-\i,\j) -- cycle;
            % P3 > 0, x > 0, |y| < 2
            \draw[domain={
                    asin((\k/2)/sqrt((\i/\j)^2-1))
                }:{
                    180-asin((\k/2)/sqrt((\i/\j)^2-1))
                }] plot ({
                    \j*sqrt(1+(\k/(2*sin(\x)))^2)
                },{\j*cos(\x)});
            \draw[fill,opacity=\l,domain={
                    asin((\k/2)/sqrt((\i/\j)^2-1))
                }:{
                    180-asin((\k/2)/sqrt((\i/\j)^2-1))
                }] plot ({
                    \j*sqrt(1+(\k/(2*sin(\x)))^2)
                },{\j*cos(\x)})
                -- (\i,-\j) -- (0,-\j)
                -- (0,\j) -- (\i,\j) -- cycle;
            % bdy of recc region 
            \draw (\j,-\i) -- ++(0,2*\i) node[above] {$x=2$};
            \draw (-\j,-\i) -- ++(0,2*\i) node[above] {$x=-2$};
            \draw (-\i,\j) -- ++(2*\i,0) node[right] {$y=2$};
            \draw (-\i,-\j) -- ++(2*\i,0) node[right] {$y=-2$};
            % ext boundaries
            \draw[dashed] (\jj,-\i) -- ++(0,2*\i);
            \draw[dashed] (-\jj,-\i) -- ++(0,2*\i);
            \draw[dashed] (-\i,\jj) -- ++(2*\i,0);
            \draw[dashed] (-\i,-\jj) -- ++(2*\i,0);
        }
    \end{tikzpicture}
    \caption{The chart $U_+$, after the projection $(x,y,z)\mapsto(x,y)$. Darker gray indicates the recurrence region $\mR_\lambda$. The dashed lines are $|x|=2+\varepsilon$ and $|y|=2+\varepsilon$.}
    \label{fig:P3>0-chart}
\end{figure}

Recall also that $P_3$ is the difference between $z$-coordinates of the initial point and of its image under Vieta involution~$I_z$. The curve 
\[
    \{(x,y,z)\in S_{\lambda} : P_3(x,y,z)=0\}
\]
separates $S_{\lambda}$ into two connected components, that are interchanged by $I_z$, and consists of the points where the tangent plane contains a line in the $Oz$ direction. The projection of this curve on the $(x,y)$-plane is the boundary of the projection of $S_{\lambda}$, and it separates the points $(x,y)$ for which the corresponding quadratic equation on $z$ has two real roots from those for which it has none. We define 
\[
U_+:=\{(x,y,z)\in S_{\lambda} : P_3(x,y,z)>0\}, \quad U_-:=I_z(U_+)
\]
to be the two charts on $S_{\lambda}$, associated with the projection map; see Figure~\ref{fig:P3>0-chart} for its range (that is also the view on $S_{\lambda}$ from the top).

\subsubsection{Bands $\Pi_{y,\varepsilon}$ and the angular coordinates}

For $\varepsilon>0$, sufficiently small so that $2+\varepsilon<\sqrt{4+\lambda^2}$, define 
\[
\Pi_{y,\varepsilon}:=\{(x,y,z)\in S_{\lambda} : 2\le|y|<2+\varepsilon\}.
\]
Note that (see Fig.~\ref{fig:M-sections-Rx}, with $x$ and $y$ interchanged) the section of $S_{\lambda}$ by the plane $y=2$ consists of two parallel lines, $z=x\pm \lambda$, and by the plane $y=y_0\in (2,\sqrt{4+\lambda^2})$ is a hyperbola, consisting of two disjoint branches (that degenerate to these lines as $y_0\to 2$). 

The set $\Pi_{y,\varepsilon}$ consists of four connected components, containing one of the lines in sections $\{y=2\}$ or $\{y=-2\}$ each. One of the ways to formalize it is to consider the function $P_3$; it does not vanish on $\Pi_{y,\varepsilon}$, and takes values of opposite signs on these two lines. We define 
\[
\Pi_{y,\varepsilon}^+ := \Pi_{y,\varepsilon} \cap \{y\ge 2,\ P_3(x,y,z)>0\}
\]
to be one of these connected components (the one we see ``from the top in $z$-direction'').

Now, the action of $\Fy$ on this component is conjugate to a shift of a band: there exists a change of coordinates 
\[
\Theta:\Pi_{y,\varepsilon}^+ \to \R\times[2,2+\varepsilon), \quad \Theta(x,y,z)=(\wtheta,y),
\]
preserving the $y$-coordinates, that conjugates $\Fy$ to the horizontal translation $(\wtheta,y)\mapsto (\wtheta+1,y)$. One can construct it either in an abstract way (by taking an $\Fy$-fundamental domain and then extending it by compositions), or by finding a change of coordinates explicitly. Namely, the action on each hyperbola $\{y=y_0\}$ is a hyperbolic rotation by a hyperbolic angle $\varphi=\arccosh \frac{y_0}{2}$, so it suffices to pass to the hyperbolic angle coordinates on this hyperbola and then divide the result by $\varphi$, leading to a (somewhat complicated, but explicit) formula of the inverse map
\begin{align}
    x &= \frac{\sqrt{\lambda^2-4\sinh^2\varphi}}{\sinh\varphi}\cdot\sinh(\wtheta\varphi), \label{eqn:hyp-ang-x}\\
    y &= 2\cosh\varphi, \label{eqn:hyp-ang-y}\\
    z &= \frac{\sqrt{\lambda^2-4\sinh^2\varphi}}{\sinh\varphi}\cdot\sinh((\wtheta+1)\varphi). \label{eqn:hyp-ang-z}
\end{align}

\begin{remark}[$\wtheta$ is analytic]
    The formula-driven way to define $\Theta=(\wtheta,y)$ yields an analytic coordinate in $y>2$. This analyticity extends to $y=2$, by the following. First, note that right hand sides of \eqref{eqn:hyp-ang-x} and \eqref{eqn:hyp-ang-y} are even analytic functions of $\varphi$, so $(x,y)$ are analytic in $(\wtheta,\varphi^2)$. Near $\varphi^2=0$ ($y=2$), they are expanded as:
    \begin{align*}
        x &= \lambda\cdot\wtheta\cdot\left(1+\left(\tfrac16(\wtheta^2-1)-2\lambda^{-2}\right)\varphi^2+O(\varphi^4)\right), \\
        y &= 2+\varphi^2+O(\varphi^4).
    \end{align*}
    This suffices to show that an analytic inverse $(x,y)\mapsto(\wtheta,\varphi^2)$ exists near any point $(x,y,z)\in S_\lambda$ with $y=2$ and $P_3>0$, hence $\wtheta$ is analytic.
\end{remark}

\subsubsection{The cotangent transformation}

In what follows, we will be extending (head or tail) line fields in a way that the corresponding cone fields satisfy the inclusion properties. A natural way to do so for a \emph{function} is Tietze extension theorem~\cite[Satz~2]{Tie}, \cite[Theorem~35.1]{M00}. Stating it for our purposes:
\begin{theorem}[Tietze]
    Let $K$ be a metric space and let $K_1,K_2\subset K$ be closed subsets. Let
    \[
        g\colon K_1\to\R,\quad h\colon K_2\to\R
    \]
    be continuous functions such that $g\le h$ on $K_1\cap K_2$. Then there exists a continuous function $G\colon K\to\R$ such that
    \[G\restr{K_1}=g,\quad G\restr{K_2}\le h.\]
    The same statement, but $\le$ replaced with $<$, holds verbatim.
\end{theorem}

In order to apply this statement for extending head and tail line fields, we will need to work with functions instead of line fields. This is done by fixing a reference line $\ell$ (at every point), to which our lines will be transversal, and putting in correspondence to every other line $a$ the cotangent of the (positive direction) angle between $a$ and~$\ell$. Formally speaking, we proceed as follows.

\begin{definition}
For any $p\in S_\lambda$, define $\ctg\colon\P(T_pS_\lambda)\times\P(T_pS_\lambda)\to\R\cup\{\infty\}$ by
\[\ctg([u],[v])=\mathfrak{ct}_{[u]}([v])=\frac{\langle u,v\rangle}{\Omega_{\mathrm{Eucl}}(u,v)},\]
where $\langle\cdot,\cdot\rangle$ is the Euclidean metric, $\Omega_{\mathrm{Eucl}}=\|\grad P\|\cdot\Omega$ is the Euclidean area form, both induced on $S_{\lambda}$ from~$\R^3$.
\end{definition}

The following properties are elementary (so we present them without proof):
\begin{proposition}
    Let $\ell,a,b\in\P(T_pS_\lambda)$.
    \begin{enumerate}[(a)]
        \item We have $\ctg(\ell,a)=\infty$ if and only if $\ell=a$.
        \item The map $a\mapsto\ctg_\ell(a)$ defines a homeomorphism $\P(T_pS_\lambda)\to\R\P^1$.
        \item Suppose $a,b\neq\ell$. Consider the cones $C_a=(\ell,a)$ and $C_b=(\ell,b)$ ($C_a=(a,\ell)$, $C_b=(b,\ell)$, resp.). Then $\ctg_\ell(a)\le\ctg_\ell(b)$ if and only if $C_a\subset C_b$ ($C_a\supset C_b$, resp.).
    \end{enumerate}
\end{proposition}

\subsection{Extension of the tail line field}

Recall, that the cone field $C$ is already defined by Theorem~\ref{t.main} on $\mR_\lambda$; we let 
\[
    C=(h,t),
\]
where line fields $h$ and $t$ are head and tail line fields, respectively. As we are going to extend the tail line field first, we will need to have a transverse reference line field $\ell$ in $\Pi_{y,\eps}^+$ in order to apply the above arguments. Moreover, it will be convenient for this field to be $F_y$-invariant. It turns out that the field 
\begin{equation}\label{eq:ell-def}
    \ell=(d\wtheta=0)
\end{equation} 
satisfies these properties.

\begin{figure}[htbp]
    \centering
    \begin{tikzpicture}
        \foreach \i/\j/\jj/\k/\l/\z in {3/1/1.5/2.3/.5/.2}{
        % \i = the limit of visual field
        % \j = the position of |x|=2 lines
        % \jj = the position of |x|=2+ep lines
        % \k = coupling constant
        % \l = opacity of the D0
        % \z = opacity of the Piece-{y,eps}

        %% The actual plane coord. (u,v)
        %% is u=(\j/2)*x, v=(\j/2)*y.
        %% e.g. To add z=2 lines, add
        %%      u-v=+-(\j/2)*\k instead

            % P3 > 0, x < 0, |y|<2
            \draw[domain={
                    asin((\k/2)/sqrt((\i/\j)^2-1))
                }:{
                    90
                }] plot ({
                    -\j*sqrt(1+(\k/(2*sin(\x)))^2)
                },{\j*cos(\x)});
            
            % P3 > 0, x > 0, |y| < 2
            \draw[domain={
                    asin((\k/2)/sqrt((\i/\j)^2-1))
                }:{
                    90
                }] plot ({
                    \j*sqrt(1+(\k/(2*sin(\x)))^2)
                },{\j*cos(\x)});
            
            % bdy of recc region 
            \draw[thick] (-\i,\j) -- ++(2*\i,0);

            % Piece-{y,ep}
            \draw[fill,opacity=\z] (-\i,\j) -- (-\i,\jj) -- (-\j,\jj) -- (-\j,\j);
            \draw[fill,opacity=\z] (\j,\j) -- (\j,\jj) -- (\i,\jj) -- (\i,\j);
            % D0
            \draw[fill,opacity=\l] (-\j,\j) -- (-\j,\jj) -- (\j,\jj) -- (\j,\j);
            % y=2+ep
            \draw[dashed] (-\i,\jj) -- ++(2*\i,0);

            \foreach \x in {1.8}{
            % region{0}
            \draw (-\j,0) -- ++(0,\x*\j) node[above] {\rotatebox{90}{$x=-2$}};
            \draw (\j,0) -- ++(0,\x*\j) node[above] {\rotatebox{90}{$x=2$}};

            % z-tilde = 2 line
            \draw ({\j*(\k+sqrt(16+\k*\k))/4},{\j*(-\k+sqrt(16+\k*\k))/4}) -- ({\x*\j+(\j/2)*\k},\x*\j) node[above right] {\rotatebox{45}{$\tilde{z}=2$}};
            \draw[dashed] ({\j*(\k+sqrt(16+\k*\k))/4},{\j*(-\k+sqrt(16+\k*\k))/4})--({\j*\k/2},0);
            
            % z = -2 line
            \draw[xscale=-1] ({\j*(\k+sqrt(16+\k*\k))/4},{\j*(-\k+sqrt(16+\k*\k))/4}) -- ({\x*\j+(\j/2)*\k},\x*\j) node[above left] {\rotatebox{-45}{$z=-2$}};
            \draw[xscale=-1,dashed] ({\j*(\k+sqrt(16+\k*\k))/4},{\j*(-\k+sqrt(16+\k*\k))/4})--({\j*\k/2},0);
            }

            % labels
            %% region{0}
            \node[above] at (0,0) {$\region{0}^+$};
            %% D+
            \node at ({\j*\k/4+(3*\j+\jj)/4},{(\j+\jj)/2}) {$\mathfrak{D}_+$};
            %% D-
            \node at ({-\j*\k/4-(3*\j+\jj)/4},{(\j+\jj)/2}) {$\mathfrak{D}_-$};
            %% D0
            \node at (0,{(\j+\jj)/2}) {$\mathfrak{D}_0$};
            %% y=2
            \draw (\i,{\j*1cm-.5em}) node[right] {$\begin{array}{l}y=2\\ \quad\subset\mathfrak{D}_0\end{array}$};
            % centralizer
            \node[left] at ({-\i*1cm},\j) {\phantom{To center}}; 
        }
    \end{tikzpicture}
    \caption{Sketch of $\mathfrak{D}_0$ (darker gray, with the thick base line $y=2$), with regions $\mathfrak{D}_\pm$ adjacent, all in $\Pi_{y,\eps_0}^+$ (lighter gray). The figure is drawn in coordinates $(x,y)$ (cf. Fig.~\ref{fig:P3>0-chart}). The slanted lines are bounding lines of $\mathfrak{D}_\pm$. The map $\Fy$ acts as shift to the right on $\Pi_{y,\eps_0}^+$, where forward (backward, resp.) iterates of $\mathfrak{D}_+$ ($\mathfrak{D}_-$, resp.) fill up the right (left, resp.) of~$\mathfrak{D}_0$.}
    \label{fig:box-and-band-2}
\end{figure}
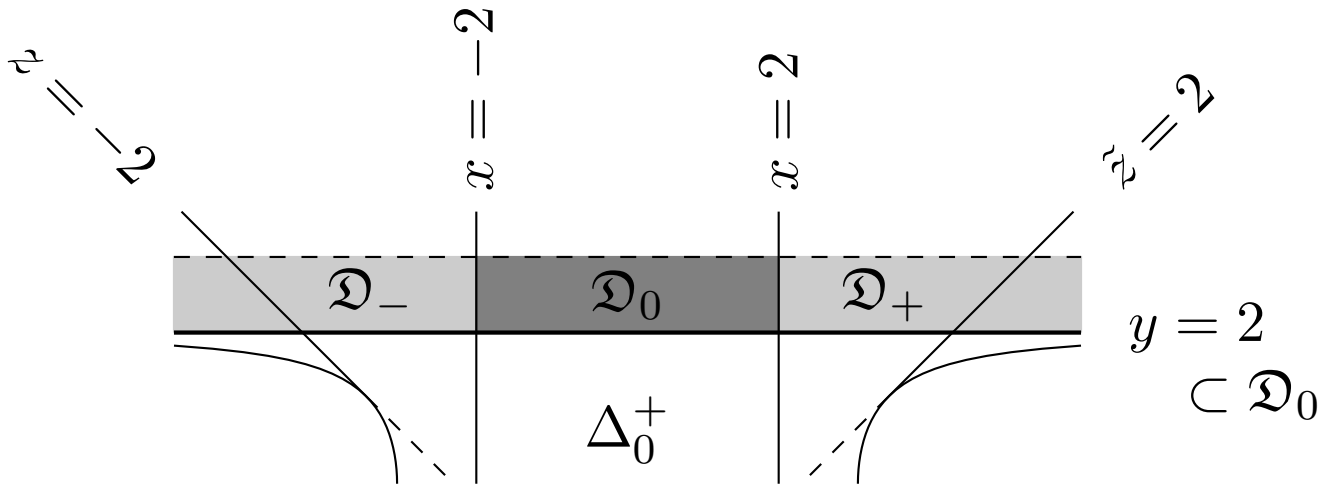

\begin{lemma}
    There exists $\eps_0>0$ such that the field $\ell$, defined on $\Pi_{y,\eps_0}^+$ by~\eqref{eq:ell-def}, and the line field $t$ are transverse on their common domain,
    \begin{align*}
        \mathfrak{D}_0 &= \Pi_{y,\eps_0}^+\cap\mR_\lambda\\
        &=\{|x|\le 2,\ 2<y<2+\eps_0,\ P_3>0\}\cup\{y=2,\ P_3>0\}.
    \end{align*}
    Also, the field $\ell$ is $\Fy$-invariant.
\end{lemma}
See Fig.~\ref{fig:box-and-band-2} for a sketch of $\mathfrak{D}_0$.
\begin{proof}
    Recall that in the coordinates $(\wtheta,y)$ on $\Pi_{y,\eps_0}^+$, the map $\Fy$ acts by $(\wtheta,y)\mapsto(\wtheta+1,y)$. Thus, the form $d\wtheta$ is $\Fy$-invariant, and hence so is its kernel field~$\ell$.

    Observe that $t=(dy=0)$ along the level set $\{y=2\}\subset\Ry$ (see Prop.~\ref{lem:special-boundary-requirement}). Since $dy$ and $d\wtheta$ are transverse, so are the line fields $\ell$ and~$t$. Next, as both $\ell$ and $t$ are continuous and are transverse on the compact subset $\{|x|\le 2,y=2,P_3>0\}$, they are also transversal in its sufficiently small neighborhood, 
    thus ensuring the transversality of $\ell$ and $t$ in the domain $\mathfrak{D}_0$ for a sufficiently small~$\eps_0>0$.
\end{proof}

With this $\ell$, we introduce an auxiliary cone field
\[
    C^\ell_0=(\ell,t)
\]
on $\mathfrak{D}_0$. Note that we have 
\begin{equation}\label{eq:cone-ell-t}
C^\ell_0\subseteq(\Fy)_\ast C^\ell_0  \quad \text{ on } \quad \mathfrak{D}_0\cap\Fy(\mathfrak{D}_0).    
\end{equation}
{Indeed, we already know that} $C_0\subset(\Fy)_\ast C_0$, strict in heads; hence:
\begin{enumerate}
    \item the head of $C_0$ is in the interior of $(\Fy)_\ast C_0$, {thus} $(h,t)\subset(h,(\Fy)_\ast t)$; and
    \item the closure of the projectivization of the cone $(t,(\Fy)_\ast t)$ can only degenerate to a point; this degeneration happens along the line~$y=2$.
\end{enumerate}
We know that $\ell$ is transverse to $t$; by its $\Fy$-invariance, $\ell$ is also transverse to the image $(\Fy)_\ast t$. Hence $\ell$ is not on the closure of the cone $(t,(\Fy)_\ast t)$: on $\{y=2\}$ the degenerated closure avoids $\ell$ and the transversality prevents $\ell$ from entering there. 
Together with $(h,t)\subset(h,(\Fy)_\ast t)$, taking a union or intersection with the (perhaps degenerate) cone $(\ell,h)$ on both sides {provides the desired~\eqref{eq:cone-ell-t}}.

{Next, we} introduce two more regions, $\mathfrak{D}_+$ and $\mathfrak{D}_-$, on $\Pi_{y,\eps_0}^+$ as follows:
\begin{itemize}
    \item Let $\mathfrak{D}_+$ be the region on $\Pi_{y,\eps_0}^+$ that lies between the line $x=2$ and its $\Fy$-image, $xy-z=2$.
    \item Let $\mathfrak{D}_-$ be the region on $\Pi_{y,\eps_0}^+$ that lies between the line $x=-2$ and its $\Fy$-\emph{pre}image, $z=-2$.
\end{itemize}
See Figure~\ref{fig:box-and-band-2} for their sketch. To access geometric features of these regions, we let $\gamma_\pm$ be the `vertical' parts of intersections $\mathfrak{D}_\pm\cap\mathfrak{D}_0$. Stated formally, we define
\begin{align*}
    \gamma_+ &= \{x=2\}\cap\Pi_{y,\eps_0}^+, &
    \gamma_- &= \{x=-2\}\cap\Pi_{y,\eps_0}^+.
\end{align*}
Then it is clear that $\Fy(\gamma_+)\subset\mathfrak{D}_+$ and $\Fy^{-1}(\gamma_-)\subset\mathfrak{D}_-$.

Our extension goes in three steps: First, we extend $C^\ell_0$ on $\mathfrak{D}_0$ to $C^\ell_{0+}$ on $\mathfrak{D}_0\cup\mathfrak{D}_+$. Next, we continue extending to $C^\ell_{0\pm}$ on $\mathfrak{D}_0\cup\mathfrak{D}_+\cup\mathfrak{D}_-$. Finally, we copy the cone field on the forward (backward, resp.) $\Fy$-iterations of $\mathfrak{D}_+$ ($\mathfrak{D}_-$, resp.) that fills up the region $\Pi_{y,\eps_0}^+$ completely.

\begin{lemma}
\label{lem:extend-tail-1}
    There exists a continuous cone field $C^\ell_{0+}$ on $\mathfrak{D}_{0+}:=\mathfrak{D}_0\cup\mathfrak{D}_+$ that extends $C^\ell_0$ on $\mathfrak{D}_0$, satisfying
    \begin{enumerate}[(i)]
        \item the $\Fy$-stability: $C^\ell_{0+}\subset(\Fy)_\ast C^\ell_{0+}$ on $\mathfrak{D}_{0+}\cap\Fy(\mathfrak{D}_{0+})$, and
        \item the boundary condition: $C^\ell_{0+}\restr{\Fy(\gamma_+)}=(\Fy)_\ast(C^\ell_{0+}\restr{\gamma_+})$.
    \end{enumerate}
\end{lemma}
\begin{proof}
    We fix the head line field of $C^\ell_{0+}$ by $\ell$. The tail line field $t_{0+}$ is already defined on $\mathfrak{D}_0$ and $\Fy(\gamma_+)$, so the function $g=\ctg_\ell(t_{0+})$ is too. The $\Fy$-stability yields an upper bound of $g$ by $h=\ctg_\ell((\Fy)_\ast t)$ on $\Fy(\mathfrak{D}_0)$. (The domain $\mathfrak{D}_{0+}\cap\Fy(\mathfrak{D}_{0+})$ in fact equals to $\Fy(\mathfrak{D}_0)$.)
    
    So by Tietze extension theorem we can extend $g$ to $G\colon\mathfrak{D}_{0+}\to\R$, construct $t_{0+}$ and $C^\ell_{0+}$ on $\mathfrak{D}_{0+}$, and fulfill the two required conditions.
\end{proof}

Next, we extend $C^\ell_{0+}$ to a larger union $\mathfrak{D}_0\cup\mathfrak{D}_+\cup\mathfrak{D}_-$.
\begin{lemma}
\label{lem:extend-tail-2}
    There exists a continuous cone field $C^\ell_{0\pm}$ on $\mathfrak{D}_{0\pm}:=\mathfrak{D}_0\cup\mathfrak{D}_+\cup\mathfrak{D}_-$ that extends $C^\ell_{0+}$ on $\mathfrak{D}_0\cup\mathfrak{D}_+$, satisfying
    \begin{enumerate}[(i)]
        \item the $\Fy$-stability: $C^\ell_{0\pm}\supset(\Fy^{-1})_\ast C^\ell_{0\pm}$ on $\mathfrak{D}_{0\pm}\cap\Fy^{-1}(\mathfrak{D}_{0\pm})$, and
        \item the boundary condition: $C^\ell_{0\pm}\restr{\Fy^{-1}(\gamma_-)}=(\Fy^{-1})_\ast(C^\ell_{0\pm}\restr{\gamma_-})$.
    \end{enumerate}
\end{lemma}
\begin{proof}
    We follow just as in Lemma~\ref{lem:extend-tail-1}. Fix the head line field of $C^\ell_{0\pm}$ by $\ell$, and we define the tail line field $t_{0\pm}$ via $g=\ctg_\ell(t_{0\pm})$. This $g$ is partially defined on $\mathfrak{D}_0\cup\mathfrak{D}_+$ and $\Fy^{-1}(\gamma_-)$, and the $\Fy$-stability yields a lower bound of $g$ by $h=\ctg_\ell((\Fy^{-1})_\ast t_{0+})$ on $\Fy^{-1}(\mathfrak{D}_0\cup\mathfrak{D}_+)$ (which equals to $\mathfrak{D}_{0\pm}\cap\Fy^{-1}(\mathfrak{D}_{0\pm})$). Extend $g$ to $G\colon\mathfrak{D}_{0\pm}\to\R$ to finish.
\end{proof}

The boundary conditions imposed to $C^\ell_{0\pm}$ show that the cone fields
\[C^\ell_{+n}=(\Fy^n)_\ast(C^\ell_{0\pm}\restr{\mathfrak{D}_+})\]
on $\Fy^n(\mathfrak{D}_+)$ and
\[C^\ell_{-n}=(\Fy^{-n})_\ast(C^\ell_{0\pm}\restr{\mathfrak{D}_-})\]
on $\Fy^{-n}(\mathfrak{D}_-)$ glue to yield a cone field $\tilde{C}^\ell$ on
\[\Pi_{y,\eps_0}^+=\mathfrak{D}_0\cup\bigcup_{n=0}^\infty\Fy^n(\mathfrak{D}_+)\cup\bigcup_{n=0}^\infty\Fy^{-n}(\mathfrak{D}_-),\]
therefore establishing the following
\begin{proposition}
    \label{lem:extend-tail}
    There exists a continuous cone field $\tilde{C}^\ell$ on $\Pi_{y,\eps_0}^+$, extending $C^\ell_0$ on $\mathfrak{D}_0$, such that 
    \begin{enumerate}[(i)]
        \item $\tilde{C}^\ell\subset(\Fy)_\ast\tilde{C}^\ell$ on $\Pi_{y,\eps_0}^+\cap\Fy(\Pi_{y,\eps_0}^+)=\Pi_{y,\eps_0}^+$,
        \item we have $\tilde{C}^\ell=(\Fy)_\ast\tilde{C}^\ell$ on $\Fy\left(\bigcup_{n=0}^\infty\Fy^n(\mathfrak{D}_+)\right)$, and
        \item we have $\tilde{C}^\ell=(\Fy^{-1})_\ast\tilde{C}^\ell$ on $\Fy^{-1}\left(\bigcup_{n=0}^\infty\Fy^{-n}(\mathfrak{D}_-)\right)$.
    \end{enumerate}    
\end{proposition}

Let $\tilde{t}$ be the tail line field of the cone $\tilde{C}^\ell$. We can extend this line field over the $\scgroup$-images of $\Pi_{y,\eps_0}^+$, therefore extending $\tilde{t}$, $\scgroup$-symmetrically, on $\Pi_{y,\eps_0}=\{2\le|y|<2+\eps_0\}$. Gluing it with the initial tail line field $t$ on $\mR_\lambda$, we thus obtain the extended tail line field that is defined on all of $\Ry_{\eps_0}\cup\mR_\lambda$, and (slightly abusing the notation) in the sequel it is this field that we will denote by~$\tilde{t}$.

\subsection{Extension of the head line field}

Given the extended tail line field $\tilde{t}$ on $\Ry_{\eps_0}\cup\mR_\lambda$, we now aim to find $\eps_2<\eps_0$ and to construct the head line field $\tilde{h}$ on $\Pi_{y,\eps_2}^+$ such that the cone field $\tilde{C}=(\tilde{h},\tilde{t})$ has
\begin{enumerate}[(i)]
    \item\label{enum:extend-head-i} the inclusion
    \[\tilde{C}\subset(\Fy)_\ast\tilde{C}\]
    on $\Pi_{y,\eps_2}^+\cap \Fy(\Pi_{y,\eps_2}^+)=\Pi_{y,\eps_2}^+$, strict in heads, and
    \item\label{enum:extend-head-ii} the symmetry
    \[\tilde{C}=(\sigma_{xy})_\ast\tilde{C}\]
    on $\Pi_{y,\eps_2}^+\cap\sigma_{xy}(\Ry_{\eps_2}\cup\mR_\lambda)$.
\end{enumerate}

For $\eps>0$, let $A_\eps:=\Pi_{y,\eps}^+\cap\sigma_{xy}(\overline{\Ry_\eps\cup\mR_\lambda})$ that has two pieces $A_\eps=A^1\cup A^2_\eps$,
\begin{align*}
    A^1 &= \{y=2,P_3>0\}, \\
    A^2_\eps &= \{|x|
    \le2+\eps,2\le y< 2+\eps,P_3>0\}.
\end{align*}
Due to the symmetry condition~(\ref{enum:extend-head-ii}), we have no freedom left for the choice of the head line field $\tilde{h}$ on~$A_\eps$, $\eps<\eps_0$: wherever defined, it should coincide there with~$(\sigma_{xy})_\ast\tilde{t}$. The following statement shows that the required conditions are satisfied for the restrictions with a sufficiently small~$\eps_1<\eps_0$:
\begin{lemma}\label{l:D-prime-0}
    For all $\eps_1\in (0,\eps_0)$ sufficiently small, for the extension of the head line field $h$ by
    \[
        \tilde{h}\restr{A_{\eps_1}}=(\sigma_{xy})_\ast\tilde{t},
    \]
    the fields $\tilde{t}$ and $\tilde{h}$ are transverse in $A_{\eps_1}$ and for the cone field $\tilde{C}=(\tilde{h},\tilde{t})$ one has $\tilde{C}\subset(\Fy)_\ast\tilde{C}$, strict in heads, on $A_{\eps_1}\cap\Fy(A_{\eps_1})$.
\end{lemma}
\begin{proof}
    The proof immediately follows by compactness: we already have transversality and the inclusion, strict in heads, on~$\Ry$ (as well as the conditions for the slope of the tail line field). As $\Ry\cup A_{\eps}$'s are neighborhoods of the compact interval $\{|x|\le 2,y=2,P_3>0\}\subset\Ry$, we can maintain these properties over sufficiently small such neighborhoods.
\end{proof}
Fix such $\eps_1>0$, rename $\tilde{t}$ to its restriction on $\overline{\Ry_{\eps_1}\cup\mR_\lambda}$, and define
\[
    \tilde{h}\restr{A_{\eps_1}}:=(\sigma_{xy})_\ast\tilde{t}.
\] 
The next step in extending the head vector field $\tilde{h}$, somewhat analogous to the first step in the construction of the extension of the tail field $\tilde{t}$, is to extend it to the union of the central set and two ``fundamental domains'' to the right/left. Namely, in the analogy to $\mathfrak{D}_0$, $\mathfrak{D}_{\pm}$, let us introduce the following.
\begin{itemize}
    \item We define the ``central region'' $\mathfrak{D}'_0$ by
    \[
        \mathfrak{D}'_0 = A_{
        \eps_1}.
    \]
    \item We let $\mathfrak{D}'_+$ be the region on $\Pi_{y,\eps_1}^+$ that lies between the curve $x=2+\eps_1$ and its $\Fy$-image, $xy-z=2+\eps_1$.
    \item We let $\mathfrak{D}'_-$ be the region on $\Pi_{y,\eps_1}^+$ that lies between the curve $x=-(2+\eps_1)$ and its $\Fy$-preimage, $z=-(2+\eps_1)$.
    \item We also define boundary line segments,
    \begin{align*}
        \gamma'_+ &= \{x=2+\eps_1\}\cap\Pi_{y,\eps_1}^+, &
        \gamma'_- &= \{x=-(2+\eps_1)\}\cap\Pi_{y,\eps_1}^+
    \end{align*}
    as `vertical' parts of intersections $\mathfrak{D}'_\pm\cap\mathfrak{D}'_0$, resp.
\end{itemize}
It turns out that the extension to these neighborhoods is actually easier for the head line field, because the cones inclusion in $\Ry$ is strict in heads. Namely, take an \emph{arbitrary} continuous extension $h^{c}$ of the line field $\tilde{h}$ on $B:=\mathfrak{D}'_-\cup\mathfrak{D}'_0\cup\mathfrak{D}'_+$. Let $B_{\eps}:=\Pi_{y,\eps}^+\cap B$, i.e., trimming $B$ below the line $y=2+\eps$. 

Take the cone field $\tilde{C}=(\tilde{h},\tilde{t})$ on $B$, shrinking to some $B_{\eps}$, $\eps\le\eps_1$, if necessary. In the same way as in Lemma~\ref{l:D-prime-0} before, the following statement holds.
\begin{lemma}
    For all $\eps_2\in (0,\eps_1]$ sufficiently small, for the extension of the head line field $\tilde{h}:=h^c\restr{B_{\eps_2}}$, the fields $\tilde{t}$ and $\tilde{h}$ are transverse in $B_{\eps_2}$ and for the cone field $\tilde{C}=(\tilde{h},\tilde{t})$ one has $\tilde{C}\subset(\Fy)_\ast\tilde{C}$, strict in heads, on $B_{\eps_2}\cap\Fy(B_{\eps_2})$.
\end{lemma}
\begin{proof}
    Immediately follows from compactness arguments. This time, $\Ry\cup B_{\eps_2}$ is a neighborhood of the interval $\{|x|\le 2+\lambda+\eps_1,y=2,P_3>0\}\subset\Ry$ where the inclusion, strict in heads, holds.
\end{proof}

Fix an $\eps_2>0$ from the above Lemma. Redefine $\mathfrak{D}'_0$ by its intersection with $\Pi_{y,\eps_2}^+$, and likewise for $\mathfrak{D}'_+$ and $\mathfrak{D}'_-$.

Now, again in the same way as for the tail line field, we are going to extend the head vector field $\tilde{h}$ to the forward iterations $F_y^n(\mathfrak{D}'_+)$ and to the backward iterations $F_y^{-n}(\mathfrak{D}'_-)$. Namely, we have the following statement.
\begin{lemma}\label{l:head-on-shifts}
    Assume that, for some $n\ge 1$, on 
    \[
    \Fy^{n-1}(\mathfrak{D}'_+) \cup \{y=2\}
    \]
    we defined a line field $h_{n-1}$, such that it is transverse to $\tilde{t}$ and the cone field $\tilde{C}_{n-1}=(h_{n-1},\tilde{t})$ satisfies the inclusion $(\Fy)_* \tilde{C}_{n-1} \supset \tilde{C}_{n-1}$, strict in heads, on the intersection of domains, that is, on $\Fy^{n}(\gamma'_+) \cup \{y=2\}$. Then there exists a line field $h_{n}$, defined on
    \[
    \Fy^{n}(\mathfrak{D}'_+) \cup \{y=2\},
    \]
    that is transverse to $\tilde{t}$, coincides with $h_{n-1}$ on the intersection of their domains (that is, on $\Fy^n(\gamma'_+)\cup \{y=2\}$) and such that for the cone $\tilde{C}_n:=(h_n,\tilde{t})$ one has the inclusion $(\Fy)_* \tilde{C}_{n-1} \supset \tilde{C}_{n}$, strict in heads.
\end{lemma}
Postponing its proof for a moment, note that this lemma allows to extend the field $\tilde{h}$ to $\mathfrak{D}'_0 \cup \bigcup_{n=0}^\infty \Fy^n (\mathfrak{D}'_+)$. Indeed, note that the field $h_n$, constructed in the lemma, satisfies its assumptions on the next domain $\Fy^n(\mathfrak{D}'_+)$. Hence, starting with $h_0:=\tilde{h}\restr{\mathfrak{D}'_+\cup\{y=2\}}$, one gets a sequence of the fields $h_n$ on $\Fy^n(\mathfrak{D}'_+)$ that agree with each other (and with the initial $\tilde{h}$) on the intersections of their domains of definition. Hence, they can be unified into one continuous line field with the union of domains of definition. Slightly abusing the notation, denote this extended line field also by $\tilde{h}$, and the extended cone field $\tilde{C}=(\tilde{h},\tilde{t})$. Then,  the inclusion 
\[
(\Fy)_* \tilde{C} \supset \tilde{C},
\]
strict in heads, now holds in the intersection of domains of definition. 

Applying the same arguments for the backwards iterations $\Fy^{-n}(\mathfrak{D}'_-)$, one finally obtains an extension of the head line field and thus the cone field $\tilde{C}$ to the full stripe $\Pi_{y,\eps_2}^+$. We have proven the following
\begin{proposition}
    \label{lem:extend-head}
    There exists a continuous cone field $\tilde{C}$ on $\Pi_{y,\eps_2}^+$, extending $\tilde{C}_0=((\sigma_{xy})_\ast\tilde{t},\tilde{t})$ on $\mathfrak{D}'_0$, such that $\tilde{C}\subset(\Fy)_\ast\tilde{C}$, strict in heads, on $\Pi_{y,\eps_2}^+\cap\Fy(\Pi_{y,\eps_2}^+)=\Pi_{y,\eps_2}^+$.
\end{proposition}

Let $\tilde{h}$ be the head line field of the cone $\tilde{C}$. We can extend this line field $\scgroup$-symmetrically over the $\scgroup$-images of $\Pi_{y,\eps_2}^+$; the resulting field $\tilde{h}$ is defined on $\Pi_{y,\eps_2}=\{2\le y<2+\eps_2\}$. Gluing it with the initial head line field $h=(\sigma_{xy})_\ast\tilde{t}$ on $\sigma_{xy}(\Ry_{\eps_2}\cup\mR_\lambda)=\Rx_{\eps_2}\cup\mR_\lambda$, we thus obtain the extended head line field that is defined on all of $\mR_{\eps_2}$, and (again abusing the notation) it is this field that we will denote by~$\tilde{h}$ in Section~\ref{s:final}.

\begin{proof}[Proof of Lemma~\ref{l:head-on-shifts}]
Note that the tail line field $\tilde{t}$ is \emph{exactly} $\Fy$-invariant in these domains, $\Fy^n(\mathfrak{D}'_+)$, etc. This allows us to use it as a reference line field, thus transforming the required inclusions into the function inequalities. Namely, for a point $p\in \Fy^{n-1}(\mathfrak{D}'_+)$, one has
\begin{align*}
(\Fy)_*(h_{n-1}\restr{p},\tilde{t}\restr{p}) &= ((\Fy)_* (h_{n-1}\restr{p}), (\Fy)_*(\tilde{t}\restr{p})) \\
&= ((F_y)_*(h_{n-1}\restr{p}), \tilde{t}\restr{\Fy(p)}), 
\end{align*}
and thus the inclusion property (strict in heads) for the cones 
\[
(\Fy)_*(h_{n-1}\restr{p},\tilde{t}\restr{p}) \supset (h_{n}\restr{\Fy(p)}, \tilde{t}\restr{\Fy(p)})
\]
is equivalent to the inequality between functions 
    \begin{equation}
    \label{eqn:extend-head-crit-2}
        \ctg_{\tilde{t}\restr{p'}}(h_{n}\restr{p'})>\ctg_{\tilde{t}\restr{p'}}((\Fy)_\ast(h_{n-1}\restr{p})), \qquad \text{where } \,  p'= \Fy(p).
    \end{equation}
The right hand side is defined by $h_{n-1}$, and for the function 
\begin{equation}\label{eq:Phi-h-n}
\Phi(p'):=\ctg_{\tilde{t}\restr{p'}}(h_{n}\restr{p'}), \quad p'\in \Fy^n(\mathfrak{D}'_+)    
\end{equation}
the conclusions of the lemma are equivalent to inequality and equality conditions (the latter being due to $h_{n}$ that should coincide with $h_{n-1}$ on the intersection of their domains). These conditions are compatible due to the assumption for $h_{n-1}$; thus again an application of Tietze extension theorem allows us to state that such a continuous function $\Phi$ exists. We then define $h_n$ as the field satisfying~\eqref{eq:Phi-h-n}.
\end{proof}

\subsection{Final touch}\label{s:final} 
For the moment, the inclusion $\tilde{C}\subset(\Fy)_\ast\tilde{C}$, strict in heads, is only verified on $\Ry_{\eps_2}\cap\Fy(\Ry_{\eps_2})=\Ry_{\eps_2}$. To verify it on $\mR_{\eps }\cap\Fy(\mR_{\eps})$ for some $\eps\le\eps_2$, we first split $\mR_{\eps}$ into two pieces,
\[\mR_{\eps}=(\mR_{\eps}\cap\Ry_{\eps_2})\sqcup V_{\eps},\quad V_\eps:=\Rx_\eps\setminus\Ry_{\eps_2}.\]
Since $\Ry_{\eps_2}$ is $\Fy$-invariant, we can decompose the above intersection into a part contained in $\Ry_{\eps_2}$ and the one disjoint from it:
\[\mR_{\eps}\cap\Fy(\mR_{\eps})\subset\Ry_{\eps_2}\sqcup (V_{\eps}\cap\Fy(V_{\eps})).\]
So it remains to show the inclusion, strict in heads, on $V_{\eps}\cap\Fy(V_{\eps})$. In fact, our claim will be a bit stronger: we have a strict inclusion $\tilde{C}\Subset(\Fy)_\ast\tilde{C}$ on $V_{\eps}\cap\Fy(V_{\eps})$.

The rest is a usual compactness argument. Namely, we observe that
\begin{enumerate}
    \item $V_{\eps}\cap\Fy(V_{\eps})$, with $\eps\to 0+$, form a family of open sets (in $S_\lambda\setminus\Ry_{\eps_2}$) shrinking to $V_0\cap\Fy(V_0)$, where $V_0:=\Rx\setminus\Ry_{\eps_2}$;
    \item $\Rx\cap\Fy(\Rx)=\{|x|\le 2,|xy-z|\le 2\}$ is compact, $V_0\cap\Fy(V_0)$ is closed in there; and
    \item we have $\tilde{C}\Subset(\Fy)_\ast\tilde{C}$ on $V_0\cap\Fy(V_0)$.
\end{enumerate}
Hence, there exists $\eps_3\le\eps_2$, such that on $V_{\eps_3}\cap\Fy(V_{\eps_3})$ we have $\tilde{C}\Subset(\Fy)_\ast\tilde{C}$. With this $\eps_3$, the cone field $\tilde{C}$ restricted to $\mR_{\eps_3}$ finally verifies the desired inclusion on $\mR_{\eps_3}\cap\Fy(\mR_{\eps_3})$.%, completing the proof of Theorem~\ref{t.extension}.

\subsection{Completing the proof}

So far we have defined a cone field $\tilde{C}$ on $\mR_{\eps_3}$ which is $\sigma_{xy}$-symmetric, and such that $\tilde{C}\subset(\Fy)_\ast\tilde{C}$, strict in heads, on $\mR_{\eps_3}\cap\Fy(\mR_{\eps_3})$.

Let $a\in\N$. To show the inclusions like
\[\tilde{C}\subset(\Fy^a)_\ast\tilde{C}\]
strict in heads, we need to see, when $p\in\mR_{\eps_3}$ has step $a$ image $\Fy^a(p)\in\mR_{\eps_3}$, whether all intermediate images $\Fy^i(p)$, $1\le i<a$, are in $\mR_{\eps_3}$. This will follow if we have \emph{no-excursion} property: that is, once an $\Fy$-orbit of a point in $\mR_{\eps_3}$ exits the region, it never comes back there.

To show this, we introduce the \emph{shrunk outer space}
\[\mO_{\lambda}^{\eps}=\left\{(x,y,z)\in S_\lambda : |z|>\max(|x|,|y|),\ \min(|x|,|y|)\ge 2+\eps\right\}.\]
With this, one can show the following. The proofs repeat that of Proposition~\ref{lem:recurrence-region-outer-space}(a)(b), so we omit them.
\begin{lemma}
    \begin{enumerate}[(a)]
        \item If $p\in\mO_{\lambda}^{\eps}$, then $\Fy(p)\in\mO_{\lambda}^{\eps}$.
        \item If $p\in\mR_{\eps}$, then $\Fy(p)\in\mR_{\eps}\cup\mO_{\lambda}^{\eps}$.
    \end{enumerate}
\end{lemma}
% \begin{proof}
%     (a) If $p=(x,y,z)\in\mR_{\eps}$ yet $\Fy(p)\notin\mR_{\eps}$, we have $|x|<2+\eps$, $|y|\ge 2+\eps$, and $|z|\ge 2+\eps$. Then for $\Fy(p)=(z,y,yz-x)$, we estimate
%     \[|yz-x|\ge |yz|-|x|\ge (2+\eps)|z|-|x| > (1+\eps)|z|>|z|.\]
%     Likewise, we estimate $|yz-x|>|y|$, showing that $\Fy(p)\in\mO_{\lambda}^\eps$.

%     (b) If $p\in\mO_{\lambda}^\eps$, we know that the function $\mathfrak{M}(p)=\min(|x|,|y|)$ is increasing: $\mathfrak{M}(p)\le\mathfrak{M}(\Fy(p))$. So it remains to show $|yz-x|>|z|(>|y|)$, which follows from $|z|>|x|$ and $|y|\ge 2+\eps$, as above.
% \end{proof}

The shrunk outer space $\mO_{\lambda}^{\eps_3}$ is disjoint from $\mR_{\eps_3}$, hence we have no-excursion: once an $\Fy$-orbit exits $\mR_{\eps_3}$, the orbit gets trapped into $\mO_{\lambda}^{\eps_3}$ and never enters $\mR_{\eps_3}$ back. This finishes the proof of Theorem~\ref{t.extension}.

\appendix

\section{Renormalization perspective}
\label{sec:appendix:renormalization}

This section is devoted to the (informal) discussion of the Sturmian Hamiltonian from the renormalization perspective. Namely, consider the Sturmian Hamiltonian, that is, a Schr\"odinger operator $H=H_{\alpha,\lambda,x_0}$, defined by~\eqref{eq.discreteSchrodinger} with the potential~\eqref{eq.DynDef}, 
\[
    V(n)=\lambda\cdot\ind_{[1-\alpha,1)}(x_0+n\alpha\ (\text{\rm mod}\, 1)).
\]
The study of the spectrum $\sigma(H)$ is naturally related to the study of (formal) eigenvalue equation 
\begin{equation}\label{eq:H-E-psi}
    H\psi=E\psi.
\end{equation}
For instance, the Shnol Theorem~\cite{Shn} states that with respect to the spectral measure, for almost every energy $E\in \sigma(H)$ there is a \emph{generalized} eigenfunction, that is, the solution $\psi$ to~\eqref{eq:H-E-psi} that grows at most polynomially. 

This naturally leads to the study of the corresponding matrix products. 
Namely,~\eqref{eq:H-E-psi} can be transformed into a recurrence relation 
\[
    \begin{pmatrix} \psi_{n+1} \\ \psi_n \end{pmatrix}=M(n)\begin{pmatrix} \psi_n \\ \psi_{n-1} \end{pmatrix},
\quad \text{where} \quad 
    M(n)=\begin{pmatrix} E-V(n) & -1 \\ 1 & 0 \end{pmatrix}.
\]
Then, one has 
\[
\begin{pmatrix} \psi_{n} \\ \psi_{n-1} \end{pmatrix} = M(n-1)\cdots M(0)\begin{pmatrix} \psi_0 \\ \psi_{-1} \end{pmatrix};
\]
the properties of the solution $\psi$ are thus described via the properties of \emph{transfer matrices} $M(n-1)\cdots M(0)$. In particular (see, e.g., \cite[Proposition~4.4.5]{DF22} or \cite[Proposition~A.2]{GK25}), if the Lyapunov exponent of this matrix product vanishes, then the corresponding energy belongs to the spectrum. 

Now, for the Sturmian potential, the matrices $M(n)$ take only two values, 
\[
    A = \begin{pmatrix} E-\lambda & -1 \\ 1 & 0 \end{pmatrix}, \qquad
    B = \begin{pmatrix} E & -1 \\ 1 & 0 \end{pmatrix}.
\]
So one can consider the problem of study of products of matrices, where each factor is either $A$ or $B$, and the choice is made by the Sturmian sequence: one has $M(n)=A$ or $M(n)=B$, depending whether the point $x_0+n\alpha \pmod{1}$ of the circle $\R/\Z$ belongs or not to the arc $[1-\alpha,1)$.

Now, for $\alpha\in (0,\frac{1}{2})$, every $A$ is followed by $B$ right after that; grouping these pairs together, one gets again a Sturmian-type product of matrices $A'=BA$ and $B'=B$, corresponding to the frequency $\alpha'=\frac{\alpha}{1-\alpha}$. This can be seen as the first return map on the $B$-arc $[0,1-\alpha)$ on the phase space; this arc, with endpoints identified, becomes again a circle with the first return map being a rotation. Also, note that instead of a frequency $\alpha$ one can consider the limit proportion of the $B$ and $A$ matrices (as the length of the product tends to infinity), $t=\frac{1-\alpha}{\alpha}$, and then it is easy to see that $t'=t-1$ (as there is now exactly one ``$B$'' matrix less per each ``$A$'' matrix).

In the same way, for $\alpha\in (\frac{1}{2},1)$, one can group each $B$ matrix with the $A$ matrix after it, and the product becomes a Sturmian-type product of matrices $A'=A$ and $B'=AB$, with the angle $\alpha'=\frac{2\alpha-1}{\alpha}$, corresponding to the proportion $t'$, given by $\frac{1}{t'}=\frac{1}{t}-1$.

Summarizing, the above arguments define the \emph{renormalization skew product map}
\begin{align}
    \label{eqn:renormalization-haut}
    \tilde{\mathbf{T}}\colon((0,\infty)\setminus\Q)\times\SL(2,\R)^2 &\to ((0,\infty)\setminus\Q)\times\SL(2,\R)^2, \\
    \nonumber (t;A,B) &\mapsto \begin{cases} (\frac{t}{1-t};A,AB) & (t<1), \\ (t-1;BA,B) & (t>1). \end{cases}
\end{align}
The longer and longer parts of the initial product correspond to the iterations of this map. Finally, for properties of the product that are invariant under simultaneous conjugacy of $A$ and $B$, one can pass to the traces $(\tr A,\tr B,\tr AB)$, and the skew product~\eqref{eqn:renormalization-haut} becomes
\begin{align}
    \label{eqn:renormalization-bas}
    \mathbf{T}\colon((0,\infty)\setminus\Q)\times\R^3 &\to ((0,\infty)\setminus\Q)\times\R^3, \\
    \nonumber (t;x,y,z) &\mapsto \begin{cases} (\frac{t}{1-t};\Fx(x,y,z)) & (t<1), \\ (t-1;\Fy(x,y,z)) & (t>1). \end{cases}
\end{align}

One sees from~\eqref{eqn:renormalization-bas} that the application of $\Fx$ and $\Fy$ correspond to reducing by $1$ the integer part of $t$ (for $t>1$) and of the integer part of $\frac{1}{t}$ (for $t<1$, respectively). 

Observe that the two cases ($t<1$ and $t>1$) are symmetric, by exchanging $A\leftrightarrow B$, $t\leftrightarrow 1/t$, $\alpha\leftrightarrow 1-\alpha$, and hence on the trace level, $\sigma_{xy}\colon(x,y,z)\leftrightarrow(y,x,z)$. In other words, the involution
\[
    \boldsymbol{\Sigma}(t;p)=(t^{-1};\sigma_{xy}(p))
\]
commutes with $\mathbf{T}$: one has 
$\boldsymbol{\Sigma}\circ\mathbf{T}\circ\boldsymbol{\Sigma}=\mathbf{T}$.
%\todo{I don't think this is what we expected to have, but I like the role of this simplifying the introduction of $\Ts_a$---SJ}

Now, instead of changing the elements of the continued fraction of~$t$ by~$1$, one can accelerate the procedure by iterating the map until $\alpha$ gets transformed by the Gauss map acting on the angles,
\[
    \Gauss(\alpha) := \frac1\alpha-\left\lfloor\frac1\alpha\right\rfloor . 
\]
As $t=\frac{1-\alpha}{\alpha}=\frac1\alpha-1$, letting $\alpha=[a_1,a_2,a_3,\dots]$ so that $t=(a_1-1)+[a_2,a_3,\dots]$, applying $\mathbf{T}$ $(a_1-1)$ times turns $t$ to $\Gauss(\alpha)$. Applying further, we have
\begin{align*}
    \left(\frac1\alpha-1;p\right) &\overset{\mathbf{T}^{a_1-1}}{\mapsto} \left(\Gauss(\alpha);\Fy^{a_1-1}(p)\right) \\
    &\overset{\mathbf{T}}{\mapsto}\left(\frac{\Gauss(\alpha)}{1-\Gauss(\alpha)};\Fx\Fy^{a_1-1}(p)\right) \\
    &\overset{\boldsymbol{\Sigma}}{\mapsto}\left(\frac1{\Gauss(\alpha)}-1;\sigma_{xy}\Fx\Fy^{a_1-1}(p)\right).
\end{align*}
That is, $\boldsymbol{\Sigma}\circ\mathbf{T}^{a_1}$ can be seen as the application of $\sigma_{xy}\Fx\Fy^{a_1-1}=\Fy\Ts_{a_1}\Fy^{-1}$, thus explaining the occurrence of $\Ts_{a}$ in \eqref{e.tracemap}.

\begin{remark}
    One can restrict the skew product~\eqref{eqn:renormalization-bas} on $((0,\infty)\setminus\Q)\times S_\lambda$, which is fibered over $(0,\infty)\setminus\Q$. There, we obtain a fiberwise area-preserving skew product. Our main result, Theorem~\ref{t.main}, could be seen as the main part of the fiberwise hyperbolicity of the dynamics of this skew product. For instance, this becomes the case when restricted on frequencies $\alpha$ of a given bounded type (those $\alpha=[a_1,a_2,\dots]$ with a sequence $(a_i)_{i\ge 1}$ bounded by given $M>0$), which will appear in \cite{JL}.
\end{remark}

\section{The recipe}
\label{sec:recipe}

For the sake of quick access to the details of our cone field, we list our formal definition of it on individual domains.

We keep our notations $P_1=2x-yz$, $P_2=2y-xz$ and $P_3=2z-xy$. We view that the sign map $x\mapsto\sign(x)$ is defined only on $\R\setminus\{0\}$. We represent all the cone fields in terms of product of 1-forms, i.e., in the form $C=(\alpha\cdot\beta>0)$. 
For each label $X\in\{0,x,xz,y,yz\}$, we denote the cone field on $\region{X}$ by $C_X$.
\begin{itemize}
    \item $X=0$.
    \[C_0=\left(\dfrac{dx\cdot dy}{P_3}>0\right).\]
    \item $X=x$.
    \[C_x=\left((dy-\sign(x)\,dz)\cdot dy>0\right).\]
    \item $X=xz$.
    \[C_{xz}=\left(\left(-\sign(x) P_2\,dx+\sign(z)(P_2+\sign(x)P_3)\, dz\right)\cdot dy>0\right).\]
    \item $X=y$.
    \[C_y=\left(dx\cdot(dx-\sign(y)\,dz)>0\right).\]
    \item $X=yz$.
    \[C_{yz}=\left(dx\cdot\left(-\sign(y) P_1\,dy+\sign(z)(P_1+\sign(y)P_3)\,dz\right)>0\right).\]
\end{itemize}
\begin{remark}
\label{rem:remarks-recipe}
    \begin{enumerate}
    \item The cone field is entirely given by algebraic expressions that vary piecewise. Because of that, the entire cone field on $\mR_\lambda$ is locally Lipschitz, yet analytic on the interior of each piece.
    \item As the Extension Theorem~\ref{t.extension} is proven by a non-con\-struc\-tive argument, the extended cone field is not given by an explicit formula, and we do not have a simple explicit recipe for it.
    \end{enumerate}
\end{remark}

\ifPieceDiagram
\begin{figure}
    \centering
    \caption{A schematic diagram of the Markov surface, $\lambda>4$. Shadowed regions: the recurrence domain $\Rx\cup\Ry$; regions labeled $\region{z}^+$ and $\region{z}^-$ are parts of $\region{z}$ where $z>2$ and $z<-2$ respectively.}
    \label{fig:M-scheme-large}
\end{figure}

\begin{figure}
    \centering
    \caption{A schematic diagram of the Markov surface, $\lambda<4$. Shadowed regions: the recurrence domain $\Rx\cup\Ry$.}
    \label{fig:M-scheme-small}
\end{figure}
\fi

%%%%%%%%%%%%%%%%%

\section{Proof of algebraic inequalities} \label{sec:appendix:algebra}

This appendix is devoted to the proofs of  Lemmas~\ref{lem:base-nondegeneracy},~\ref{lem:stable-cone-crit-Fy} and~\ref{lem:stable-cone-crit-Fx}.

We outline this part as follows. 
In Section~\ref{sec:appendix:algebra:notations}, we recall and introduce notations to be used in this appendix. 
In Section~\ref{sec:appendix:algebra:nondegeneracy}, we finish the proof of nondegeneracy of the cone field~$C^y$, concluding the proof of Lemma~\ref{lem:base-nondegeneracy}. 
In Section~\ref{sec:appendix:algebra:head-vector-field}, we provide explicit formulas of head vector fields for~$C^y$. 
Next, as these vector fields are given by piecewise formulas, the verification of the inequalities in Lemmas~\ref{lem:stable-cone-crit-Fy} and~\ref{lem:stable-cone-crit-Fx} is split into cases depending on which piece contains the initial point and its image; we list the possibilities and the corresponding inequalities to check in 
Section~\ref{sec:appendix:algebra:stability-criteria}, see
Proposition~\ref{lem:appendix:wrapper-for-stable-cone-crit}. The checklist turns to algebraic inequalities in Lemma~\ref{lem:algebraic-reformulations}. 
Sections~\ref{sec:appendix:algebra:proof-1}--\ref{sec:appendix:algebra:proof-3} are devoted to proving these goal inequalities.

These inequalities are proven by providing expansions for the polynomials whose positivity is required for the inequalities. The coefficients are explicit rational numbers, most of them integers. A \texttt{SageMath} file \texttt{appendixC-sagemath-checker.sage}, allowing the reader to re-calculate these coefficients, is provided as supplementary material.

\subsection{Notations}
\label{sec:appendix:algebra:notations}

Throughout this section, we let $P=x^2+y^2+z^2-xyz-4$. Let $\tilde{x}$, $\tilde{y}$, $\tilde{z}$ be the ``Vieta conjugates'' of the corresponding variables, that is,
\begin{align*}
    \tilde{x} &= yz-x, &
    \tilde{y} &= xz-y, &
    \tilde{z} &= xy-z.
\end{align*}
Let $P_1$, $P_2$, $P_3$ be partial derivatives of $P$ by $x$, $y$, $z$ respectively:
\begin{align*}
    P_1 &= 2x-yz & P_2 &= 2y-xz & P_3 &= 2z-xy \\
    &= x-\tilde{x}, && = y-\tilde{y}, && = z-\tilde{z}.
\end{align*}
We note that
\begin{align*}
    \Fx^{-1}(x,y,z) &= (x,\tilde{z},y), &
    \Fy^{-1}(x,y,z) &= (\tilde{z},y,x), \\
    \Fy(x,y,z) &= (z,y,\tilde{x}), &
    \VIz(x,y,z) &= (x,y,\tilde{z}).
\end{align*}
Recall the group $\scgroup=\{1,\tau_{xy},\tau_{yz},\tau_{xz}\}$ of sign change maps.

For any symmetry $\varphi$ of the Markov surface $S_\lambda$ and a function $f$ on $S_\lambda$, define $\varphi^\ast f=f\circ\varphi$ and $\varphi_\ast f=f\circ\varphi^{-1}$. This allows us to let, say, $\VIz^\ast P_1$ denote $2x-y\tilde{z}=2x-y(xy-z)$. We point out that
\begin{align}
    % (\Fx)_\ast P_1 &= \VIz^\ast P_1, &
    % (\Fx)_\ast P_2 &= \VIz^\ast P_3=-P_3, &
    % (\Fx)_\ast P_3 &= \VIz^\ast P_2; \\
    (\Fy)_\ast P_1 &= \VIz^\ast P_3=-P_3, &
    (\Fy)_\ast P_2 &= \VIz^\ast P_2, &
    (\Fy)_\ast P_3 &= \VIz^\ast P_1.
\end{align}

Recall the forms
\begin{align*}
    \tilde{\alpha}_0 &= dx, \\
    \tilde{\alpha}_x &= \sign(x)\,dy-dz, \\
    \tilde{\alpha}_{xz} &= P_2\cdot(\sign(z)\,dx-\sign(x)\,dz)-P_3\,dz.
    % \alpha_0\restr{\overline{\region{0}}} &= \frac{dx}{P_3}, \\
    % \alpha_x\restr{\overline{\region{x}^+}} &= \frac{dy-dz}{P_1}, \\
    % \alpha_{xz}\restr{\overline{\region{xz}^{++}\cup\region{xz}^{+-}}} &= \frac{P_2\cdot(\sign(z)\,dx-dz)-P_3\,dz}{\sign(z)P_2P_3+P_1P_2+P_1P_3}.
\end{align*}
These defined the cone fields
\begin{align*}
    C_0 &= (\tilde{\alpha}_0,dy), &
    C_x &= (\tilde{\alpha}_x,dy), &
    C_{xz} &= (\tilde{\alpha}_{xz},dy).
\end{align*}

Dual to the differential forms $dx$, $dy$, $dz$, and $d\tilde{z}$ with respect to the nondegenerate form $\Omega$~\eqref{eqn:symplectic-form}, we define vector fields
\begin{align}
    X &= -P_3\,\partial_y+P_2\,\partial_z, &
    Y &= P_3\,\partial_x-P_1\,\partial_z, &
    Z &= -P_2\,\partial_x+P_1\,\partial_y, 
    \label{eqn:appendix:basic-vector-fields}\\
    \tilde{Z} &= yX+xY-Z. \label{eqn:appendix:Z-tilde-vector-field}
\end{align}
There, we have $\Omega(X,v)=dx(v)$, etc. %\footnote{Lemma~\ref{lem:head-vector-field} is unrelated here: the output $\tilde{v}$ satisfies $\Omega(\tilde{v},-)=-\alpha$ instead.} 
The $\Fy$-images of $X$, $Y$, and $Z$ are
\begin{align}
\label{eqn:appendix:Fy-images-of-base-vf}
    (\Fy)_\ast X &= \tilde{Z}, &
    (\Fy)_\ast Y &= Y, &
    (\Fy)_\ast Z &= X.
\end{align}
Here, we view $(\Fy)_\ast X\restr{p}=D\Fy\restr{\Fy^{-1}(p)}(X\restr{\Fy^{-1}(p)})$, etc. These vector fields verify
\begin{align*}
    \Omega(X,Y) &= P_3, &
    \Omega(Y,Z) &= P_1, &
    \Omega(Z,X) &= P_2, \\
    \Omega(X,\tilde{Z}) &= (\Fy)_\ast P_2, &
    \Omega(Y,\tilde{Z}) &= -(\Fy)_\ast P_3, &
    \Omega(Z,\tilde{Z}) &= yP_2-xP_1,
\end{align*}
and we find them analogous to $dx\wedge dy=P_3\,\Omega$, $dz\wedge d\tilde{z}=(yP_2-xP_1)\,\Omega$, etc.

\subsection{Nondegeneracy of the cone field \texorpdfstring{$C^y$}{Cy} in the region \texorpdfstring{$\mR^y$}{Ry}}%Finishing Lemma~\ref{lem:base-nondegeneracy}}
\label{sec:appendix:algebra:nondegeneracy}
{\newcommand\ta{\tilde{\alpha}}
This section is devoted to the proof of Lemma~\ref{lem:base-nondegeneracy}. Recall that the head form $\alpha$ was defined piecewise: it equals to $\ta_0$ on the domain $\Delta_0$, to $\ta_x$ on $\Delta_x$ and to $\ta_{xz}$ on $\Delta_{xz}$. Substituting the expressions for these forms (see Section~\ref{sec:appendix:algebra:notations}), we get 
\begin{equation}\label{eq:alpha-wedge}
    \alpha\wedge dy = \begin{cases}
    P_3\,\Omega & (\text{on }\region{0}),\\
    P_1\,\Omega & (\text{on }\region{x}),\\
    A_{xz}\,\Omega & (\text{on }\region{xz}),
\end{cases}
\end{equation}
where $A_{xz}$ is an auxiliary function,
\begin{equation}
    A_{xz} = \sign(z)P_2P_3+\sign(x)P_1P_2+P_1P_3.
\end{equation}
Thus, Lemma~\ref{lem:base-nondegeneracy} will be proven once we establish the non-vanishing of the right hand side of~\eqref{eq:alpha-wedge} on the closure of each of the domains. This is the statement of the following lemma.
}
\begin{lemma}
\label{lem:basic-inclusion}
    We have the following inclusions
    \begin{align}
        \overline{\region{0}} &\subset \{P_1P_2P_3<0\}\cup\{\sign(z)\cdot P_3>0\}, \label{eqn:basic-inclusion-1} \\
        \overline{\region{x}} &\subset \{\sign(x)\cdot P_1 >0 \}, \label{eqn:basic-inclusion-2} \\
        \overline{\region{xz}} &\subset \{\sign(xz)\cdot A_{xz}<0\}. \label{eqn:basic-inclusion-3}
    \end{align}
\end{lemma}
\begin{proof}
    To show \eqref{eqn:basic-inclusion-1}, from that $\region{0}=\region{\emptyset}\cup\region{z}$, we list the following subgoals:
    \begin{align}
        \overline{\region{\emptyset}} &\subset\{P_1P_2P_3<0\}, \label{eqn:basic-inclusion-11} \\
        \overline{\region{z}} &\subset \{\sign(z)\cdot P_3>0\}. \label{eqn:basic-inclusion-12}
    \end{align}

    To see \eqref{eqn:basic-inclusion-11}, observe first that
    \[P_1P_2P_3=(x^2-4)(y^2-4)(z^2-4)+2\lambda^2(xyz-8)\]
    on $S_\lambda$. For any point $(x,y,z)\in\overline{\region{\emptyset}}$, we have $|x|,|y|,|z|\leq 2$, and hence each term of $P_1P_2P_3$ expanded above is nonpositive. They can be zero all at once only if the point is on the $\scgroup$-orbit of $(2,2,2)$. However, as $P(2,2,2)=0<\lambda^2$, such points cannot be in $S_\lambda$. Whence $P_1P_2P_3<0$ on $\overline{\region{\emptyset}}$.

    To see \eqref{eqn:basic-inclusion-12} (and \eqref{eqn:basic-inclusion-2} as well, by symmetry), observe that for $(x,y,z)\in\overline{\region{z}}$, we have $|x|\leq 2$ and $|y|\leq 2$ and hence
    \[\sign(z)\cdot P_3=2|z|-\sign(z)xy\geq 2|z|-2\cdot 2=2(|z|-2)\ge 0.\]
    Meanwhile, if $\sign(z)\cdot P_3$ is non-positive, then the quantity must vanish, which implies $|z|=2$ and $\sign(z)xy=4$. The latter implies that $|x|=|y|=2$ as well, and these conditions can hold only if the point is on the $\scgroup$-orbit of $(2,2,2)$, a point that is not present in $S_\lambda$. Whence $\sign(z)\cdot P_3>0$ on $\overline{\region{z}}$.
    
    To see \eqref{eqn:basic-inclusion-3}, observe first that $\sign(xz)A_{xz}$ is $\scgroup$-invariant, so it suffices to work only on $\overline{\region{xz}^{++}}$. Let $(x,y,z)$ be a point on that domain. Then we have $x,z\geq 2\geq|y|$. Now we expand
    \begin{align*}
        -4A_{xz}\restr{\overline{\region{xz}^{++}}}&=-4(P_1P_2+P_2P_3+P_3P_1) \\
        &= (x+z)\left[(x-1)(z-1)+3\right]\cdot(2-y)^2 \\
        &\quad +(x+z)(xz-4)\cdot(4-y^2) +(x-z)^2\cdot(2+y)^2.
    \end{align*}
    % % alternative:
    % \begin{align*}
    %     &-(P_1P_2+P_2P_3+P_3P_1) \\
    %     &=(2-y)\left[(x+z)(x-1)(z-1)+(y+1)^2+2\right] +\lambda^2(2+y).
    % \end{align*}
    On the ranges of variables specified, we see that each term is nonnegative, and they vanish all at once only if $x=z$ and $y=2$. But if $y=2$, then on $S_\lambda$ we must have $(x-z)^2=\lambda^2>0$, so this cannot be the case. Whence $-4A_{xz}>0$ on $\overline{\region{xz}^{++}}$.
\end{proof}

\subsection{The head vector fields}
\label{sec:appendix:algebra:head-vector-field}

We explicitly describe the head vector field $v^y$ in terms of vector fields $X$, $Y$, and $Z$. This follows the following steps:
\begin{enumerate}
    \item find vector fields that lie on kernels of $\tilde{\alpha}_0$, $\tilde{\alpha}_x$, and $\tilde{\alpha}_{xz}$ through Lemma~\ref{lem:head-vector-field}, and
    \item normalize them, to have vector fields $v_0$, $v_x$, and $v_{xz}$ that satisfy
    \begin{align*}
        dy(v_Y)&=1, & 
        \tilde{\alpha}_Y(v_Y)&=0,
    \end{align*}
    for any label $Y\in\{0,x,xz\}$.
\end{enumerate}
As a consequence, we have
\begin{align}
    \label{eqn:head-vector-field-0}
    v^y\restr{\region{0}} = v_0 &= \frac{-1}{P_3}X, \\
    \label{eqn:head-vector-field-x}
    v^y\restr{\region{x}} = v_x &= \frac{-1}{P_1}(\sign(x)\,Y-Z), \\
    \label{eqn:head-vector-field-xz}
    v^y\restr{\region{xz}} = v_{xz} &= \frac{-1}{A_{xz}}(P_2\cdot(\sign(z)\,X-\sign(x)\,Z)-P_3\,Z),
\end{align}

Likewise, to address Lemma~\ref{lem:stable-cone-crit-Fx}, we need the head vector field $v_z'$ of
\[C_z'=(\sign(z)\,dx-dy,dy),\]
which, in the normalized form, appears as
\begin{equation}
    v_z'=\frac{-1}{P_3}(X-\sign(z)\,Y).
\end{equation}

\subsection{Stability criteria}
\label{sec:appendix:algebra:stability-criteria}

To show Lemmas~\ref{lem:stable-cone-crit-Fy} and~\ref{lem:stable-cone-crit-Fx}, morally we need to check all possible combinations of stability criteria: for Lemma~\ref{lem:stable-cone-crit-Fy}, this will be
\begin{equation}
\label{eqn:stable-cone-crit-Fy-detailed}
    \nabla P\cdot(v_X\times(\Fy)_\ast v_Y)>0,
\end{equation}
for any $X,Y\in\{0,x,xz\}$, and for Lemma~\ref{lem:stable-cone-crit-Fx}, this will be
\begin{equation}
\label{eqn:stable-cone-crit-Fx-detailed}
    \nabla P\cdot(v_X\times(\Fy)_\ast v_z')>0,
\end{equation}
for any $X\in\{x,xz\}$. This yields $3\times 3=9$ cases to check for \eqref{eqn:stable-cone-crit-Fy-detailed}, and $2$ cases to check for \eqref{eqn:stable-cone-crit-Fx-detailed}. However, for the former, it turns out that not all are in need.

\subsubsection{Overlap perspective}
Figure~\ref{fig:overlap-of-images-Fy} %and \ref{fig:overlap-of-images-Fx} 
depicts how the images of each domain in $y$\smol{} region overlap with other domains on the $y$\smol{} region, after the map $\Fy$.
%\todo[inline]{Overlap figures, to be added}

\begin{figure}[htbp]
    \begin{tikzpicture}
    %%%%%%%%%%%%% ORIGINAL, BIG COUPLING
        \begin{scope}[opacity=.4]
        \foreach \i/\j in {.75/1.25}{
            % frame
            \draw (-5.5,-1) -- (5.5,-1);
            \draw (-5.5,1) -- (5.5,1);
            
            \node at (-5,0) {$\cdots$};
            \node at (5,0) {$\cdots$};
            
            % boundaries of Del_0
            \draw (-4.5,-1) -- ++(0,2);
            \draw (-2.5,-1) -- ++(0,2);
            
            \draw (4.5,-1) -- ++(0,2);
            \draw (2.5,-1) -- ++(0,2);

            % boundaries of Del_x
            \draw ({2.5-\i},1) -- ++({-\j},-2);
            \draw ({-2.5+\i},-1) -- ++(\j,2);

            % labels
            %% Del_0+
            %\fill[yshift=-\i*.5cm,white] (-3.5,0) ++(-.8em,-.7em) -- ++(1.6em,0) -- ++(0,1.4em) -- ++(-1.6em,0) -- cycle;
            \node at (-3.5,-\i/3) {$\region{0}^+$};
            %% Del_xz++
            %\fill[white] ({-2.5+.4*\i+.4*\j},.3) ++(-1.1em,-.7em) -- ++(2.2em,0) -- ++(0,1.4em) -- ++(-2.2em,0) -- cycle;
            \node at ({-2.5+.4*\i+.4*\j},.3) {$\region{xz}^{++}$};
            %% Del_x+
            %\fill[white] (-.8em,-.7em) -- ++(1.6em,0) -- ++(0,1.4em) -- ++(-1.6em,0) -- cycle;
            \node at (0,-\i/3) {$\region{x}^+$};
            %% Del_xz+-
            \node at ({2.5-.4*\i-.4*\j},-.3) {$\region{xz}^{+-}$};
            %% Del_0-
            \node at (3.5,-\i/3) {$\region{0}^-$};
            }
            
            % range of coupling const
            %\node[below] at (0,-1.25) {$\lambda>4$\textsf{ case}};
        \end{scope}
    %%%%%%%%%%%%% IMAGE, BIG COUPLING
    \begin{scope}
        \foreach \i/\j in {.75/1.25}{
            % frame
            \draw (-5.5,-1) -- (5.5,-1);
            \draw (-5.5,1) -- (5.5,1);
            
            \node at (-5,0) {$\cdots$};
            \node at (5,0) {$\cdots$};
            
            % boundaries of Fy(Del_x)
            \draw (-4.5,-1) -- ++(0,2);
            \draw (-2.5,-1) -- ++(0,2);
            
            \draw (4.5,-1) -- ++(0,2);
            \draw (2.5,-1) -- ++(0,2);

            % boundaries of Fy(Del_0)
            \draw ({2.5-\i},-1) -- ++({-\j},2);
            \draw ({-2.5+\i},1) -- ++(\j,-2);

            % labels
            %% Fy(Del_0)
            \node at (0,\i/3) {$\Fy(\region{0}^+)$};
            %% Fy(Del_x)
            \node at (3.5,\i/3)
            {$\Fy(\region{x}^+)$};
            \node at (-3.5,\i/3)
            {$\Fy(\region{x}^-)$};
            %% Fy(Del_xz)
            \node at (1.75cm-.2em,\i*.65)
            {$\Fy(\region{xz}^{++})$};
            \node at (-1.75cm+.2em,-\i*.65)
            {$\Fy(\region{xz}^{-+})$};
        }
        % range of coupling const
        \node[below] at (0,-1.25) {$\lambda>4$\textsf{ case}};
    \end{scope}
    %%%%%%%%%%%%% ORIGINAL, SMOL COUPLING
        \begin{scope}[yshift=-3.5cm,opacity=.4]
        \foreach \i/\j in {.5/1.75}{
            % frame
            \draw (-4.5,-1) -- (4.5,-1);
            \draw (-4.5,1) -- (4.5,1);

            \node at (-4,0) {$\cdots$};
            \node at (4,0) {$\cdots$};
            
            % boundaries of Del_0
            \draw (-3.5,-1) -- ++(0,2) ++(2,0) -- ++(0,-2);
            \draw (3.5,-1) -- ++(0,2) ++(-2,0) -- ++(0,-2);

            % boundaries of Del_x
            \draw (-1.5,-1) ++(0,\i) -- ++(\j,{2-\i});
            \draw (1.5,1) ++(0,-\i) -- ++(-\j,{\i-2});

            % labels
            %% Del_0+
            %\fill[white] (-2.5,0) ++(-.8em,-.7em) -- ++(1.6em,0) -- ++(0,1.4em) -- ++(-1.6em,0) -- cycle;
            \node at (-2.5,-\i/2) {$\region{0}^+$};
            %% Del_xz++
            %\fill[white] ({-1.5+.3*\j},1) ++(0,-.92em) ++(-1.1em,-.7em) -- ++(2.2em,0) -- ++(0,1.4em) -- ++(-2.2em,0) -- cycle;
            \node[below] at ({-1.5+.3*\j},1) {$\region{xz}^{++}$};
            %% Del_x+
            %\fill[white] (-.8em,-.7em) -- ++(1.6em,0) -- ++(0,1.4em) -- ++(-1.6em,0) -- cycle;
            \node at (-\i/2,-\i/2) {$\region{x}^+$};
            %% Del_xz+-
            \node[above] at ({1.5-.3*\j},-1) {$\region{xz}^{+-}$};
            %% Del_0-
            \node at (2.5,-\i/2) {$\region{0}^-$};
        }
        
            % range of coupling const
            %\node[below] at (0,-1.25) {$\lambda<4$\textsf{ case}};
        \end{scope}
    %%%%%%%%%%%%% IMAGE, SMOL COUPLING
    \begin{scope}[yshift=-3.5cm]
        \foreach \i/\j in {.5/1.75}{
            % frame
            \draw (-4.5,-1) -- (4.5,-1);
            \draw (-4.5,1) -- (4.5,1);

            \node at (-4,0) {$\cdots$};
            \node at (4,0) {$\cdots$};

            % boundaries of Fy(Del_0)
            \draw (1.5-\j,1) -- ++({\j*2/(2-\i)},-2);
            \draw (-1.5+\j,-1) -- ++({-\j*2/(2-\i)},2);
            
            % boundaries of Fy(Del_x)
            \draw (3.5,-1) -- ++(0,{2-\i}) -- ++({-\j*\i/(2-\i)},\i);
            \draw (1.5,1) -- ++(0,{-2+\i});
            \draw (-3.5,1) -- ++(0,{-2+\i}) -- ++({\j*\i/(2-\i)},-\i);
            \draw (-1.5,-1) -- ++(0,{2-\i});

            % labels
            %% Fy(Del_0)
            \node at (-\i/4,\i/3) {$\Fy(\region{0}^+)$};
            %% Fy(Del_x)
            \node at (2.5,\i/2) {$\Fy(\region{x}^+)$};
            \node at (-2.5,\i/2) {$\Fy(\region{x}^-)$};
            %% Fy(Del_xz)
            \draw[-latex] (1.8,1cm+.75em) node[right] {$\Fy(\region{xz}^{++})$} to[bend right] (1,.5);
            \draw[-latex] (-1.8,-1cm-.75em) node[left] {$\Fy(\region{xz}^{-+})$} to[bend right] (-1,-.5);
        }
        % range of coupling const
        \node[below] at (0,-1.25) {$\lambda<4$\textsf{ case}};
    \end{scope}
    \end{tikzpicture}
    \caption{The $\Fy$-images of $\region{0}$, $\region{x}^+$, and $\region{xz}^{++}$ on the $y$\smol{} region, overlapped on Figure~\ref{fig:domains-in-Ry}.}
    \label{fig:overlap-of-images-Fy}
\end{figure}

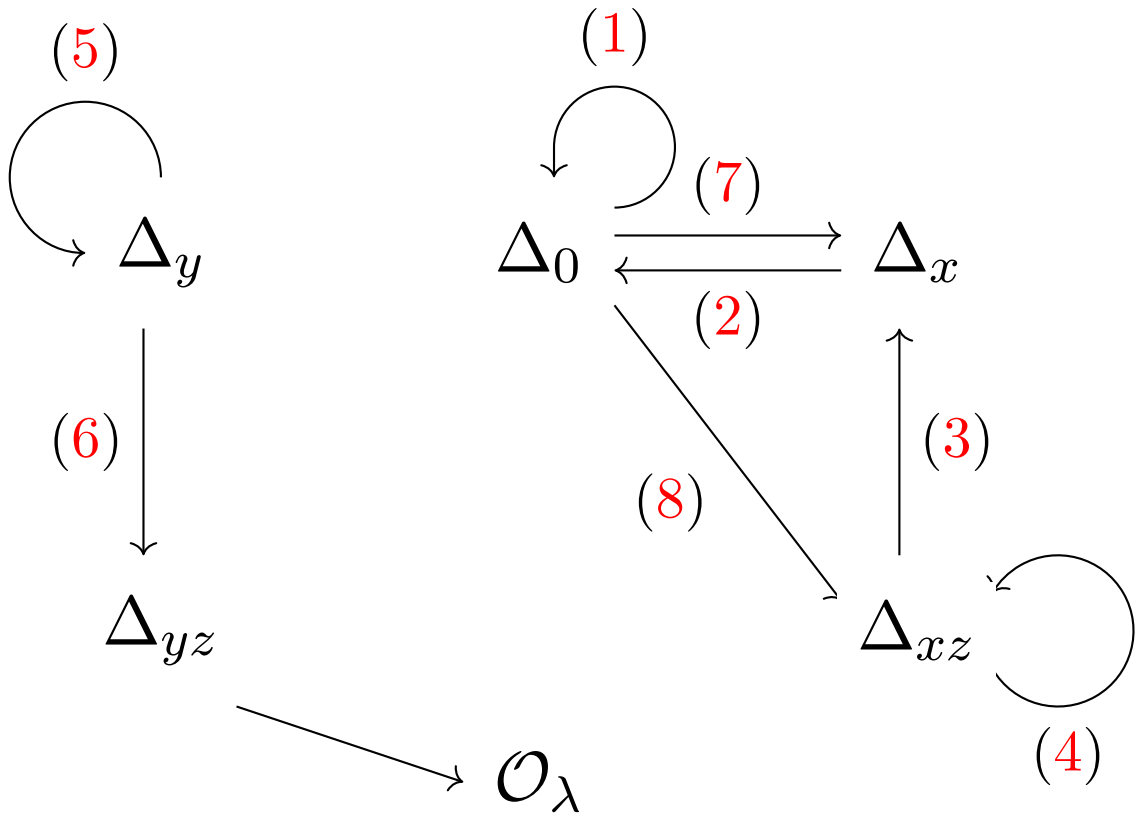
\begin{figure}
    \centering
    \begin{tikzpicture}
        \foreach \i/\j/\k in {dashed/black/1.2}{ % color option 2
        %% indication of the band zones
        %\draw[dashed,gray] (0,0) -- (0,-1.5) node[left] {$\Rx$} node[right] {$\Ry$};
        % arrows in the zone R_y
        %% {} -> {}
        \draw[\j,->] (0,1.3) ++ (.5,0) arc (-90:180:.4) to ++(0,-.2);
        \node[above,\j] at (.5,2.1) {\eqref{enum:goal-1}};
        
        %% {} -> z
        %\draw[\j,->] (0,2.5) ++ (.3em,-.5) to ++(0,-1.5);
        %% 0 -> x
        \draw[\j,->] (0,1) ++(.5,.3em) to node[above] {\eqref{enum:goal-7}} ++(1.5,0);
        %% x -> {}
        %\draw[\j,->] (2,1) ++ (0,.9em) to (.5,2.3);
        %\node[\j] at ({2.5/3},{3.5/3}) {};

        %% x -> 0
        \draw[\j,->] (2.5,1) ++(-.5,-.3em) to node[below] {\eqref{enum:goal-2}} ++(-1.5,0);
        %% 0 -> xz
        \draw[\j,->] (0,1) ++(.5,-.9em) to node[below left] {\eqref{enum:goal-8}} (2,-1.3);
        %% xz -> x
        \draw[\j,->] (2.5,-1.5) ++(-.3em,.5) to node[right] {\eqref{enum:goal-3}} ++(0,1.5);
        \node[\j] at ({5/3},{0/3}) {};

        %% xz -> xz
        \draw[\j,->] (2.5,-1.5) ++(.5,-.25) arc (-150:150:.5);
        \node[\j,below] at (3.5,-2) {\eqref{enum:goal-4}};
        
        %% x -> xz
        %\draw[\i,->] (2.5,1) ++(.3em,-.5) to node[\i,right] {$\Fx$} ++(0,-1.5);
        %% x -> x
        %\draw[\i,->] (2.5,1) ++(0,.5) arc (180:-90:.5);
        %\node[\i,above] at (3,2) {$\Fx$};
        % arrows in the zone R_x
        \begin{scope}[xscale=-1]
        %% 0 -> 0
        %\draw[\i,->] (0,1.3) ++ (.5,0) arc (-90:180:.4) to ++(0,-.2);
        %\node[\i,left] at (.7,2.3) {$\Fx$};

        %% {} -> z
        %\draw[\i,->] (0,2.5) ++ (.3em,-.5) to ++(0,-1.5);
        %% 0 -> y
        %\draw[\i,->] (0,1) ++(.5,.3em) to node[above] {$\Fx$} ++(1.5,0);
        %% y -> {}
        %\draw[\i,->] (2,1) ++ (0,.9em) to (.5,2.3);
        %\node[\i] at ({2.5/3},{3.5/3}) {$\Fx$};
        
        %% y -> 0
        %\draw[\i,->] (2.5,1) ++(-.5,-.3em) to ++(-1.5,0);
        %% 0 -> yz        
        %\draw[\i,->] (0,1) ++(.5,-.9em) to (2,-1.3);
        %% yz -> y
        %\draw[\i,->] (2.5,-1.5) ++(-.3em,.5) to ++(0,1.5);
        %\node[\i] at ({5/3},{0/3}) {$\Fx$};
        
        %% yz -> yz
        %\draw[\i,->] (2.5,-1.5) ++(.5,-.25) arc (-150:150:.5);
        %\node[\i,below] at (3.5,-2) {$\Fx$};

        %% y -> yz
        \draw[\j,->] (2.5,1) ++(.3em,-.5) to node[\j,left] {\eqref{enum:goal-6}} ++(0,-1.5);
        %% y -> y
        \draw[\j,->] (2.5,1) ++(0,.5) arc (180:-90:.5);
        \node[\j,above] at (3,2) {\eqref{enum:goal-5}};
        \end{scope}
        % to the infinity and beyond
        %\draw[\i,->] (2.5,-1.5) ++(-.5,-.5) to node[below] {$\Fx$} ++(-1.5,-.5);
        \draw[xscale=-1,\j,->] (2.5,-1.5) ++(-.5,-.5) to node[below] {} ++(-1.5,-.5);
        % nodes for the regions
        %\node[fill=white] at (0,0) {\scalebox{\k}{$[z]$}};
        \node[fill=white] at (0,1) {\scalebox{\k}{$\region{0}$}};
        \node[fill=white] at (2.5,-1.5) {\scalebox{\k}{$\region{xz}$}};
        \node[fill=white] at (2.5,1) {\scalebox{\k}{$\region{x}$}};
        \node[fill=white] at (-2.5,-1.5) {\scalebox{\k}{$\region{yz}$}};
        \node[fill=white] at (-2.5,1) {\scalebox{\k}{$\region{y}$}};
        \node[fill=white] at (0,-2.5) {\scalebox{\k}{$\mO_\lambda$}};
    }
    \end{tikzpicture}
    \caption{Actions of $\Fy$ on the domains $\region{\bullet}$. Markers like (\ref{enum:goal-1}) indicate the corresponding inequalities in Proposition~\ref{lem:appendix:wrapper-for-stable-cone-crit} and its proof.}
    \label{fig:automaton-of-region-dynamics-simple}
\end{figure}

Figure~\ref{fig:automaton-of-region-dynamics-simple} depicts where each domain reaches along the map $\Fy$. For instance, because the image $\Fy(\region{0})$ is in the union $\region{0}\cup\region{x}\cup\region{xz}$, we cast three arrows from $\region{0}$ to $\region{0}$, $\region{x}$, and $\region{xz}$.

\subsubsection{Goal inequalities}

Tracing the arrows of Figure~\ref{fig:automaton-of-region-dynamics-simple}, we see that it suffices to prove
%\todo{Made markers in Fig.~\ref{fig:automaton-of-region-dynamics-simple}; decide to keep or no}
\begin{itemize}
    \item \eqref{eqn:stable-cone-crit-Fy-detailed} for $(X,Y)=(0,0),(x,0),(xz,0),(0,x),(x,xz),(xz,xz)$, to prove Lemma~\ref{lem:stable-cone-crit-Fy}, and
    \item \eqref{eqn:stable-cone-crit-Fx-detailed} for $X=x,xz$, to prove Lemma~\ref{lem:stable-cone-crit-Fx}.
\end{itemize}
This reduces to $8$ inequalities to prove, but it turns out that \eqref{eqn:stable-cone-crit-Fy-detailed} for $(X,Y)=(x,0),(xz,0)$ are redundant. Together with further reduction by the $\scgroup$-symmetry, we have the final checklist stated below.
\begin{proposition}
    \label{lem:appendix:wrapper-for-stable-cone-crit}
    The following inequalities hold: 
    \begin{enumerate}
    \item\label{enum:goal-1} On $\Fy(\region{0})\cap\region{0}$, we have $\nabla P\cdot(v_0\times(\Fy)_\ast v_0)>0$.
    %\item\label{enum:goal-7} On $\Fy(\region{0})\cap\region{x}^+$, we have $\nabla P\cdot(v_x\times(\Fy)_\ast v_0)>0$.
    %\item\label{enum:goal-8} On $\Fy(\region{0})\cap\region{xz}^{++}$, we have $\nabla P\cdot(v_{xz}\times (\Fy)_\ast v_0)>0$.
    \item\label{enum:goal-2} On $\Fy(\region{x}^+)\cap\region{0}$, we have $\nabla P\cdot(v_0\times (\Fy)_\ast v_x)>0$.
    \item\label{enum:goal-3} On $\Fy(\region{xz}^{++})\cap\region{x}^+$, we have $\nabla P\cdot(v_x\times (\Fy)_\ast v_{xz})>0$.
    \item\label{enum:goal-4} On $\Fy(\region{xz}^{++})\cap\region{xz}$, we have $\nabla P\cdot(v_{xz}\times (\Fy)_\ast v_{xz})>0$.
    \item\label{enum:goal-5} On $\Fy(\region{z}^+)\cap\region{x}^+$, we have $\nabla P\cdot(v_x\times(\Fy)_\ast v_z')>0$.
    \item\label{enum:goal-6} On $\Fy(\region{z}^+)\cap\region{xz}^{++}$, we have $\nabla P\cdot(v_{xz}\times(\Fy)_\ast v_z')>0$.
    \end{enumerate}
    Moreover, Lemma~\ref{lem:stable-cone-crit-Fy} follows from all of the above. Lemma~\ref{lem:stable-cone-crit-Fx} follows from the last two.
\end{proposition}
\begin{remark}
The formulation of part (\ref{enum:goal-4}) may look a bit exceptional: this is because we have
\[\Fy(\region{xz}^{++})\subset\region{x}^+\cup\region{xz}^{++}\cup\region{xz}^{+-}\]
in general, making $\Fy(\region{xz}^{++})\cap\region{xz}^{++}$ too small for our purpose.
\end{remark}
\begin{proof}
    That (\ref{enum:goal-5}) and (\ref{enum:goal-6}) imply Lemma~\ref{lem:stable-cone-crit-Fx} is clear from the discussions above. But observe also that these imply
    \[C^y\restr{\region{x}\cup\region{xz}}\subset(\Fy)_\ast C_z'\subset(\Fy)_\ast C_0,\]
    strict in heads, on $\Fy(\region{z})\cap(\region{x}\cup\region{xz})$ (cf. Figure~\ref{fig:intermediate-conefield}). Moreover, we have
    \[\Fy(\region{0})\cap(\region{x}\cup\region{xz})=\Fy(\region{z})\cap(\region{x}\cup\region{xz}).\]
    Hence, as consequences of (\ref{enum:goal-5}) and (\ref{enum:goal-6}), we have the following.
    %\todo[inline]{Footnote to address the following extra fact: given $C\subset C'$ strict in heads and sharing tails, for head vectors $v,v'$ of $C,C'$ normalized w.r.t. the fixed common tail forms, we have $\nabla P\cdot(v\times v')>0$.}
    \begin{enumerate}
    \addtocounter{enumi}{6}
        \item\label{enum:goal-7} On $\Fy(\region{0})\cap\region{x}$, we have $C_x\subset(\Fy)_\ast C_0$, strict in heads. (Equivalently, $\nabla P\cdot(v_x\times(\Fy)_\ast v_0)>0$; see the discussion before Lemma~\ref{lem:stable-cone-crit-Fy})
        \item\label{enum:goal-8} On $\Fy(\region{0})\cap\region{xz}$, we have $C_{xz}\subset(\Fy)_\ast C_0$, strict in heads. (Equivalently, $\nabla P\cdot(v_{xz}\times(\Fy)_\ast v_0)>0$.)
    \end{enumerate}
    
    The inequalities (\ref{enum:goal-1})--(\ref{enum:goal-4}), together with the consequences (\ref{enum:goal-7}) and (\ref{enum:goal-8}) above, resolve all the relevant cases needed to show Lemma~\ref{lem:stable-cone-crit-Fy}.

    The actual proofs of these inequalities are postponed to Lemma~\ref{lem:algebraic-reformulations}.
\end{proof}

\subsubsection{Algebraic reformulations}
Although Proposition~\ref{lem:appendix:wrapper-for-stable-cone-crit} lists explicit inequalities with explicit domains of interest, the inequalities can be simplified a bit, as follows.
\begin{lemma}
\label{lem:algebraic-reformulations}
    The following inequalities hold:
    \begin{enumerate}[(a)]
        \item\label{enum:alg-ineq-1} On $\Fy(\region{0})\cap\region{0}$, we have
        \[\frac{\Omega(X,\tilde{Z})}{P_3\cdot(\Fy)_\ast P_3}>0.\]
        % \item\label{enum:alg-ineq-7}\todo{Obsolete} On $\Fy(\overline{\region{0}})\cap\overline{\region{x}^+}$, we have
        % \[\Omega(Y-Z,\tilde{Z})>0.\]
        % \item\label{enum:alg-ineq-8}\todo{Obsolete} On $\Fy(\overline{\region{0}})\cap\overline{\region{xz}^{++}}$, we have
        % \[\Omega(P_2\cdot(X-Z)-P_3\,Z,\tilde{Z})<0.\]
        \item\label{enum:alg-ineq-2}
        On $\Fy(\region{x}^+)\cap\region{0}$, we have
        \[\frac{\Omega(X,Y-X)}{P_3}>0.\]
        \item\label{enum:alg-ineq-3} On $\Fy(\region{xz}^{++})\cap\region{x}^+$, we have
        \[\Omega(Y-Z,(\Fy)_\ast P_2\cdot(\tilde{Z}-X)-(\Fy)_\ast P_3\cdot X)<0.\]
        \item\label{enum:alg-ineq-4} On $\Fy(\region{xz}^{++})\cap\region{xz}$, we have
        \[\Omega(P_2\,X-(P_2+P_3)\sign(z)\,Z,(\Fy)_\ast P_2\cdot(\tilde{Z}-X)-(\Fy)_\ast P_3\cdot X)>0.\]
        \item\label{enum:alg-ineq-5} On $\Fy(\region{z}^+)\cap\region{x}^+$, we have
        \[\Omega(Y-Z,\tilde{Z}-Y)>0.\]
        \item\label{enum:alg-ineq-6} On $\Fy(\region{z}^+)\cap\region{xz}^{++}$, we have
        \[\Omega(P_2\cdot(X-Z)-P_3\cdot Z,\tilde{Z}-Y)<0.\]
    \end{enumerate}
    Each inequality is equivalent to the corresponding claim (\ref{enum:goal-1})--(\ref{enum:goal-6}) of Proposition~\ref{lem:appendix:wrapper-for-stable-cone-crit}, respectively.
\end{lemma}
\begin{proof}
    The parts of Proposition~\ref{lem:appendix:wrapper-for-stable-cone-crit} take the form $\nabla P\cdot(v\times(\Fy)_\ast w)>0$ on specific domains. Thanks to
    \begin{equation}
    \label{eqn:cross-product-and-symplectic-form}
        \nabla P\cdot(v\times w)=\|\nabla P\|^2\cdot\Omega(v,w),
    \end{equation}
    this is equivalent to
    \begin{equation}
    \label{eqn:general-stability-criteria}
        \Omega(v,(\Fy)_\ast w)>0.
    \end{equation}
    The inequalities we see in the statement are all based on \eqref{eqn:general-stability-criteria}, with appropriate choice of vector fields $(v,w)$, and with some easy simplifications if available.

    Recall, in~\eqref{eqn:appendix:Fy-images-of-base-vf}, we have $\Fy$-images of $X$, $Y$, and $Z$ respectively be $\tilde{Z}$, $Y$, and $X$. These will help calculating $(\Fy)_\ast w$'s below.

    For (\ref{enum:goal-1}), we have
    \[\Omega(v_0,(\Fy)_\ast v_0)=\frac{\Omega(-X,-(\Fy)_\ast X)}{P_3\cdot(\Fy)_\ast P_3}=\frac{\Omega(X,\tilde{Z})}{P_3\cdot(\Fy)_\ast P_3}.\]
    Positivity of this is precisely what (\ref{enum:alg-ineq-1}) is.

    For (\ref{enum:goal-2}), we evaluate
    \[\Omega(v_0,(\Fy)_\ast v_x)=\frac{\Omega(-X,-(\Fy)_\ast(Y-Z))}{P_3\cdot(\Fy)_\ast P_1}=\frac{\Omega(X,Y-X)}{P_3\cdot(\Fy)_\ast P_1}.\]
    It remains to note that $P_1>0$ on $\overline{\region{x}^+}$, which yields $(\Fy)_\ast P_1>0$ on $\Fy(\overline{\region{x}^+})$. Eliminate that factor from the denominator, and reduce to (\ref{enum:alg-ineq-2}).

    For (\ref{enum:goal-3}), we evaluate $\Omega(v_x,(\Fy)_\ast v_{xz})$:
    \begin{align*}
        \Omega(v_x,(\Fy)_\ast v_{xz})&=\frac{\Omega(-(Y-Z),-(\Fy)_\ast(P_2(X-Z)-P_3Z))}{P_1\cdot(\Fy)_\ast A_{xz}} \\
        &=\frac{\Omega(Y-Z,(\Fy)_\ast P_2\cdot(\tilde{Z}-X)-(\Fy)_\ast P_3\cdot X)}{P_1\cdot(\Fy)_\ast A_{xz}}.
    \end{align*}
    Here, the denominator is negative on $\region{x}^+\cap\Fy(\region{xz}^{++})$: we have $P_1>0$ on $\overline{\region{x}^+}$, and $(\Fy)_\ast A_{xz}<0$ on $\Fy(\overline{\region{xz}^{++}})$. This reduces to (\ref{enum:alg-ineq-3}), claiming the negativity of the numerator.

    For (\ref{enum:goal-4}), we evaluate $\Omega(v_{xz},(\Fy)_\ast v_{xz})$ on $\Fy(\region{xz}^{++})\cap\region{xz}$. This yields a fraction $N/D$, where
    \begin{align*}
        N &= \Omega(P_2\sign(z)\cdot X-(P_2+P_3)Z,(\Fy)_\ast P_2\cdot(\tilde{Z}-X)-(\Fy)_\ast P_3\cdot X), \\
        D &= A_{xz}\cdot(\Fy)_\ast A_{xz}.
    \end{align*}
    Thanks to \eqref{eqn:basic-inclusion-3}, we see that $(\Fy)_\ast A_{xz}<0$ on $\Fy(\overline{\region{xz}^{++}})$, while $A_{xz}$ follows the sign of $-\sign(xz)$ on $\overline{\region{xz}}$. However, as $\Fy(\overline{\region{xz}^{++}})\subset\{x>2\}$, we conclude that the sign of $D$ is $(-1)\cdot(-\sign(z))=\sign(z)$. 
    So we have $\Omega(v_{xz},(\Fy)_\ast v_{xz})=N/D>0$ if and only if
    \[\sign(z)\cdot N>0,\]
    which, after some algebra, reduces to the claimed inequality in (\ref{enum:alg-ineq-4}).

    The arguments for (\ref{enum:goal-5})$\Leftrightarrow$(\ref{enum:alg-ineq-5}) and (\ref{enum:goal-6})$\Leftrightarrow$(\ref{enum:alg-ineq-6}) are essentially no different from that of (\ref{enum:goal-3})$\Leftrightarrow$(\ref{enum:alg-ineq-3}) seen before. 
    The actual proofs of inequalities (\ref{enum:alg-ineq-1})--(\ref{enum:alg-ineq-6}) are postponed to Sections~\ref{sec:appendix:algebra:proof-1}--\ref{sec:appendix:algebra:proof-3}.
\end{proof}

\subsection{Proof of inequalities: entr\'ees} 
\label{sec:appendix:algebra:proof-1}

The inequalities (\ref{enum:alg-ineq-1}), (\ref{enum:alg-ineq-2}), (\ref{enum:alg-ineq-5}), and (\ref{enum:alg-ineq-6}) have fairly easy proofs, that we present below.

To show (\ref{enum:alg-ineq-1}), we first remark that
\[\Fy(\region{0})\cap\region{0}=\Fy(\region{\emptyset})\overset{\eqref{eqn:basic-inclusion-11}}\subset\Fy(\{P_1P_2P_3<0\}),\]
and compute to show
\[\frac{\Omega(X,\tilde{Z})}{P_3\cdot(\Fy)_\ast P_3}=\frac{(\Fy)_\ast P_2}{-(\Fy)_\ast P_1\cdot (\Fy)_\ast P_3}=-\left(\frac{P_2}{P_1P_3}\right)\circ\Fy^{-1}>0\]
on $\Fy(\{P_1P_2P_3<0\})$.

Showing (\ref{enum:alg-ineq-2}) is immediate:
\[\frac{\Omega(X,Y-X)}{P_3}=\frac{P_3-0}{P_3}=1>0.\]

To show (\ref{enum:alg-ineq-5}), we work on some algebra and reveal that the target function has the following factorization:
\[\Omega(Y-Z,\tilde{Z}-Y)=(x-2)\cdot(y^2+2x).\]
This is clearly positive on
\[\Fy(\region{z}^+)\cap\region{x}^+\subset\{x>2\}.\]

To show (\ref{enum:alg-ineq-6}), we let $\Xi_f$ be the negative of the target,
\[\Xi_f=-\Omega(P_2\cdot(X-Z)-P_3\cdot Z,\tilde{Z}-Y),\]
in which we aim to show that it is positive on
\[\Fy(\region{z}^+)\cap\region{xz}^{++}\subset\{x>2,|y|\le 2,z>2\}.\]
The target function $\Xi_f$ factors by $(x-2)$, with the quotient
\begin{align*}
    \frac{\Xi_f}{x-2} &= 2(x-y)(2x+y^2) \\
    &\quad + (2-y)(x^2+x+y)\cdot (z-2) \\
    &\quad + (x+y)\cdot(z-2)^2,
\end{align*}
and each term is clearly nonnegative on the region of interest; the first and last terms are strictly positive.

\subsection{Showing positivity of a polynomial}
\label{sec:positivity-technique}

For a polynomial $f(t)$, we introduce two tricks to show its positivity on some intervals.

\subsubsection{Positive coefficients} Suppose we want to show that $f(t)>0$ on $t\geq a$. We say \emph{$f(t)$ has positive coefficients in variable $(t-a)$}, denoted by $f(t)\succeq_{(t-a)}0$, if the expansion $f(t)=\sum c_i(t-a)^i$ has nonnegative coefficients. (Here, we have $0\succeq_{(t-a)}0$ by definition.) For instance, we have $x^2-x+1\not\succeq_x0$ but $x^2-x+1=(x-\frac12)^2+\frac34\succeq_{(x-\frac12)}0$.

That $f(t)\succeq_{(t-a)}0$ already guarantees that $f(t)\ge 0$ on $t\ge a$. If, moreover, $f\not\equiv 0$, then we have $f(t)>0$ on $t>a$. 
% To upgrade this to strict positivity, a positive boundary value suffices.
% \begin{lemma}
%     If $f(t)\succeq_{(t-a)}0$ and $f(a)>0$, then $f(t)>0$ on $t\ge a$.
% \end{lemma}
We can generalize the notation and the trick to multivariate polynomials: we write $f(x,y)\succeq_{(x-a),(y-b)}0$ if the expansion of $f$ in $(x,y)=(a,b)$ has nonnegative coefficients. Thus, we have $f(x,y)>0$ on $x>a$ and $y>b$ if $f(x,y)\succeq_{(x-a),(y-b)}0$ and $f\not\equiv0$.

\subsubsection{Bernstein expansions} For compact intervals, especially when positive coefficient may fail, we can use \emph{Bernstein expansion} of the polynomial $f(t)$ on the interval $a\leq t\leq b$ to test positivity.

\begin{lemma}[Bernstein coefficients]
\label{lem:bernstein-coeff}
    Let $f(t)=\sum_{j=0}^mc_j(t-a)^j$ be a polynomial centered at $a$. For any $n\geq m$, $f(t)$ has the Bernstein expansion
    \[f(t)=\sum_{i=0}^n\beta_i\binom{n}{i}\frac{(t-a)^i(b-t)^{n-i}}{(b-a)^n},\quad\text{ where }\beta_i=\sum_{j=0}^m\frac{\binom{i}{j}}{\binom{n}{j}}c_j(b-a)^j.\]
    Here, we view $\binom{i}{j}=0$ if $i<j$.
\end{lemma}

The polynomial 
\begin{equation}
\label{eqn:bernstein-basis}
    B_{i,n,a,b}(t)=\binom{n}{i}\frac{(t-a)^i(b-t)^{n-i}}{(b-a)^n}
\end{equation}
is called the \emph{$i$-th degree $n$ Bernstein basis} on the interval $[a,b]$. 

\iftrue
Observe that each basis polynomial is nonnegative on the interval $[a,b]$. So if all Bernstein coefficients are nonnegative and the degree $n$ is positive, we can bound $f(t)$ on $[a,b]$ from below by
\[f(t)\ge\beta_0 B_{0,n,a,b}(t)+\beta_nB_{n,n,a,b}(t)=\frac{\beta_0(b-t)^n+\beta_n(t-a)^n}{(b-a)^n}.\]
Showing positivity of this lower bound is easier: for instance, if $\beta_0>0$ ($\beta_n>0$, resp.), then the bound is positive on $[a,b)$ ($(a,b]$, resp.).
\else
\begin{lemma}
    Suppose we have written $f(t)$ in the Bernstein expansion,
    \[f(t)=\sum_{i=0}^n\beta_iB_{i,n,a,b}(t),\]
    by some $n\geq\deg f$. Suppose $\beta_i\geq 0$ for all $i$. Then
    \begin{enumerate}[(a)]
        \item unless $f=0$, we have $f(t)>0$ on $a<t<b$;
        \item $\beta_0>0$ implies $f(t)>0$ on $a\leq t<b$; and
        \item $\beta_n>0$ implies $f(t)>0$ on $a<t\leq b$.
    \end{enumerate}
\end{lemma}
\begin{proof}
    Since Bernstein basis polynomials are strictly positive on the open interval $(a,b)$, depending on whether $\beta_i=0$ for all $i$ or not, we have $f=0$ or $f(t)>0$ on $a<t<b$. The rest relies on testing whether the values of $f(a)=\beta_0$ or $f(b)=\beta_n$ are positive.
\end{proof}
\fi

\begin{remark}
    The so-called \emph{Goursat transformation}
    \[t=a+(b-a)\cdot\frac{s}{1+s},\quad\text{ or equivalently, }\quad s=\frac{t-a}{b-t},\]
    turns the Bernstein basis to a `monomial' in $s$:
    \[\binom{n}{i}\frac{(t-a)^i(b-t)^{n-i}}{(b-a)^n}=\binom{n}{i}\frac{s^i}{(1+s)^n},\]
    while transforming the interval range $a\le t\le b$ to $0\le s\le\infty$. 
    So checking positivity by the Bernstein expansion is equivalent to checking whether the Goursat transform $(1+s)^nf(a+(b-a)\frac{s}{1+s})$ of $f(t)$ has positive coefficients.
\end{remark}

\subsection{Proof of inequality (\ref{enum:alg-ineq-3})}
\label{sec:appendix:algebra:proof-2}

Let $\Xi_c$ be the negative of the target,
\[\Xi_c=-\Omega(Y-Z,(\Fy)_\ast P_2\cdot(\tilde{Z}-X)-(\Fy)_\ast P_3\cdot X).\]
We aim to show $\VIz^\ast\Xi_c>0$ on
\begin{align*}
    \VIz(\Fy(\region{xz}^{++})\cap\region{x}^+) &= \VIz(\{x>2,|y|\le 2,|z|\le2,\tilde{z}>2\}) \\
    &= \{x>2,|y|\le 2,z>2,|\tilde{z}|\le 2\} \\
    &\subset \{x>2,0<y\le 2,z>2\}.
\end{align*}
(The last inclusion follows from $xy=z+\tilde{z}>2+(-2)=0$.) 

As $y\in(0,2]$ and $\VIz^\ast\Xi_c$ has degree $3$ in $y$, we Bernstein expand $\VIz^\ast\Xi_c$ as
\[\VIz^\ast\Xi_c=\sum_{i=0}^3c_i(x,z)\cdot B_{i,3,0,2}(y),\]
where $c_i$'s are polynomials in $x$ and $z$.

If we list $c_i$'s expanded at $x=2$ and $z=2$, then with $x_0=x-2>0$ and $z_0=z-2>0$, we have
\begin{align*}
    c_0 &= (8z_0 + 16)+(2z_0^2 + 20z_0 + 32)x_0 \\
    &\qquad+(z_0^2 + 12z_0 + 20)x_0^2+(2z_0 + 4)x_0^3, \\
    3c_1 &= (4z_0^2 + 40z_0 + 48)+(10z_0^2 + 60z_0 + 80)x_0 \\
    &\qquad+ (3z_0^2 + 26z_0 + 52)x_0^2+(4z_0 + 12)x_0^3, \\
    3c_2 &= (8z_0^2 + 32z_0)+(14z_0^2 + 40z_0 + 48)x_0 \\
    &\qquad+ (3z_0^2 + 12z_0 + 44)x_0^2+(2z_0 + 12)x_0^3, \\
    c_3 &= 4z_0^2+6z_0^2x_0+((z_0-1)^2+11)x_0^2+4x_0^3.
\end{align*}
These expansions show that $c_i\succeq_{x_0,z_0}0$ for $i=0,1,2$, and moreover, we have $c_3\ge 4x_0^3$ from $x_0>0$. This yields
\[\VIz^\ast\Xi_c\ge 4x_0^3\cdot B_{3,3,0,2}(y)=4(x-2)^3\cdot\frac{y^3}{2^3}>0,\]
as $x>2$ and $0<y\le 2$. Hence $\VIz^\ast\Xi_c>0$ on the domain of interest.

\subsection{Proof of inequality (\ref{enum:alg-ineq-4})}
\label{sec:appendix:algebra:proof-3}

Observe that
\begin{align*}
    \Fy(\region{xz}^{++})\cap\region{xz} &= \{x>2,|y|\leq 2,|z|>2,\tilde{z}>2\}.
\end{align*}
Here, $\tilde{z}>2$ yields $z<xy-2$.

Let
\begin{align*}
    \Xi_{d1} &= \Omega(P_2\,X,(\Fy)_\ast P_2\cdot(\tilde{Z}-X)-(\Fy)_\ast P_3\cdot X), \\%=P_2\cdot\VIz^\ast(P_2^2), \\
    \Xi_{d2} &= \Omega(-(P_2+P_3)\,Z,(\Fy)_\ast P_2\cdot(\tilde{Z}-X)-(\Fy)_\ast P_3\cdot X),
    %\\ &=(P_2+P_3)\cdot\left(2(x^2-y^2)\cdot\VIz^\ast P_2+P_2\cdot\VIz^\ast(P_1+P_2)\right),
\end{align*}
so that
\[\Xi_d=\Xi_{d1}+\sign(z)\cdot\Xi_{d2}\]
is the target function, whose positivity we want to show. Here, it turns out that the argument splits into the following three cases:
\begin{enumerate}
    \item $0\leq y\leq 2$, $z<-2$;
    \item $-2\leq y<0$, $z<-2$; and
    \item $z>2$.
\end{enumerate}
%The first two are dealt with Bernstein expansions, and the last is dealt with Goursat transformations.

\subsubsection{Case (1): $0\leq y\leq 2$, $z<-2$.} In this case, our target function is
\[\Xi_d=\Xi_{d1}-\Xi_{d2}.\]
Since $x>2$ and $z<-2$, we introduce the following auxiliary variables:
\begin{align*}
    x_0 &= x-2>0, &
    z_0 &= -z-2>0.
\end{align*}
There, we view $\Xi_d$ as a function of $(x_0,y,z_0)$ below.

Because $y\in[0,2]$ and $\Xi_d$ has degrees 4 and 3 in $y$ and $z_0$, resp., we Bernstein expand $\Xi_d$ as
\[\Xi_d=\sum_{i=0}^4\sum_{j=0}^3c_{ij}(x_0)B_{i,4,0,2}(y)z_0^j.\]
Here, we have $c_{ij}(x_0)\succeq_{x_0}0$ with $c_{ij}(0)>0$ for all $(i,j)$, as seen in Table~\ref{fig:coeff-table-d1}. 

This suffices to show $\Xi_d>0$ in this case: from $0\le y\le 2$, we have
\begin{align*}
    \Xi_d&\ge c_{00}(0)B_{0,4,0,2}(y)+c_{40}(0)B_{4,4,0,2}(y) \\
    &=\frac{c_{00}(0)}{2^4}(2-y)^4+\frac{c_{40}(0)}{2^4}y^4>0.
\end{align*}

\begin{table}[htbp]
    \begin{tabular}{cc|rrrrrr}
        $(i,j)$ & $\deg c_{ij}$ & $x_0^0$ & $x_0^1$ & $x_0^2$ & $x_0^3$ & $x_0^4$ & $x_0^5$ \\ \hline
        $(0,0)$ & 4 & 64 & 160 & 144 & 56 & 8 \\
        $(0,1)$ & 4 & 96 & 224 & 184 & 64 & 8 \\
        $(0,2)$ & 4 & 48 & 104 & 76 & 22 & 2 \\
        $(0,3)$ & 3 & 8 & 16 & 10 & 2 \\ \hline
        $(1,0)$ & 5 & 112 & 288 & 284 & 132 & 28 & 2 \\
        $(1,1)$ & 5 & 144 & 356 & 312 & 123 & 21 & 1 \\
        $(1,2)$ & 4 & 60 & 140 & 106 & 65/2 & 7/2 \\
        $(1,3)$ & 3 & 8 & 17 & 21/2 & 2 \\ \hline
        $(2,0)$ & 5 & 192 & 1520/3 & 1496/3 & 688/3 & 148/3 & 4 \\
        $(2,1)$ & 5 & 208 & 536 & 1480/3 & 626/3 & 40 & 8/3 \\
        $(2,2)$ & 4 & 72 & 176 & 410/3 & 131/3 & 5 \\
        $(2,3)$ & 3 & 8 & 18 & 11 & 2 \\ \hline
        $(3,0)$ & 5 & 320 & 864 & 820 & 364 & 76 & 6 \\
        $(3,1)$ & 5 & 288 & 760 & 712 & 315 & 65 & 5 \\
        $(3,2)$ & 4 & 84 & 212 & 168 & 111/2 & 13/2 \\
        $(3,3)$ & 3 & 8 & 19 & 23/2 & 2 \\ \hline
        $(4,0)$ & 5 & 512 & 1408 & 1376 & 584 & 112 & 8 \\
        $(4,1)$ & 5 & 384 & 1024 & 952 & 436 & 96 & 8 \\
        $(4,2)$ & 4 & 96 & 248 & 200 & 68 & 8 \\
        $(4,3)$ & 3 & 8 & 20 & 12 & 2
    \end{tabular}
    \bigskip
    \caption{Table of coefficients of $c_{ij}(x_0)$'s in Case (1) for inequality~(\ref{enum:alg-ineq-4}).}
    \label{fig:coeff-table-d1}
\end{table}

\subsubsection{Case (2): $-2\leq y<0$, $z<-2$.} In this case, our target function is
\[\Xi_d=\Xi_{d1}-\Xi_{d2}.\]

As we have $xy<0$ in this case, that $z<xy-2$ implies $z<-2$. Let
\begin{align*}
    x_0 &= x-2, &
    y_0 &= y+2, &
    z_0 &= xy-2-z,
\end{align*}
so that $x_0>0$, $0\leq y_0<2$, and $z_0>0$ holds. This can be inverse transformed to
\begin{align*}
    x &= x_0+2, &
    y &= y_0-2, &
    z &= (x_0+2)(y_0-2)-2-z_0.
\end{align*}
Because $y_0\in[0,2)$ and $\Xi_d$ has degrees 4 and 3 in $y_0$ and $z_0$, resp., we Bernstein expand $\Xi_d$ as
\[\Xi_d=\sum_{i=0}^4\sum_{j=0}^3c_{ij}(x_0)B_{i,4,0,2}(y_0)z_0^j.\]
Here, we have $c_{ij}(x_0)\succeq_{x_0}0$ with $c_{ij}(0)>0$ for all $(i,j)$, as seen in Table~\ref{fig:coeff-table-d2}. 

This suffices to show $\Xi_d>0$ in this case: from $0\le y_0<2$, we have
\[\Xi_d\ge c_{00}(0)B_{0,4,0,2}(y_0)=\frac{c_{00}(0)}{2^4}(2-y_0)^4>0.\]

\begin{table}[htbp]
    \begin{tabular}{cc|rrrrrr}
        $(i,j)$ & $\deg c_{ij}$ & $x_0^0$ & $x_0^1$ & $x_0^2$ & $x_0^3$ & $x_0^4$ & $x_0^5$ \\ \hline
        $(0,0)$ & 5 & 512 & 896 & 992 & 488 & 104 & 8 \\
        $(0,1)$ & 5 & 384 & 640 & 632 & 348 & 88 & 8 \\
        $(0,2)$ & 4 & 96 & 152 & 128 & 56 & 8 \\
        $(0,3)$ & 3 & 8 & 12 & 8 & 2 \\ \hline
        $(1,0)$ & 5 & 320 & 800 & 788 & 360 & 76 & 6 \\
        $(1,1)$ & 5 & 288 & 600 & 584 & 285 & 63 & 5 \\
        $(1,2)$ & 4 & 84 & 152 & 126 & 99/2 & 13/2 \\
        $(1,3)$ & 3 & 8 & 13 & 17/2 & 2 \\ \hline
        $(2,0)$ & 5 & 192 & 528 & 1576/3 & 240 & 152/3 & 4 \\
        $(2,1)$ & 5 & 208 & 488 & 1384/3 & 614/3 & 40 & 8/3 \\
        $(2,2)$ & 4 & 72 & 144 & 350/3 & 125/3 & 5 \\
        $(2,3)$ & 3 & 8 & 14 & 9 & 2 \\ \hline
        $(3,0)$ & 5 & 112 & 304 & 300 & 136 & 28 & 2 \\
        $(3,1)$ & 5 & 144 & 348 & 312 & 125 & 21 & 1 \\
        $(3,2)$ & 4 & 60 & 128 & 100 & 65/2 & 7/2 \\
        $(3,3)$ & 3 & 8 & 15 & 19/2 & 2 \\ \hline
        $(4,0)$ & 4 & 64 & 160 & 144 & 56 & 8 \\
        $(4,1)$ & 4 & 96 & 224 & 184 & 64 & 8 \\
        $(4,2)$ & 4 & 48 & 104 & 76 & 22 & 2 \\
        $(4,3)$ & 3 & 8 & 16 & 10 & 2 
    \end{tabular}
    \bigskip
    \caption{Table of coefficients of $c_{ij}(x_0)$'s in Case (2) for inequality~(\ref{enum:alg-ineq-4}).}
    \label{fig:coeff-table-d2}
\end{table}

\subsubsection{Case (3): $z>2$.} In this case, our target function is
\[\Xi_d=\Xi_{d1}+\Xi_{d2}.\]

As we have $z<xy-2$ as well, we shall have $2<xy-2$. There, $xy>4$ follows, and as $x>2$, we have $y>4x^{-1}>0$. Hence we have ranges of variables (i) $x>2$, (ii) $4x^{-1}<y\le 2$, and (iii) $2<z<xy-2$.

% We first rule out the boundary case $y=2$. If $y=2$, then $2<z<2(x-2)$ and $(x-z)^2=\lambda^2$ follows, and $\Xi_d$ evaluates to
% \begin{align*}
%     \Xi_d &= 4(x-z)^2(2x^3-xz-8x+4) \\
%     &= 4\lambda^2\left(x(2(x-2)(x+2)-z) + 4\right) \\
%     &\geq 4\lambda^2(x(z\cdot(x+2)-z)+4)=4\lambda^2(xz(x+1)+4)>0.
% \end{align*}
% So we may assume $y<2$ below.

Now we introduce the following variables:
\begin{align*}
    x_0 &= x-2, &
    y_0 &= \frac{y-4x^{-1}}{2-y}, &
    z_0 &= \frac{z-2}{xy-2-z},
\end{align*}
which can be inverse transformed to
\begin{align*}
    x &= x_0+2, &
    y &= \frac{4}{x_0+2}+\frac{2x_0}{x_0+2}\frac{y_0}{y_0+1}, &
    z &= 2+\frac{2x_0y_0}{y_0+1}\frac{z_0}{z_0+1}.
\end{align*}
The ranges (i)--(iii) respectively yield $0<x_0<\infty$, $0<y_0\le\infty$, and $0<z_0<\infty$. %$0<x_0<\infty$, $0\le y_0<\infty$, and $0\le z_0\le \infty$.
If we transform $\Xi_d$ by these variables, we have
\[\Xi_d=\frac{8x_0^3\cdot\Xi}{(x_0+2)^4(y_0+1)^4(z_0+1)^3}\]
by some polynomial $\Xi$. This polynomial can be rewritten as
\[\Xi=y_0^4(z_0-1)^2\left(c_{42}(x_0)+c_{43}(x_0)z_0\right)+\sum_{i=0}^3\sum_{j=0}^3c_{ij}(x_0)y_0^iz_0^j,\]
with $c_{ij}(x_0)\succeq_{x_0}0$ and $c_{ij}(0)>0$ for all $(i,j)$: see Table~\ref{fig:final-coeff-table} below. So if $y_0<\infty$, we have
\[\Xi\ge c_{00}(0)>0,\]
whence $\Xi_d>0$. If $y_0=\infty$, then we still have $\Xi_d>0$. To see this, observe that $z_0\neq 1$ in this case, since $(y_0,z_0)=(\infty,1)$ corresponds to the point $(x,y,z)=(x_0+2,2,x_0+2)$ which is not on the surface $S_\lambda$ (from $y=2$, we must have $(x-z)^2=\lambda^2>0$). Then $\Xi_d>0$ follows from
\begin{align*}
  \lim_{y_0\to\infty}\frac{\Xi}{(y_0+1)^4}&=(z_0-1)^2\left(c_{42}(x_0)+c_{43}(x_0)z_0\right)\\
  &\ge (z_0-1)^2\cdot c_{42}(0)>0.
\end{align*}

\begin{table}[htbp]
    \centering
    \begin{tabular}{cc|rrrrrrrr}
         $(i,j)$ & $\deg c_{ij}$ & $x_0^0$ & $x_0^1$ & $x_0^2$ & $x_0^3$ & $x_0^4$ & $x_0^5$ & $x_0^6$ & $x_0^7$  \\ \hline
$( 0 , 0)$ & 5 & 384 & 480 & 280 & 90 & 15 & 1 \\
$( 0 , 1)$ & 5 & 1152 & 1440 & 840 & 270 & 45 & 3 \\
$( 0 , 2)$ & 5 & 1152 & 1440 & 840 & 270 & 45 & 3 \\
$( 0 , 3)$ & 5 & 384 & 480 & 280 & 90 & 15 & 1 \\ \hline
$( 1 , 0)$ & 6 & 1216 & 1984 & 1404 & 566 & 136 & 18 & 1 \\
$( 1 , 1)$ & 6 & 3520 & 5824 & 4172 & 1694 & 408 & 54 & 3 \\
$( 1 , 2)$ & 6 & 3392 & 5696 & 4132 & 1690 & 408 & 54 & 3 \\
$( 1 , 3)$ & 6 & 1088 & 1856 & 1364 & 562 & 136 & 18 & 1 \\ \hline
$( 2 , 0)$ & 6 & 1376 & 2776 & 2344 & 1082 & 294 & 45 & 3 \\
$( 2 , 1)$ & 7 & 3488 & 7176 & 6288 & 3098 & 944 & 180 & 20 & 1 \\
$( 2 , 2)$ & 7 & 3232 & 6824 & 6136 & 3086 & 950 & 181 & 20 & 1 \\
$( 2 , 3)$ & 6 & 1120 & 2424 & 2192 & 1070 & 300 & 46 & 3 \\ \hline
$( 3 , 0)$ & 6 & 656 & 1592 & 1596 & 850 & 256 & 42 & 3 \\
$( 3 , 1)$ & 7 & 976 & 2392 & 2508 & 1474 & 532 & 120 & 16 & 1 \\
$( 3 , 2)$ & 7 & 944 & 2408 & 2644 & 1630 & 612 & 140 & 18 & 1 \\
$( 3 , 3)$ & 6 & 496 & 1288 & 1380 & 782 & 248 & 42 & 3 \\ \hline
$( 4 , 2)$ & 6 & 112 & 320 & 376 & 232 & 79 & 14 & 1 \\
$( 4 , 3)$ & 6 & 80 & 240 & 296 & 192 & 69 & 13 & 1
    \end{tabular}
    \bigskip
    \caption{Table of coefficients of $c_{ij}(x_0)$'s in Case (3) for inequality~(\ref{enum:alg-ineq-4}).}
    \label{fig:final-coeff-table}
\end{table}

%\bibliography{references}{}
%\bibliographystyle{amsalpha}

\end{document}